\documentclass[11pt]{article}
\usepackage[T1]{fontenc}
\usepackage[utf8]{inputenc}
\usepackage{lmodern}
\usepackage[a4paper,margin=27mm]{geometry}
\usepackage{amsmath,amssymb,amsthm,mathtools}
\usepackage{array,enumitem}
\usepackage{microtype}
\usepackage{cases}
\usepackage[hidelinks]{hyperref}
\hypersetup{
	pdftitle={Reaction–diffusion equations with a Stefan boundary condition: Sharp spreading asymptotics and eventual strict convexity},
	pdfauthor={Xing Liang and Ziqi Zhen}
}
\numberwithin{equation}{section}
\newtheorem{theorem}{Theorem}
\newtheorem{proposition}{Proposition}[section]
\newtheorem{lemma}[proposition]{Lemma}

\theoremstyle{definition}

\newtheorem{example}[proposition]{Example}
\theoremstyle{remark}
\newtheorem{remark}[proposition]{Remark}
\newcommand{\R}{\mathbb R}
\newcommand{\Sph}{\mathbb S^{N-1}}
\newcommand{\nablaS}{\nabla_{\!S}}
\newcommand{\HessS}{\operatorname{Hess}_{S}}
\DeclareMathOperator{\dist}{dist}
\title{Reaction--diffusion equations with a Stefan boundary condition:\\
	Sharp spreading asymptotics and eventual strict convexity}
\author{
	Xing Liang\thanks{School of Mathematical Sciences,
		University of Science and Technology of China,
		Hefei, Anhui 230026, China.
		The author is supported by NSFC12531008, NSFC12331006 and XDB0900100. 
		Email: \texttt{xliang@ustc.edu.cn}.}
	\and
	Ziqi Zhen\thanks{School of Mathematical Sciences,
		University of Science and Technology of China,
		Hefei, Anhui 230026, China.
		Email: \texttt{wy39108797936@mail.ustc.edu.cn}.}
}
\date{}
\begin{document}
\maketitle

\begin{abstract}
	We study sharp spreading asymptotics and eventual strict convexity
	for nonlinear Stefan problems in dimensions $N\geq 2$.
	We show that spreading induces eventual strict convexity of the
	free boundary, even when the initial domain is nonconvex or
	disconnected. Remarkably, this geometric phenomenon is independent
	of the specific form of the nonlinearity within the monostable,
	bistable and combustion classes considered here.
	
	More precisely, we establish sharp spreading asymptotics for the
	free boundary, which is eventually a radial graph with radius
	\[
	R(t,\omega)
	= c_*t-(N-1)\gamma_*\log t+s_\infty(\omega)+o(1)
	\]
	uniformly in direction, where $c_*$ is the spreading speed and
	$s_\infty$ is a Lipschitz continuous phase on $\mathbb{S}^{N-1}$.
	We also obtain a uniform semi-wave approximation throughout the
	expanding region. Moreover, we prove that for every
	$\lambda_+\in(0,1)$, there exists $T>0$ such that, for all $t\geq T$,
	the free boundary and all level sets $\{u(t,\cdot)=\lambda\}$
	with $0<\lambda\leq\lambda_+$ are strictly convex.
	Their principal curvatures are uniformly asymptotic to
	$(c_*t)^{-1}$ as $t\to\infty$.
	Under an additional regularity assumption on the reaction term
	near the stable state, we establish eventual quasiconcavity and
	simultaneous strict convexity of all nonmaximal positive level sets.
	We further relate eventual log-concavity to the shape of the
	Stefan semi-wave.
\end{abstract}


\section{Introduction and main results}\label{sec:introduction}

\subsection{The problem and its spreading regime}\label{sec:problem}

Let $N\ge2$ and $\mu>0$. We consider the following nonlinear Stefan problem
\begin{equation}\label{eq:stefan}
 \begin{cases}
 u_t-\Delta u=f(u),&x\in\Omega(t),\quad t>0,\\
 u=0,\quad V_n=-\mu\partial_\nu u,&x\in\Gamma(t):=\partial\Omega(t).
 \end{cases}
\end{equation}
Here $\nu$ is the outward unit normal and $V_n$ is the outward normal
velocity. We assume
\begin{equation}\label{eq:common-reaction}
 f\in C^1([0,\infty)),\qquad f(0)=f(1)=0,\qquad f'(1)<0,
 \qquad f(s)<0\quad(s>1),
\end{equation}
and take $f$ from one of the following three classes
(see \cite{DuLouPreprint,DMZ2015}):
\begin{description}
 \item[Monostable (M).] $f'(0)>0$ and $f(s)>0$ for $0<s<1$.
 \item[Bistable (B).] For some $\theta\in(0,1)$,
 $f(\theta)=0$, $f<0$ on $(0,\theta)$, $f>0$ on $(\theta,1)$,
 $f'(0)<0$, and $\int_0^1f(s)\,ds>0$.
 \item[Combustion (C).] For some $\theta\in(0,1)$,
 $f=0$ on $[0,\theta]$, $f>0$ on $(\theta,1)$, and $f$ is
 nondecreasing on $(\theta,\theta+\delta_0)$ for some $\delta_0>0$.
\end{description}
Following \cite{DMW2014}, we also assume that
\begin{equation}\label{eq:near-zero}
	f\in C^{1,\alpha_0}([0,\delta])
	\qquad\hbox{for some }\alpha_0\in(0,1),\ \delta>0.
\end{equation}

We prescribe $\Omega(0)=\Omega_0$ and $u(0,\cdot)=u_0$,
where $\Omega_0$ is a bounded open set, possibly
disconnected, satisfying
$\Omega_0=\operatorname{int}\overline{\Omega_0}$
and the interior ball condition.
The initial datum $u_0$ satisfies
\begin{equation}\label{eq:initial-data}
 u_0\in C(\overline{\Omega_0})\cap H^1(\Omega_0),\qquad
 u_0>0\ \hbox{in }\Omega_0,\qquad
 u_0=0\ \hbox{on }\partial\Omega_0.
\end{equation}

We work with the unique nonnegative weak solution
in the sense of \cite{DG2012,DMW2014}.
Appendix~\ref{app:initial-sets} explains why the arguments
for well-posedness, comparison, reflection and local regularity
cited below apply to these initial sets.
Write $u^0$ for its zero extension to $\R^N$.
Since $f(s)\le0$ for $s\ge1$, the maximum principle gives
\begin{equation}\label{eq:global-bound}
	0\le u(t,x)\le M_0:=\max\{1,\|u_0\|_\infty\}.
\end{equation}
Throughout the paper, we assume that spreading occurs
in the sense that
\begin{equation}\label{eq:spreading}
 \Omega(t)\uparrow\R^N,
 \qquad u^0(t,\cdot)\longrightarrow1
 \quad\hbox{locally uniformly in }\R^N.
\end{equation}

By translation invariance, we assume that $0\in\Omega_0$
and use the origin as the center of radial coordinates
throughout the paper.
We denote by $g_S$ the round metric on $\Sph$ and by
$\nablaS$ and $\HessS$ the corresponding gradient and Hessian.
For a hypersurface with outward unit normal $\nu$,
we use the second fundamental form
$\mathrm{II}(\xi,\eta)=\langle D_\xi\nu,\eta\rangle$
for tangent vectors $\xi,\eta$, and denote its operator norm
by $|\mathrm{II}|$.
With this convention, spheres have
positive principal curvatures.

Following Du, Matsuzawa and Zhou
\cite[Proposition 1.1]{DMZ2015}, we introduce
the Stefan semi-wave $(c_*,q_*)$, uniquely determined by
\begin{equation}\label{eq:semiwave}
	\begin{gathered}
		q_*''-c_*q_*'+f(q_*)=0,\qquad q_*'>0\quad\text{in }(0,\infty),\\
		q_*(0)=0,\qquad q_*(\infty)=1,\qquad \mu q_*'(0)=c_*>0.
	\end{gathered}
\end{equation}
For the logarithmic correction, we set
\begin{equation}\label{eq:log-coefficient}
	\begin{gathered}
		m(t):=c_*t-(N-1)\gamma_*\log t,\\
		\text{where }\gamma_*:=\frac{1}{c_*\bigl(1+c_*/(\mu^2I_*)\bigr)},
		\qquad
		I_*:=\int_0^\infty q_*'(z)^2e^{-c_*z}\,dz
		.
	\end{gathered}
\end{equation}

\subsection{Main results}

For all sufficiently large $t$, the free boundary is a $C^2$ radial graph
\[
 \Gamma(t)=\{R(t,\omega)\omega:\omega\in\Sph\},
\]
and $\Omega(t)$ is the enclosed domain, by \eqref{eq:radial-domain}
in Section~\ref{sec:radial-geometry}. Our first result determines the position of the front up to $o(1)$
and the asymptotic profile throughout the positive phase.

\begin{theorem}[Sharp spreading asymptotics]\label{thm:asymptotics}
	Under the assumptions of Section~\ref{sec:problem}, there exists
	a unique $s_\infty\in\operatorname{Lip}(\Sph)$ such that
	\begin{equation}\label{eq:main-phase}
		R(t,\omega)=c_*t-(N-1)\gamma_*\log t+s_\infty(\omega)+o(1)
	\end{equation}
	uniformly in $\omega\in\Sph$ as $t\to\infty$. Moreover,
	\begin{equation}\label{eq:main-profile}
		E(t):=\sup_{\omega\in\Sph}\sup_{0\le r\le R(t,\omega)}
		\big|u(t,r\omega)-q_*(R(t,\omega)-r)\big|
		\longrightarrow0.
	\end{equation}
	On every boundary strip of fixed depth, $\nabla_xu$ and $D_x^2u$
	converge uniformly to the corresponding spatial derivatives
	of the planar semi-wave, including inner traces at the free
	boundary, as stated in Proposition~\ref{prop:physical-c2}.
	In particular,
	\begin{equation}\label{eq:main-speed}
		-u_\nu\longrightarrow q_*'(0),\qquad
		V_n\longrightarrow c_*,\qquad R_t\longrightarrow c_*
	\end{equation}
	uniformly in $\omega\in\Sph$ as $t\to\infty$, with $u_\nu$ and $V_n$
	evaluated at $R(t,\omega)\omega$.
\end{theorem}

We next consider the free boundary and the positive level sets.
For $0\le\lambda<1$, write
\[
 \Gamma_\lambda(t)=\{x\in\overline{\Omega(t)}:u(t,x)=\lambda\},
\]
so that $\Gamma_0(t)=\Gamma(t)$.
For each fixed $\lambda_+\in(0,1)$ and all sufficiently large $t$,
the level sets $\Gamma_\lambda(t)$, $0\le\lambda\le\lambda_+$,
are closed $C^2$ radial graphs
\[
 \Gamma_\lambda(t)=\{R_\lambda(t,\omega)\omega:\omega\in\Sph\},
 \qquad R_0(t,\omega)=R(t,\omega).
\]
Each graph encloses precisely the domain $\{u^0(t,\cdot)>\lambda\}$.
The radii satisfy
\[
 R_\lambda(t,\omega)=R(t,\omega)-q_*^{-1}(\lambda)+o(1)
\]
uniformly in $\lambda\in[0,\lambda_+]$ and $\omega\in\Sph$ as
$t\to\infty$. 
We prove these assertions in
Section~\ref{sec:boundary-convexity} using \eqref{eq:main-profile}
and the convergence of the radial derivative given by
Theorem~\ref{thm:asymptotics}.

Our second result establishes eventual strict convexity,
uniform angular estimates and sharp curvature asymptotics.

\begin{theorem}[Eventual strict convexity and curvature asymptotics]
\label{thm:boundary}
Assume the hypotheses of Theorem~\ref{thm:asymptotics} and fix
$\lambda_+\in(0,1)$. There exists $T_{\lambda_+}>0$ such that,
for every $t\ge T_{\lambda_+}$ and $0\le\lambda\le\lambda_+$,
$\Gamma_\lambda(t)$ bounds a strictly convex body and has positive
principal curvatures. Moreover, for some constant $C>0$, the radii satisfy
\begin{equation}\label{eq:level-hessian-conclusion}
 |\nablaS R_\lambda(t,\omega)|\le C,\qquad
 \|\HessS R_\lambda(t,\omega)\|_{\mathrm{op},g_S}=o(t),
\end{equation}
and the principal curvatures $\varkappa_j^\lambda(t,\omega)$
at $R_\lambda(t,\omega)\omega$ satisfy
\begin{equation}\label{eq:level-curvature-main}
 \varkappa_j^\lambda(t,\omega)=\frac{1+o(1)}{c_*t},
 \qquad 1\le j\le N-1.
\end{equation}
Both \eqref{eq:level-hessian-conclusion} and
\eqref{eq:level-curvature-main} hold uniformly in
$\lambda\in[0,\lambda_+]$ and $\omega\in\Sph$ as $t\to\infty$.
\end{theorem}

The time $T_{\lambda_+}$ in Theorem~\ref{thm:boundary} may depend
on $\lambda_+$. To obtain simultaneous convexity of all superlevel
sets for all sufficiently large times, we assume in addition that
\begin{equation}\label{eq:local-c2}
	f\in C^2([1-\delta_f,1])
	\qquad\hbox{for some }\delta_f\in(0,1).
\end{equation}
Our final result also relates eventual log-concavity to the sign
of $(\log q_*)''$.
For all sufficiently large $t$, write
$M(t)=\max_{x\in\R^N}u^0(t,x)$.

\begin{theorem}[Eventual quasiconcavity and log-concavity]
	\label{thm:quasiconcavity}
	Under the hypotheses of Theorem~\ref{thm:asymptotics} and
	\eqref{eq:local-c2}, there exists $T>0$ such that $u^0(t,\cdot)$
	is quasiconcave for every $t\ge T$, that is,
	\[
	u^0(t,(1-s)x+sy)\ge\min\{u^0(t,x),u^0(t,y)\}
	\]
	for all $x,y\in\R^N$ and $s\in[0,1]$.
	For every such $t$, $0<u(t,\cdot)<1$ in $\Omega(t)$ and
	$u(t,\cdot)$ has exactly one critical point in $\Omega(t)$,
	which is its unique nondegenerate global maximizer.
	Every $\lambda\in(0,M(t))$ is a regular value of $u(t,\cdot)$,
	and $\Gamma_\lambda(t)$ is a closed, strictly convex $C^2$
	hypersurface with positive principal curvatures.
	
	Moreover, if
	\begin{equation}\label{eq:semiwave-log-concavity}
		(\log q_*)''(z)<0\qquad\text{for all }z>0,
	\end{equation}
	then there exist $a,\beta>0$ such that, after increasing $T$
	if necessary,
	\begin{equation}\label{eq:quantitative-log-concavity}
		D_x^2\log u(t,x)\le-\frac{a}{t}e^{-\beta t}\,\mathrm{Id}
		\qquad(t\ge T,\ x\in\Omega(t)).
	\end{equation}
	In particular, $u^0(t,\cdot)$ is log-concave on $\R^N$
	for every $t\ge T$.
	On the other hand, if $(\log q_*)''(z_0)>0$ for some $z_0>0$,
	then $u^0(t,\cdot)$ fails to be log-concave for every
	sufficiently large $t$.
\end{theorem}

\begin{remark}[The KPP case]
	Under the hypotheses of Theorem~\ref{thm:asymptotics} and
	\eqref{eq:local-c2}, suppose that $f$ is monostable and
	$f(s)/s$ is nonincreasing on $(0,1)$.
	Then \eqref{eq:semiwave-log-concavity} holds, so we obtain
	\eqref{eq:quantitative-log-concavity} and eventual log-concavity.
	
	Indeed, set $H=q_*q_*''-(q_*')^2$. By \eqref{eq:semiwave},
	\[
	(e^{-c_*z}H)'=e^{-c_*z}q_*'
	\bigl(f(q_*)-q_*f'(q_*)\bigr)\ge0.
	\]
	The inequality is strict for large $z$ since $f(1)=0$ and $f'(1)<0$.
	Since $q_*'>0$ is integrable, there are $z_j\to\infty$ with
	$q_*'(z_j)\to0$, hence $q_*''(z_j)\to0$ by \eqref{eq:semiwave}.
	Thus $e^{-c_*z}H$ is nondecreasing with limit zero and is strictly
	increasing for large $z$. It follows that
	$(\log q_*)''=H/q_*^2<0$ on $(0,\infty)$.
\end{remark}

However, Example~\ref{prop:nonlogconcavity} shows that eventual
quasiconcavity does not imply eventual log-concavity,
even for polynomial monostable reactions.

\subsection{Background and motivation}

Problem \eqref{eq:stefan} reduces to the classical one-phase
Stefan problem when $f\equiv0$. A typical example is the
melting of ice in contact with water, where $u$ represents
the temperature of the water and $\Gamma(t)$ is the
water--ice interface. A nonlinear reaction term may arise
if the water is replaced by a chemically reactive liquid.
Another motivation for studying nonlinear Stefan problems
comes from population dynamics. Problems of the form
\eqref{eq:stefan} have been used to model the spread of
invasive species \cite{DG2012,DL2010}. In this context,
$u$ represents the population density and $f(u)$ describes
the net population growth rate. The region $\Omega(t)$
is occupied by the species, and $\Gamma(t)$ represents
its spreading front.

The nonlinear Stefan problem \eqref{eq:stefan} is closely
related to the Cauchy problem $U_t=\Delta U+f(U)$ in $\R^N$.
For nontrivial, nonnegative, compactly supported initial
data, $U(t,x)>0$ throughout $\R^N$ for every $t>0$.
The spreading front is therefore usually described by a
positive level set of the solution.

For the Cauchy problem, the classical results on spreading
speeds go back to Aronson and Weinberger \cite{AW1978}.
For the Fisher--KPP equation $U_t=\Delta U+U-U^2$,
a logarithmic delay already occurs in one dimension
\cite{Bramson1983}. In higher dimensions, G\"artner
\cite{Gartner1982} showed that, for compactly supported
initial data and each fixed
$\lambda\in(0,1)$, the $\lambda$-level set lies within
a bounded distance of the sphere of radius
$2t-\frac{N+2}{2}\log t$ for all sufficiently large $t$
(see also \cite{Ducrot2015} for a PDE proof).
Roquejoffre, Rossi and Roussier-Michon \cite{RRM2019}
sharpened this result by showing that
\[
U(t,r\omega)
=U_*\left(r-2t+\frac{N+2}{2}\log t+s^\infty(\omega)\right)
+o(1)
\]
uniformly in $r>0$ and $\omega\in\Sph$ as $t\to\infty$,
where $U_*$ is the decreasing travelling wave of minimal
speed $2$ and $s^\infty\in\operatorname{Lip}(\Sph)$.
For bistable equations, Roquejoffre and Roussier-Michon
\cite{RM2022} obtained an analogous expansion under
suitable assumptions on the initial data, with
logarithmic delay $\frac{N-1}{c_{\mathrm b}}\log t$,
where $c_{\mathrm b}$ is the unique bistable travelling
wave speed.

In the Stefan problem \eqref{eq:stefan},
one can study both the free boundary itself and
the positive level sets behind it.
Two fundamental questions are whether spreading occurs
and, if so, how fast the front advances. For the
diffusive logistic model with a free boundary, Du and Lin
\cite{DL2010} established a spreading--vanishing dichotomy
in one dimension, which Du and Guo \cite{DG2011} extended
to higher dimensions under radial symmetry. In one dimension,
Du and Lou \cite{DuLouPreprint} showed that the semi-wave
determines the spreading speed for all three reaction classes
considered here. Du, Matsuzawa and Zhou
\cite[Theorem~1.2]{DMZ2014} subsequently showed that, when
spreading occurs, the two free boundaries are located at
$\pm c_*t+H_\pm+o(1)$ for some constants $H_\pm$.

In higher dimensions, one is also interested
in the asymptotic shape of the spreading front.
For general initial domains, a preliminary difficulty is
that smooth initial data need not give rise to a global
classical solution. Du and Guo \cite{DG2012} established
existence, uniqueness and comparison for weak solutions.
Adapting the reflection argument of Matano \cite{Matano1983}
for the classical one-phase Stefan problem, Du, Matano
and Wang \cite{DMW2014} showed that, when $\Omega(t)$
exhausts $\R^N$, the free boundary eventually becomes a
closed $C^2$ hypersurface contained in a spherical
shell of bounded thickness.

The next question is to determine the location of this
shell as $t\to\infty$.
For radially symmetric spreading solutions, Du, Matsuzawa
and Zhou \cite[Theorem~4.1]{DMZ2015} obtained the sharp
asymptotic expansion
\[
h(t)=c_*t-(N-1)\gamma_*\log t+H+o(1),
\]
where $h(t)$ denotes the radius of the free boundary
and $H$ is a constant. 
In the general case, the estimate
$R(t,\omega)=m(t)+O(1)$ uniformly in $\omega\in\Sph$
follows from the results of Du, Lou and Zhou
\cite[Theorems~1 and~2]{DLZ2016} for monostable
and bistable reactions under their respective hypotheses.
It was also stated for all three reaction classes by
Du \cite[Remark~(a) following Theorem~2.12]{Du2022}.

In view of the sharp asymptotics for the Cauchy problem
discussed above, it is natural to ask whether, for general
initial data, the bounded remainder $R(t,\omega)-m(t)$
converges uniformly in $\omega$ to a function of the
direction as $t\to\infty$.
Theorem~\ref{thm:asymptotics} answers this question in
the affirmative for all three reaction classes and shows
that the limiting phase is Lipschitz continuous.

Beyond the location of the spreading front, we are
particularly interested in its geometry. The bounded
radial oscillation of the free boundary established in
\cite{DMW2014} does not imply eventual
convexity, even when combined with the sharp asymptotics
in Theorem~\ref{thm:asymptotics}.
In the classical one-phase Stefan problem, Chau and
Weinkove \cite{CW2021} showed that even for a convex
initial domain and log-concave initial data, both
convexity of the domain and log-concavity of the solution
can be lost immediately.
For spreading solutions of \eqref{eq:stefan}, we
therefore ask whether the occupied region and the
positive superlevel sets eventually become strictly
convex, and seek sharp asymptotics for the principal
curvatures of their boundaries.

In the population model, eventual convexity rules out
inward indentations of the occupied region and of the
regions where the population density exceeds a prescribed
threshold. We further ask whether this holds simultaneously
for all nonempty superlevel sets after a single waiting
time, independent of the threshold. A stronger question
is whether the solution eventually becomes log-concave
throughout the occupied region.

For the Cauchy problem with $f(u)=u-u^2$, Liang and Zhen
\cite{LZ2026} established eventual strict convexity of
positive superlevel sets and eventual log-concavity for
nontrivial, nonnegative, smooth compactly supported
initial data. A common difficulty in both problems is
to control second angular derivatives of the level-set
radii. The argument in \cite{LZ2026} exploits a sign property
of the logistic reaction that need not hold for the
general reactions considered here.
Even for the logistic reaction, the presence of the
free boundary poses a further difficulty. Differentiating
the boundary conditions twice under rotations introduces
second variations of the free boundary itself,
precisely the quantities one seeks to control.
We recover the required second-order information from
the rigidity of the limiting system for the first
rotational variations of the solution and the free boundary.

Theorem~\ref{thm:boundary} establishes eventual strict
convexity of the occupied region and of every fixed
positive superlevel set with level below one.
Although the position of the spreading front may retain
a directional shift, all principal curvatures have the
same leading term $1/(c_*t)$, uniformly in direction
and for $\lambda$ in compact subsets of $[0,1)$.
Under the additional assumption \eqref{eq:local-c2},
Theorem~\ref{thm:quasiconcavity} shows that the waiting
time for convexity can be chosen independently of the
level, even when the initial region is nonconvex or
disconnected and the initial population density exceeds
one in some places.
We also relate eventual log-concavity to
the sign of $(\log q_*)''$ for the Stefan semi-wave $q_*$.

\subsection{Main ideas of the proofs}

The free boundary regularity established by Du, Matano
and Wang \cite[Theorem~1.1]{DMW2014} alone appears
insufficient for determining the precise location of the
level sets and establishing their eventual convexity.
We need uniform regularity estimates up to the moving
boundary on space-time neighborhoods of fixed size
for all sufficiently large times.
For the convexity analysis, we also need uniform estimates
for the first rotational variations of the solution and
the free boundary.
This poses an additional difficulty since
the vector fields generating rotations about the origin
can grow linearly in $|x|$.
These estimates are stated in
Section~\ref{sec:uniform-regularity} and proved in
Appendix~\ref{app:uniform-regularity}.
To obtain them, we integrate $u^0$ in time
and use reflection to control the spatial and rotational
derivatives of the resulting function.
The spatial and time derivatives of the boundary graph
and the normal variation of the free boundary under
rotations can then be recovered from boundary traces
of quotients with a common denominator.
A boundary Harnack estimate of Torres-Latorre
\cite{TorresLatorre2024}, followed by an affine
approximation argument adapted from Banerjee and
Garofalo \cite{BG2016}, gives the required regularity
of these traces.
After flattening the boundary, we apply parabolic
regularity estimates to obtain uniform bounds for the
solution and its first rotational variations.

We now turn to the precise location of the spreading front.
As shown in Sections~\ref{sec:radial-geometry}
and~\ref{sec:sharp-trapping}, reflection gives a radial
graph with uniformly bounded spherical gradient, while
comparison with radial spreading solutions yields
$R(t,\omega)=m(t)+O(1)$ uniformly in direction.
In Section~\ref{sec:boundary-profile}, we use the
uniform regularity estimates of
Proposition~\ref{prop:boundary-charts} to take limits
about arbitrary late boundary points.
The reflection estimates imply that the limiting
interfaces are planar and that the limiting solutions
are independent of the tangential variables.
The classification of transition semi-waves by Liang
and Zhou~\cite{LiangZhou2019} then identifies the
limiting profile. Together with radial comparison,
this yields the uniform semi-wave approximation
\eqref{eq:main-profile} throughout the positive phase.

This approximation makes a more precise radial
comparison possible.
In Section~\ref{sec:phase}, we consider,
for each fixed $y\in\R^N$, the radius $H_y(t)$ of the
smallest ball centered at $y$ containing $\Omega(t)$.
By suitably perturbing radial spreading
	solutions, we construct supersolutions that yield
	an almost monotonicity estimate for $H_y(t)-m(t)$
	and hence its convergence.
	Taking $y=-M\omega$ and letting $M\to\infty$
then identifies the limiting phase
$s_\infty(\omega)$ in \eqref{eq:main-phase}.
Together with the uniform semi-wave approximation,
this determines the location of the free boundary and
each fixed positive level set below one up to $o(1)$.

In Section~\ref{sec:physical-derivatives},
we further establish convergence of the first and second
spatial derivatives to those of the planar semi-wave on
strips of fixed depth. This gives only $o(1)$ control of
the tangential second derivatives, whereas the curvature
asymptotics require information at order $t^{-1}$.
The key idea is to recover the required
second-order angular information without directly
estimating second rotational derivatives of $u$.
To this end, we study in Section~\ref{sec:rotations}
the first variations of the Stefan solution under rotations.
The uniform estimates for these variations
in Proposition~\ref{prop:boundary-charts} allow us to
pass to the limit about arbitrary late boundary points.
The limiting variation of $u$ and the normal variation
of the free boundary satisfy a coupled linear system
about the planar semi-wave. A reflection estimate
further bounds the former by a constant multiple of
$q_*'$, uniformly in the depth behind the front.

In Section~\ref{sec:liouville}, we establish a rigidity
result for this limiting system.
Dividing the limiting variation of $u$ by
the derivative of the semi-wave, we obtain a bounded
eternal solution of a scalar parabolic equation with
a dynamic boundary condition.
A barrier argument shows that the supremum of any
bounded eternal solution can be recovered on a fixed
interior slice.
For differences under translations in time and tangential
directions, the interior parabolic Harnack inequality
allows us to propagate near-maximal values along successive
backward translations.
A telescoping sum and the boundedness of
	the quotient then force all such differences to vanish.
The remaining one-dimensional equation and the boundary
condition imply that the quotient is constant.
Thus only the translation mode remains.

In Section~\ref{sec:boundary-convexity}, we use this
rigidity to prove Theorem~\ref{thm:boundary}
uniformly for $\lambda$ in compact
	subsets of $[0,1)$.
The normal variation of $\Gamma_\lambda(t)$
under rotations is given by
$(Ax\cdot\nabla_xu)/|\nabla_xu|$, where $A$ is
skew-symmetric with $\|A\|_{\mathrm{op}}=1$.
The rigidity result and the uniform regularity estimates
imply that the spatial gradient of this quotient tends
uniformly to zero for rotations in planes containing
the radial direction.
Choosing rotations adapted to the principal
	directions then yields
$R_\lambda\varkappa_j^\lambda\to1$ uniformly.
The full spatial gradient of the quotient also determines
the tangential and mixed entries of $D_x^2u$ up to
$o(t^{-1})$ on fixed strips.

As $\lambda$ approaches one, the corresponding level
sets may lie arbitrarily far behind the front.
To obtain a common waiting time for convexity, we prove
in Section~\ref{sec:quasiconcavity} that $u(t,\cdot)$
is strictly concave inside a suitably chosen fixed high
level set for all sufficiently large $t$.
To overcome the lack of a sign condition on $f''$,
we exploit $f'(1)<0$ and \eqref{eq:local-c2}
	to choose $k>0$ such that, for every unit vector
	$e\in\R^N$, the quantity $u_{ee}+k(u_e)^2$ is a
	subsolution of the linearized equation whenever
	$u$ is sufficiently close to one from below.
	The semi-wave profile and the Hessian estimates
	derived from rotational rigidity ensure that this
	quantity is strictly negative in every direction
	on a suitably chosen high level set.
	Comparison then propagates this negativity to the
	interior.
Combined with Theorem~\ref{thm:boundary}, this yields
eventual quasiconcavity.
Finally, in Section~\ref{sec:sharpness}, we apply
the same Hessian estimates to the identity
$u^2D_x^2\log u=uD_x^2u-\nabla_xu\otimes\nabla_xu$
to establish the log-concavity assertions of
Theorem~\ref{thm:quasiconcavity}.
We conclude with the polynomial counterexample
in Example~\ref{prop:nonlogconcavity}.

\section[Radial geometry and uniform boundary estimates]{Radial geometry and uniform boundary estimates}\label{sec:preliminaries}

Unless otherwise specified, $c$ and $C$ denote positive constants
that may change from line to line. These
constants may depend on the given solution and on the equation, but are
uniform in the boundary point and in the direction.

\subsection{Radial geometry and comparison solutions}\label{sec:radial-geometry}

Let $K=\overline{\operatorname{co}}(\Omega_0)$ and
	$D_0=\operatorname{diam}(\Omega_0)$. Since $0\in\Omega_0$,
	we have $K\subset\overline{B_{D_0}(0)}$.
By \cite[Corollary 3.16]{DMW2014}, for each $t>0$,
	$\Gamma(t)\setminus K$ is a $C^{2,\alpha_0}$ hypersurface
	in $\R^N$. By the spreading assumption \eqref{eq:spreading},
	every compact subset of $\R^N$ is contained in $\Omega(t)$
	for all sufficiently large $t$
	(see also \cite[Theorem 5.1 and Section 5.1.1]{DMW2014}).
	In particular,
\begin{equation}\label{eq:min-radius-diverges}
	r_*(t):=\min_{x\in\Gamma(t)}|x|\longrightarrow\infty.
\end{equation}

Let $x=r\omega\in\Gamma(t)$ with $r>D_0$.
We verify the normal intersection property of
\cite[Theorem 5.2]{DMW2014} directly for the inward ray.
If $x-[0,\infty)\nu$ were disjoint from $K$, strict separation
would give a unit vector $\eta$ with $\eta\cdot\nu\le0$ and
$\eta\cdot(x-k)>0$ for every $k\in K$.
By compactness of $K$, replacing $\eta$ by the unit vector in
the direction $\eta-\varepsilon\nu$ for small $\varepsilon>0$
preserves the strict inequalities and gives $\eta\cdot\nu<0$.
Then $x+h\eta\in\Omega(t)$ for all sufficiently small $h>0$.
Since $\eta\cdot(x+h\eta-k)>0$ for every $k\in K$,
\cite[Lemma 4.2]{DMW2014} gives $\partial_\eta u(t,x+h\eta)\le0$.
Continuity at $x$ yields $0<u(t,x+h\eta)\le u^0(t,x)=0$,
a contradiction. Thus $x-s\nu=b\in K$ for some $s>0$ since $x\notin K$.
Hence $r\omega=s\nu+b$ with $|b|\le D_0$.
Denote by $P_{\nu^\perp}$ the orthogonal projection
onto the hyperplane $\nu^\perp$. In particular,
\[
|P_{\nu^\perp}(r\omega)|
= |P_{\nu^\perp}b| \le |b| \le D_0,\qquad
r\omega\cdot\nu
= \frac{r^2+s^2-|b|^2}{2s}>0.
\]
We conclude that
\begin{equation}\label{eq:normal-angle}
	\nu\cdot\omega\ge\sqrt{1-D_0^2/r^2},\qquad
	0\le1-\nu\cdot\omega\le D_0^2/r^2,\qquad
	|\nu-\omega|\le\sqrt2 D_0/r.
\end{equation}

By \eqref{eq:min-radius-diverges}, for all sufficiently large
$t$ the whole of $\Gamma(t)$ lies outside $K$ and is therefore
a $C^{2,\alpha_0}$ hypersurface in $\R^N$
\cite[Theorem 1.1]{DMW2014}.
Moreover, by \eqref{eq:normal-angle}, $\nu\cdot\omega>0$ on $\Gamma(t)$.
Since $\Omega(t)$ is bounded and contains the origin,
every ray from the origin intersects $\Gamma(t)$
exactly once.
Consequently, $\Gamma(t)$ is a $C^{2,\alpha_0}$ radial
graph and
\begin{equation}\label{eq:radial-domain}
	\begin{split}
		\Gamma(t)&=\{R(t,\omega)\omega:\omega\in\Sph\},\\
		\Omega(t)&=\{0\}\cup
		\{r\omega:\omega\in\Sph,\ 0<r<R(t,\omega)\}.
	\end{split}
\end{equation}
Here $R(t,\cdot)\in C^{2,\alpha_0}(\Sph)$ by transversality and the implicit function theorem.

The normal formula for radial graphs, together with \eqref{eq:normal-angle},
gives
\begin{equation}\label{eq:spherical-first-bound}
	\nu=\frac{R\omega-\nablaS R}{\sqrt{R^2+|\nablaS R|^2}},
	\qquad
	|\nablaS R|\le\frac{D_0R}{\sqrt{R^2-D_0^2}}\le\sqrt2 D_0,
\end{equation}
where the last inequality holds for all sufficiently large
$t$ by \eqref{eq:min-radius-diverges}.

We next construct radial solutions to which the sharp
radial spreading theorem in \cite[Theorem 4.1]{DMZ2015}
applies.

\begin{proposition}\label{prop:radial-comparison}
	There exist $T_0>0$ and two radial spreading solutions
	$(v_-,h_-)$ and $(v_+,h_+)$ of \eqref{eq:stefan},
	both centered at the origin, such that
	\begin{equation}\label{eq:radial-comparison}
		v_-^0(t-T_0,|x|)\le u^0(t,x)
		\le v_+^0(t-T_0,|x|)
		\qquad(t\ge T_0,\ x\in\R^N),
	\end{equation}
	where $v_\pm^0$ denote the zero extensions of $v_\pm$.
	Consequently,
	\[
	B_{h_-(t-T_0)}(0)\subset\Omega(t)
	\subset B_{h_+(t-T_0)}(0).
	\]
\end{proposition}

\begin{proof}
	\emph{Step 1. An expanding radial seed.}
	For $c<c_*$ sufficiently close to $c_*$, the finite-wave
	construction in \cite[Section 6.1, (6.8)--(6.10)]{DuLouPreprint} gives
	$Z>0$ and a function $q_c$ with
	\begin{equation}\label{eq:finite-wave}
		\begin{gathered}
			q_c''-c q_c'+f(q_c)=0,
			\qquad q_c(0)=0,\qquad q_c'(0)=c_*/\mu,\\
			q_c'>0\quad\hbox{on }[0,Z),\qquad
			q_c'(Z)=0,\qquad q_c(Z)<1,\\
			q_c(Z)\longrightarrow1\quad\hbox{as }c\uparrow c_*.
		\end{gathered}
	\end{equation}
	Fix $c$ sufficiently close to $c_*$ so that
	$f>0$ on $[q_c(Z),1)$.
	Choose
	\[
	0<\sigma<c,\qquad
	a>\frac{N-1}{c-\sigma},\qquad
	k(s)=a+Z+\sigma s,
	\]
	and extend the wave by its plateau:
	\begin{equation}\label{eq:radial-seed}
		W(s,r)=\begin{cases}
			q_c(Z),&0\le r\le a+\sigma s,\\
			q_c(k(s)-r),&a+\sigma s\le r\le k(s).
		\end{cases}
	\end{equation}
	The two residuals are
	\[
	W_s-W_{rr}-\frac{N-1}{r}W_r-f(W)
	=\begin{cases}
		-f(q_c(Z)),&r<a+\sigma s,\\
		\left(\sigma-c+\dfrac{N-1}{r}\right)
		q_c'(k(s)-r),&a+\sigma s<r<k(s),
	\end{cases}
	\]
	and are nonpositive. At the free endpoint,
	\[
	W(s,k(s))=0,\qquad k'(s)=\sigma<c_*=-\mu W_r(s,k(s)).
	\]
	The central derivative is zero. Both $W_r$ and $W_s$ vanish at the
	joining sphere, so $W$ is $C^1$ and piecewise $C^{1,2}$, with no
	distributional interface contribution to its Laplacian.

	\emph{Step 2. Construction of the lower solution.}
	Set $k_0=a+Z$, choose $q_c(Z)<b<1$, and take
	\[
	h_{-,0}>k_0\sqrt{\frac b{b-q_c(Z)}},\qquad
	v_{-,0}(r)=b\left(1-\frac{r^2}{h_{-,0}^2}\right)
	\quad(0\le r\le h_{-,0}).
	\]
	This datum exceeds $q_c(Z)$ on $[0,k_0]$,
	has zero derivative at the center and negative derivative at the boundary.
	Since $f\in C^1([0,\infty))$, $f(0)=0$ and $f<0$ on $(1,\infty)$,
	there exists $C_f>0$ such that $f(s)\le C_fs$ for all $s\ge0$.
	Hence \cite[Proposition 4.4]{DG2012} gives a unique global radial
	classical solution $(v_-,h_-)$ with initial data
	$(v_{-,0},h_{-,0})$.
	The parabolic maximum principle gives $0<v_-\le1$
	in the positive domain.

	Since $W_r$ is continuous across the joining sphere,
	the subsolution inequality holds in the weak sense.
	Up to the first possible contact of $h_-$ and $k$,
	the parabolic comparison principle gives $W\le v_-$.
	At a first contact, we would have $(v_-)_r\le W_r$,
	and hence
	\[
	h_-'\ge-\mu W_r=c_*>\sigma=k',
	\]
	a contradiction. Thus
	\begin{equation}\label{eq:expanding-plateau}
		h_-(s)>k(s),\qquad
		v_-(s,r)\ge q_c(Z)
		\quad(0\le r\le a+\sigma s),\qquad s\ge0.
	\end{equation}

	Since $h_-(s)\to\infty$ and $0<v_-\le1$ in its positive
	domain, \cite[Theorem 3]{DLZ2016} yields
	$v_-(s,\cdot)\to V$ locally uniformly, where
	\[
	V''+\frac{N-1}{r}V'+f(V)=0,\qquad V'(0)=0.
	\]
	By \eqref{eq:expanding-plateau},
	$q_c(Z)\le V\le1$ on $[0,\infty)$.
	Hence
	\((r^{N-1}V')'=-r^{N-1}f(V)\le0\).
	Thus $V'\le0$ by \(V'(0)=0\). If $V\not\equiv1$, then $V(r_0)<1$
	for some $r_0>0$, and
	\(\inf_{r\ge r_0}f(V(r))>0\).
	Integrating the radial equation gives $V'(r)\le-Cr$
	for all sufficiently large $r$, contradicting the positive
	lower bound of $V$. Thus $V\equiv1$, and $(v_-,h_-)$
	is a spreading solution.
	
	By spreading of $u$, we can choose
	$T_0$ sufficiently large so that $\Omega(T_0)$ has a
	$C^{2,\alpha_0}$ boundary and
	\[
	\overline{B_{h_{-,0}}(0)}\subset\Omega(T_0),\qquad
	\inf_{B_{h_{-,0}}(0)}u(T_0,\cdot)>b.
	\]
	By Appendix~\ref{app:initial-sets}, the integrated identity
	\cite[(2.11)]{DMW2014} holds at every positive time.
	Subtracting the identity at $T_0$ from that at $t>T_0$
	gives the same identity with lower integration limit $T_0$
	and initial enthalpy $\mathfrak h(T_0)$.
	Thus, by uniqueness \cite[Theorem 3.5]{DG2012},
	we may restart the problem at $T_0$ with initial data
	$(\Omega(T_0),u(T_0,\cdot))$.
	The zero extension of $v_-$ is a weak solution by
	\cite[Theorem 2.3]{DG2012}.
	Hence the comparison principle in \cite[Theorem 4.3]{DG2012}
	yields the lower bound in \eqref{eq:radial-comparison}.

	\emph{Step 3. Construction of the upper solution.}
	For the upper bound, set
	\[
	\rho_0=\max_{\overline\Omega(T_0)}|x|,
	\]
	choose $h_{+,0}>\rho_0$, and use the radial initial value
	\[
	v_{+,0}(r)=\frac{M_0+1}{h_{+,0}^2-\rho_0^2}
	(h_{+,0}^2-r^2),\qquad0\le r\le h_{+,0},
	\]
	which is greater than $u(T_0)$ on $\overline\Omega(T_0)$.
	The same radial existence and comparison results give
	$(v_+,h_+)$ and the upper bound in
	\eqref{eq:radial-comparison}.
	By continuity, both comparison inequalities hold pointwise,
	and the domain inclusions follow.
	
	Since $v_-^0\le v_+^0$ and $(v_-,h_-)$ is a spreading
	solution, we have $h_+(s)\to\infty$ and
	$\liminf_{s\to\infty}v_+(s,\cdot)\ge1$ locally uniformly.
	Let $Y$ solve $Y'=f(Y)$ with
	$Y(0)>\max\{1,\|v_{+,0}\|_\infty\}$.
	Then $Y(s)\downarrow1$, and the parabolic maximum
	principle gives $v_+(s,r)\le Y(s)$.
	Consequently, $v_+(s,\cdot)\to1$ locally uniformly,
	so $(v_+,h_+)$ is a spreading solution.
\end{proof}

\subsection{Sharp radial trapping}\label{sec:sharp-trapping}

\begin{proposition}\label{prop:radial-trapping}
For the solutions in Proposition~\ref{prop:radial-comparison}, set
$\widehat h_\pm(t)=h_\pm(t-T_0)$. There are constants $H_\pm$ such that
\begin{equation}\label{eq:sharp-radial-bounds}
 \widehat h_\pm(t)=m(t)+H_\pm+o(1),\qquad
 \widehat h_-(t)\le R(t,\omega)\le\widehat h_+(t).
\end{equation}
Define $q_*^0(z)=q_*(z)$ for $z\ge0$ and $q_*^0(z)=0$ for $z<0$.
There exist $\varepsilon_\pm(t)\to0$ such that
\begin{equation}\label{eq:whole-space-sandwich}
 q_*^0(\widehat h_-(t)-|x|)-\varepsilon_-(t)
 \le u^0(t,x)\le
 q_*^0(\widehat h_+(t)-|x|)+\varepsilon_+(t)
\end{equation}
for every $x\in\R^N$ and every $t\ge T_0$.
\end{proposition}

\begin{proof}
	By \cite[Theorem 4.1]{DMZ2015}, both radial solutions satisfy
	\[
	\begin{aligned}
		\widehat h_\pm(t)
		&=c_*(t-T_0)-(N-1)\gamma_*\log(t-T_0)+\widehat H_\pm+o(1)\\
		&=m(t)+H_\pm+o(1),
	\end{aligned}
	\]
	where $H_\pm=\widehat H_\pm-c_*T_0$.
	The domain inclusions in Proposition~\ref{prop:radial-comparison}
	then give \eqref{eq:sharp-radial-bounds}.
	
	Moreover, by the same theorem and zero extension,
	\[
	\varepsilon_\pm(t):=
	\left\|v_\pm^0(t-T_0,\cdot)
	-q_*^0(\widehat h_\pm(t)-\cdot)\right\|_{L^\infty([0,\infty))}
	\longrightarrow0.
	\]
	Combining this with \eqref{eq:radial-comparison}
	gives \eqref{eq:whole-space-sandwich}.
\end{proof}

Combining \eqref{eq:sharp-radial-bounds} with
\eqref{eq:normal-angle} and \eqref{eq:spherical-first-bound},
we obtain, uniformly for $\omega\in\Sph$ and all
sufficiently large $t$,
\begin{equation}\label{eq:geometry}
	R(t,\omega)=m(t)+O(1),\qquad |\nablaS R(t,\omega)|\le C,
	\qquad |\nu-\omega|\le C/t,
	\qquad 0\le1-\nu\cdot\omega\le C/t^2.
\end{equation}

\subsection[Uniform regularity in physical boundary charts]{Uniform regularity in physical boundary charts}
\label{sec:uniform-regularity}
For the boundary limits we use physical coordinates obtained by
translation and rotation, with no spatial rescaling.
We write $\mathbf e_j$ for the $j$th standard basis vector.
For graph functions, $D'$ and $\Delta'$ denote the gradient and
Laplacian in the $N-1$ spatial arguments.
For \(0<\sigma<1\), we use the parabolic Hölder spaces
\[
\mathcal H^\sigma=C^{\sigma/2,\sigma},\qquad
\mathcal H^{1+\sigma}=C^{(1+\sigma)/2,1+\sigma},\qquad
\mathcal H^{2+\sigma}=C^{1+\sigma/2,2+\sigma},
\]
where the time exponent is listed first. For functions defined on the free boundary, these norms are taken in the time and tangential variables. Estimates on smaller closed cylinders are understood up to the free boundary, with fixed positive margins from the artificial lateral and initial-time faces of the larger cylinders.

In this subsection $A$ denotes a skew-symmetric matrix with
$\|A\|_{\mathrm{op}}\le1$. Write
\[
 X_A=Ax\cdot\nabla_x,\qquad b_A=-Ax\cdot\nu\quad\text{on }\Gamma(t).
\]
We use the radial geometry of Section~\ref{sec:radial-geometry}.

\begin{proposition}[Uniform boundary estimates]
	\label{prop:boundary-charts}
	For all sufficiently large times, uniformly on $\Gamma(t)$,
	\begin{equation}\label{eq:upper-speed}
		|\mathrm{II}|\le C,\qquad 0\le V_n=-\mu u_\nu\le C,\qquad
		0\le R_t\le C_R .
	\end{equation}
	Moreover, given $S,L>0$, for every sufficiently large
	$t_*$ and every $x_*\in\Gamma(t_*)$, put $R_*=|x_*|$
	and choose $Q\in O(N)$ with $Q\mathbf e_N=x_*/R_*$.
	In the fixed coordinates $t=t_*+\tau$, $x=x_*+Qy$,
	the boundary is given by $y_N=F(\tau,y')$ with $F(0,0)=0$
	and the interior below the graph.
	In the flattened coordinates $z'=y'$ and
	$z_N=y_N-F(\tau,y')$, the chart covers the closed strip
	$|\tau|\le S$, $|z'|\le L$, $-L\le z_N\le0$.
	Set
	\[
	W(\tau,z)=u\bigl(t_*+\tau,x_*+Q(z',F(\tau,z')+z_N)\bigr).
	\]
	With $\alpha_0$ from \eqref{eq:near-zero}, we have
	\begin{equation}
		R_*\|D'F\|_\infty+\|F\|_{\mathcal H^{2+\alpha_0}}
		+\|F_\tau\|_{\mathcal H^{1+\alpha_0}}
		+\|W\|_{\mathcal H^{2+\alpha_0}}\le C_{S,L},
		\label{eq:pre-graph-bounds}
	\end{equation}
	\begin{equation}
		\|b_A\|_{\mathcal H^{1+\alpha_0}}+
		\|X_Au\|_{\mathcal H^{1+\alpha_0}}\le C_{S,L}.
		\label{eq:rot-w-holder}
	\end{equation}
	Here $b_A$ and $X_Au$ are expressed in the flattened
	coordinates. The norms of $F$, $F_\tau$ and $b_A$ are
	taken in $(\tau,z')$, and those of $W$ and $X_Au$
	in $(\tau,z)$.
	All constants and time thresholds are independent of
	the center, $Q$ and $A$.
\end{proposition}

The proof of Proposition~\ref{prop:boundary-charts} is given in
Appendix~\ref{app:uniform-regularity}. Reflection controls the spatial
and rotational derivatives of the time integral of $u^0$. 
A boundary Harnack estimate followed by affine approximation
then yields the regularity of the graph and its normal
variation under rotations.

We record the reflection estimates and coordinate identities
used both in the proof and in the subsequent limit arguments.
Write $k_*=x_*/R_*$ and $\partial_i=Q\mathbf e_i\cdot\nabla_x$.
For a function $u$ of $x$, we write $u_i=\partial_i u$ and
$D'u=(\partial_1u,\ldots,\partial_{N-1}u)^{\mathsf T}$
in this fixed frame.
The gradients $D'_y$ and $D'_z$ are taken at fixed
$y_N$ and $z_N$, respectively.

\emph{Reflection estimates.}
We first derive a bound independent
of the size of the box. By \cite[Lemma 4.2]{DMW2014}, for $s>0$,
$x\in\Omega(s)\setminus K$ and any unit vector $\eta$,
\begin{subequations}
\begin{equation}\label{eq:rot-dmw-cone}
 \partial_\eta u(s,x)\le0
 \quad\text{if}\quad \eta\cdot(x-k)>0\quad\text{for every }k\in K.
\end{equation}
For $x=r\omega$ with $r\ge2D_0$, let $e\perp\omega$ be a unit vector
and put $\delta=2D_0/r$. The directions
$\eta_\pm=(\pm e+\delta\omega)/\sqrt{1+\delta^2}$ satisfy this condition
since $(\pm e+\delta\omega)\cdot(x-k)\ge2D_0-D_0\sqrt{1+\delta^2}>0$.
Using both signs in \eqref{eq:rot-dmw-cone} and taking the supremum
over $e$ bounds the tangential component of the gradient. Since
$Ax\perp\omega$ and $|Ax|\le r$, we obtain, with $u_r=\omega\cdot\nabla_xu$,
\begin{equation}\label{eq:rot-reflection-bound}
 |\nabla_xu-u_r\omega|\le\frac{2D_0}{r}(-u_r),\qquad
 |X_Au|\le2D_0(-u_r).
\end{equation}

Fix $L>0$ and take $t_*$ sufficiently large so that
$R_*-L\ge 2D_0$.
For any $s>0$ and $x\in\Omega(s)\cap B_L(x_*)$,
we have $r\ge R_*-L$ and $|\omega-k_*|\le2L/R_*$.
Thus $|\nabla_xu|\le\sqrt2(-u_r)$ and
$|u_N-u_r|\le|\omega-k_*|\,|\nabla_xu|$, so $-u_r\le2(-u_N)$
for large $R_*$. Projecting onto $k_*^\perp$ gives
$|D'u|\le |\nabla_xu-u_r\omega|+|u_r|\,|\omega-k_*|$.
Consequently,
\begin{equation}\label{eq:chart-cone}
	R_*|D'u|+|\nabla_xu|+|X_Au|\le C_L(-u_N),
\end{equation}
where $C_L$ is independent of $s$, the boundary center, $Q$ and $A$.
\end{subequations}

\emph{Graph coordinates and the transformed equation.}
For $x=x_*+Qy$ put $g(\tau,y)=|x|-R(t_*+\tau,x/|x|)$.
By \eqref{eq:spherical-first-bound}, on every fixed box with
$\omega=x/|x|$,
\begin{equation}\label{eq:pre-defining-gradient}
	\nabla_y g=Q^{\mathsf T}\bigl(\omega-|x|^{-1}\nablaS R\bigr)
	=\mathbf e_N+O(R_*^{-1}).
\end{equation}
In particular, $\partial_{y_N}g\ge1/2$ for all sufficiently large $t_*$.
Thus, for fixed $(\tau,y')$, the equation $g=0$ has at most
one root in the vertical interval of the box. In the chart of
Proposition~\ref{prop:boundary-charts} this root is $F(\tau,y')$,
and $g<0$ describes the interior. At $y'=0$ we have
$F(\tau,0)=R(t_*+\tau,k_*)-R_*$.

In the flattened coordinates introduced in
Proposition~\ref{prop:boundary-charts},
we have $W|_{z_N=0}=0$ and
\begin{equation}\label{eq:flattened-base}
 W_\tau-\Delta'_z W+2D'F\cdot D'_z W_N-(1+|D'F|^2)W_{NN}
 +(\Delta'F-F_\tau)W_N=f(W).
\end{equation}
Here $W_N=\partial_{z_N}W$ and $\Delta'_z$ denotes
the Laplacian in $z'$.
The local regularity of the free boundary
\cite[Corollary 3.16 and proof of Theorem 3.15]{DMW2014}
gives continuity of $F_\tau$, $D'F$ and $D'^2F$.
Together with the interior regularity of $u$, this
justifies the chain rule in $z_N<0$.

\section{Sharp spreading asymptotics}\label{sec:semiwave}

\subsection[Boundary-centered semi-wave limit]{Boundary-centered semi-wave limit}
\label{sec:boundary-profile}

\begin{proposition}\label{prop:boundary-profile}
For every $L>0$,
\[
 \sup_{\omega\in\Sph,\,0\le z\le L}
 |u(t,(R(t,\omega)-z)\omega)-q_*(z)|\longrightarrow0.
\]
Moreover, the radial derivatives satisfy
\[
 \sup_{\omega\in\Sph,\,0\le z\le L}
 \bigl|-\partial_r u(t,(R(t,\omega)-z)\omega)-q_*'(z)\bigr|
 \longrightarrow0,
\]
where $\partial_r u(t,r\omega)=\omega\cdot\nabla_xu(t,r\omega)$
and the derivative at $z=0$ is the inner trace.
Furthermore,
\[
 \sup_{\Gamma(t)}|-u_\nu-q_*'(0)|\longrightarrow0,\qquad
 \sup_{\Gamma(t)}|V_n-c_*|\longrightarrow0,\qquad
 \sup_{\Sph}|R_t-c_*|\longrightarrow0.
\]
For all sufficiently large times these quantities satisfy
$-u_\nu\ge q_*'(0)/2=c_*/(2\mu)$, $V_n\ge c_*/2$ and $R_t\ge c_*/2$.
\end{proposition}

\begin{proof}
\emph{Step 1. Compactness and passage to the limit.}
Let $t_n\to\infty$, $x_n=R_n\omega_n\in\Gamma(t_n)$, where
$R_n=R(t_n,\omega_n)$, and choose orthogonal $Q_n$ with
$Q_n\mathbf e_N=\omega_n$. In physical coordinates set
\begin{equation}\label{eq:extract-defining-function}
 D_n(\tau)=Q_n^{\mathsf T}(\Omega(t_n+\tau)-x_n),\qquad
 U_n(\tau,y)=u(t_n+\tau,x_n+Q_ny).
\end{equation}
By \eqref{eq:geometry}, $R_n\to\infty$.
On each fixed space-time box, Proposition~\ref{prop:boundary-charts}
and the graph description following \eqref{eq:pre-defining-gradient} give, for all large $n$,
\begin{equation}\label{eq:extract-root-signs}
 y\in D_n(\tau)\iff y_N<F_n(\tau,y'),\qquad
 F_n(\tau,0)=R(t_n+\tau,\omega_n)-R_n.
\end{equation}
The graphs agree on overlaps by the strict vertical monotonicity
in \eqref{eq:pre-defining-gradient}.

Put $W_n(\tau,z)=U_n(\tau,z',F_n(\tau,z')+z_N)$.
On each fixed window $|\tau|\le S$, $|z'|\le L$, $-L\le z_N\le0$,
\eqref{eq:pre-graph-bounds} gives
\begin{equation}\label{eq:planarizing-graphs}
 |F_n(\tau,z')-F_n(\tau,0)|\le |z'|\,\|D'F_n\|_\infty,\qquad
 \|D'F_n\|_\infty\le C_{S,L}/R_n,
\end{equation}
\begin{equation}\label{eq:extract-temperature-package}
 \|F_n\|_{\mathcal H^{2+\alpha_0}}+
 \|W_n\|_{\mathcal H^{2+\alpha_0}}\le C_{S,L}.
\end{equation}
Fix $0<\vartheta<\alpha_0$. By \eqref{eq:extract-temperature-package}
and compact embedding on smaller windows, a diagonal subsequence satisfies
\begin{equation}\label{eq:extract-graph-limit}
 F_n\to a(\tau),\qquad W_n\to W
 \quad\text{in }\mathcal H^{2+\vartheta}
 \text{ on every fixed window, up to }z_N=0.
\end{equation}
The limit of $F_n$ is independent of $z'$ by \eqref{eq:planarizing-graphs}.
Since $(F_n)_\tau(\tau,0)=R_t(t_n+\tau,\omega_n)$ by
\eqref{eq:extract-root-signs}, \eqref{eq:upper-speed} and
\eqref{eq:geometry} give
\begin{equation}\label{eq:extract-weak-graph-package}
 a(0)=0,\qquad 0\le a'\le C_R,\qquad |a(\tau)-c_*\tau|\le C
 \quad(\tau\in\R).
\end{equation}
Indeed, $m(t_n+\tau)-m(t_n)\to c_*\tau$ for each fixed $\tau$,
and the bound on $R-m$ is independent of time and direction.

Since $D'F_n,D'^2F_n\to0$ and $(F_n)_\tau\to a'$, passing to the
limit in \eqref{eq:flattened-base} gives
\[
 W_\tau-\Delta W-a'(\tau)W_N=f(W)\quad(z_N<0),\qquad
 W|_{z_N=0}=0.
\]
At $y=(z',F_n(\tau,z')+z_N)$ the chain rule gives
\begin{equation}\label{eq:extract-physical-gradient}
 D'_yU_n=D'_zW_n-D'F_n(W_n)_N,\qquad (U_n)_N=(W_n)_N.
\end{equation}
On $z_N=0$ we have $D'_zW_n=0$, so
$u_\nu=(1+|D'F_n|^2)^{1/2}(W_n)_N$ and
$V_n=(F_n)_\tau/(1+|D'F_n|^2)^{1/2}$.
Thus the Stefan law reads
$(F_n)_\tau=-\mu(1+|D'F_n|^2)(W_n)_N$ there.
By \eqref{eq:extract-graph-limit},
\begin{equation}\label{eq:eternal-physical-stefan}
 a'(\tau)=-\mu W_N(\tau,z',0).
\end{equation}

\emph{Step 2. One-dimensional reduction and far-field behavior.}
On each fixed window $|\tau|\le S$, $|z'|\le L$, $-L\le z_N\le0$, $y=(z',F_n(\tau,z')+z_N)$ satisfies \(|y|
\le 2L+C_{S,L}\) by
\eqref{eq:extract-temperature-package}. Thus, for all sufficiently
large $n$, the reflection estimate
\eqref{eq:chart-cone},
together with \eqref{eq:extract-physical-gradient} and
\eqref{eq:planarizing-graphs}, gives
\[
 |D'_zW_n|\le |D'_yU_n|+|D'F_n|\,|(W_n)_N|
 \le \frac{C_{S,L}}{R_n}|(W_n)_N|\le\frac{C_{S,L}}{R_n}.
\]
Hence \(D'_zW=0\) and $W=W(\tau,z_N)$ by letting \(n \to \infty\).

We now apply Proposition~\ref{prop:radial-trapping} along the central ray.
By \eqref{eq:sharp-radial-bounds} with $\bar L=H_+-H_-+1$ we have
$0\le R(t,\omega)-\widehat h_-(t)\le \bar L$ for all large $t$ and all $\omega$.
For each fixed $\tau\in\R$ and $D\ge0$, \eqref{eq:extract-root-signs}
gives, for all large $n$,
\[
 W_n(\tau,0,-D)
 =u\bigl(t_n+\tau,(R(t_n+\tau,\omega_n)-D)\omega_n\bigr).
\]
Applying \eqref{eq:whole-space-sandwich} at this point and using
the monotonicity of $q_*^0$, we obtain in the limit
\begin{equation}\label{eq:eternal-sandwich}
 q_*^0(D-\bar L)\le W(\tau,-D)\le1
 \qquad(\tau\in\R,\ D\ge0).
\end{equation}
Since $\bar L$ is independent of $\tau$ and $D$, it follows that
\begin{equation}\label{eq:eternal-far-field}
 \lim_{D\to\infty}\sup_{\tau\in\R}|W(\tau,-D)-1|=0.
\end{equation}

By \eqref{eq:eternal-sandwich}, $0\le W\le1$ and $W$ is positive
sufficiently far inside at every time. Since $f(0)=0$ and $f$ is
Lipschitz on $[0,1]$, the strong maximum principle gives $W>0$
for $z_N<0$. The parabolic Hopf lemma and
\eqref{eq:eternal-physical-stefan} give $W_N(\tau,0)<0$ and $a'(\tau)>0$.
Putting $U(\tau,y_N)=W(\tau,y_N-a(\tau))$, we obtain
\[
 U_\tau-U_{y_Ny_N}=f(U)\quad(y_N<a(\tau)),\qquad
 U(\tau,a(\tau))=0,\qquad a'(\tau)=-\mu U_{y_N}(\tau,a(\tau)).
\]
As $U(\tau,a(\tau)-D)=W(\tau,-D)$, \eqref{eq:eternal-far-field}
shows that $(U,a)$ is a bounded transition semi-wave connecting $1$
to $0$ in the sense of Liang and Zhou~\cite[Definition~1.1]{LiangZhou2019}.

\emph{Step 3. Identification of the limit and uniform convergence.}
The homogeneous reaction $f$ satisfies \eqref{eq:common-reaction},
and \eqref{eq:semiwave} supplies the required semi-wave $(c_*,q_*)$
with the same Stefan parameter $\mu$. The classification theorem of
Liang and Zhou~\cite[Theorem~2.1]{LiangZhou2019} therefore gives
\[
 a(\tau)=c_*\tau+a(0),\qquad
 U(\tau,y_N)=q_*(a(\tau)-y_N)\quad (y_N\le a(\tau)).
\]
By \eqref{eq:extract-weak-graph-package}, $a(0)=0$.
Every subsequence thus has a further subsequence with the same limits
in \eqref{eq:extract-graph-limit}. Consequently, for the full sequence,
\begin{equation}\label{eq:unique-boundary-limit}
 F_n\to c_*\tau,\qquad W_n\to q_*(-z_N)
 \quad\text{in }\mathcal H^{2+\vartheta}
 \text{ on every fixed window, up to }z_N=0.
\end{equation}
At $\tau=0$ we have $F_n(0,0)=0$. Hence, uniformly for $0\le z\le L$,
\[
 \begin{aligned}
 u(t_n,(R_n-z)\omega_n)&=W_n(0,0,-z)\to q_*(z),\\
 -\partial_r u(t_n,(R_n-z)\omega_n)&=-(W_n)_N(0,0,-z)\to q_*'(z).
 \end{aligned}
\]
Also $R_t(t_n,\omega_n)=(F_n)_\tau(0,0)\to c_*$ by
\eqref{eq:extract-root-signs} and \eqref{eq:unique-boundary-limit}.
Since the boundary centers were arbitrary, these limits are uniform
in direction. By \eqref{eq:geometry} and the Stefan law,
$V_n=R_t(\nu\cdot\omega)\to c_*$ and $-u_\nu=V_n/\mu\to q_*'(0)$
uniformly on $\Gamma(t)$. The lower bounds follow since $c_*>0$.
\end{proof}

\begin{proposition}\label{prop:whole-profile}
The profile relative to the current boundary holds on the whole domain:
\begin{equation}\label{phase:whole-E}
 E(t):=\sup_{\omega\in\Sph}\sup_{0\le r\le R(t,\omega)}
 |u(t,r\omega)-q_*(R(t,\omega)-r)|\longrightarrow0.
\end{equation}
\end{proposition}
\begin{proof}
With $\bar L$ as in the preceding proof, radial trapping gives
$0\le R(t,\omega)-\widehat h_-(t)\le \bar L$ for all large $t$.
Fix $L>\bar L$ and write $z=R(t,\omega)-r$. On $0\le z\le L$ use
Proposition~\ref{prop:boundary-profile}. On $z\ge L$ the full radial
sandwich gives
\[
 q_*(L-\bar L)-\varepsilon_-(t)\le u(t,r\omega)
 \le1+\varepsilon_+(t),\qquad q_*(L)\le q_*(z)\le1.
\]
The error there is at most
$1-q_*(L-\bar L)+\max\{\varepsilon_-(t),\varepsilon_+(t)\}$.
First let $t\to\infty$ and then $L\to\infty$. The latter region
also contains the origin, so the conclusion includes $r=0$ uniformly
in the directional reference profile.
\end{proof}

\subsection{Convergence of the directional phase}\label{sec:phase}
Set
\begin{equation}\label{phase:def-m-s}
	s(t,\omega):=R(t,\omega)-m(t),
\end{equation}
with $m(t)$ defined in \eqref{eq:log-coefficient}.
Since $\nablaS s=\nablaS R$, the bounds in
\eqref{eq:geometry} give, for all sufficiently large $t$,
\begin{equation}\label{phase:bounded-lip}
	\|s(t,\cdot)\|_\infty\le C_s,\qquad
	\operatorname{Lip}_{\Sph}s(t,\cdot)\le L_0,
\end{equation}
where the Lipschitz seminorm uses geodesic distance.
We next show that $s(t,\cdot)$ converges uniformly
to a unique limiting phase as $t\to\infty$.

\begin{proposition}\label{prop:phase}
There is a unique $s_\infty\in\operatorname{Lip}(\Sph)$, with
$\operatorname{Lip}_{\Sph}s_\infty\le L_0$, such that
\begin{equation}\label{phase:final}
 R(t,\omega)=c_*t-(N-1)\gamma_*\log t+s_\infty(\omega)+o(1)
\end{equation}
uniformly in $\omega\in\Sph$ as $t\to\infty$.
\end{proposition}

\begin{proof}
\emph{Step 1. Estimates for enclosing balls.}
Fix $y\in\R^N$ and, for all sufficiently large $t$, let
\[
 H_y(t)=\max_{x\in\overline{\Omega(t)}}|x-y|
       =\max_{\omega\in\Sph}|R(t,\omega)\omega-y|.
\]
Our first goal is to prove that $H_y(t)-m(t)$
converges as $t\to\infty$ for every fixed $y$.
Since $|r\omega-y|=r-y\cdot\omega+O_y(t^{-1})$ uniformly for
$r\ge c_*t/2$, \eqref{eq:geometry} gives
\begin{equation}\label{phase:ball-expansion}
 H_y(t)-m(t)=\max_{\omega\in\Sph}
 \bigl(s(t,\omega)-y\cdot\omega\bigr)+O_y(t^{-1}).
\end{equation}
We also have
\begin{equation}\label{phase:ball-temperature}
 u(t,x)\le q_*\bigl(H_y(t)-|x-y|\bigr)+o(1)
 \qquad\text{uniformly for }x\in\overline{\Omega(t)}.
\end{equation}
Indeed, for $x=r\omega$ with $r\ge c_*t/2$, the same expansion gives
\[
 H_y(t)-|x-y|\ge |R(t,\omega)\omega-y|-|r\omega-y|
 \ge R(t,\omega)-r-C_y/t.
\]
Thus Proposition~\ref{prop:whole-profile} and the monotonicity and
uniform continuity of $q_*$ give \eqref{phase:ball-temperature} in this
region. For $r<c_*t/2$, the argument of $q_*$ in \eqref{phase:ball-temperature}
tends to infinity uniformly, while $u\le1+E(t)$ by \eqref{phase:whole-E}.

\emph{Step 2. Construction of a radial supersolution.}
Let $(v,h)=(v_-,h_-)$ be the radial spreading solution constructed in
the proof of Proposition~\ref{prop:radial-comparison}. Its initial
datum is strictly decreasing in the radius and takes values in
$[0,1]$. The maximum principle gives $0<v\le1$ in the interior.
We shall also use $v_r(\tau,r)<0$ for $\tau>0$ and $0<r<h(\tau)$.
Indeed, for a unit vector $e$, reflect the cap $x\cdot e>r$ of the
expanding ball across the fixed plane $x\cdot e=r$. Reflection
decreases $|x|$ in this cap, so the reflected solution dominates
on the parabolic boundary, strictly on the sphere where $x\cdot e>r$.
The strong maximum principle and the Hopf
lemma at $re$ on the plane give the strict derivative inequality,
as in \cite[p.~776]{DMZ2015}.

By \cite[Theorem~4.1]{DMZ2015}, for some $H_*\in\R$,
\[
 h(\tau)=m(\tau)+H_*+o(1),\qquad h'(\tau)\to c_*,\qquad
 \sup_{0\le r\le h(\tau)}|v(\tau,r)-q_*(h(\tau)-r)|\to0.
\]
Applying Proposition~\ref{prop:boundary-profile} to this radial
spreading solution gives $-v_r(\tau,h(\tau)-z)\to q_*'(z)$ uniformly
on each fixed interval $0\le z\le L$. See also the boundary
compactness argument in \cite[proof of Lemma~4.7]{DMZ2015}.

By \eqref{eq:common-reaction}, choose $\lambda>0$ and $0<\delta<1/2$
such that $f'\le-2\lambda$ on $[1-\delta,1+\delta]$. There is a
constant $p>0$ such that for all sufficiently large $\tau$,
\begin{equation}\label{phase:ball-slope}
 v(\tau,r)\le1-\delta\quad\Longrightarrow\quad -v_r(\tau,r)\ge p.
\end{equation}
In fact, choose $L$ with $q_*(L)>1-\delta/2$. The uniform profile
limit for $v$ then forces $h(\tau)-r\le L$ whenever $v\le1-\delta$.
By the derivative convergence we may take $p=\frac12\min_{[0,L]}q_*'>0$.

As in the one-dimensional comparison of \cite{DMZ2014}, we couple
a decaying amplitude perturbation with a shift of the front.
Here we shift the radial argument of $v$. Fix $0<\varepsilon<\delta$
and, for $t\ge T$, set
\[
 b(t)=\varepsilon e^{-\lambda(t-T)},\qquad \tau=S+t-T.
\]
For $r=|x-y|$ define
\begin{equation}\label{phase:ball-super}
 \bar h(t)=h(\tau)-Bb(t),\qquad
 \bar v(t,r)=(1+b(t))v\bigl(\tau,r+Bb(t)\bigr),
 \quad 0\le r\le\bar h(t).
\end{equation}
Here $B>0$ will be fixed independently of $S,T,\varepsilon$.
For a given $B$, take $S$ so large that $h(S)>B\delta$ and both
$0<h'\le2c_*$ and \eqref{phase:ball-slope} hold on $[S,\infty)$.
Then $\bar h(t)>0$ and $\bar v(t,\bar h(t))=0$.

Write $\rho=r+Bb(t)$ and evaluate $v$ and $v_r$ at $(\tau,\rho)$.
Since $\rho_t=-\lambda Bb$ and $1/r-1/\rho=Bb/(r\rho)$,
the radial equation gives, for $0<r<\bar h(t)$,
\begin{equation}\label{phase:ball-residual}
 \bar v_t-\Delta\bar v-f(\bar v)
 =(1+b)Bb\left(\lambda+\frac{N-1}{r\rho}\right)(-v_r)
 -\lambda bv+(1+b)f(v)-f((1+b)v).
\end{equation}
The curvature term is nonnegative. If $v\ge1-\delta$, both $v$ and
$(1+b)v$ belong to $[1-\delta,1+\delta]$. Thus $f(v)\ge0$ and
$f(v)-f((1+b)v)\ge2\lambda bv$, so the last three terms together
are at least $\lambda bv$. If $v\le1-\delta$, those terms are bounded
below by $-Cb$ with $C$ depending only on $\lambda$ and
$\|f\|_{C^1([0,2])}$, while the first term is at least $\lambda Bpb$
by \eqref{phase:ball-slope}.
At the boundary, $h'(\tau)=-\mu v_r(\tau,h(\tau))$ gives
\begin{equation}\label{phase:ball-stefan}
 \bar h'+\mu\bar v_r(t,\bar h(t))
 =b\bigl(\lambda B-h'(\tau)\bigr)\ge b(\lambda B-2c_*).
\end{equation}
Fix $B$ with $\lambda B>\max\{C/p,2c_*\}$.
The left-hand side of \eqref{phase:ball-residual} is then
strictly positive away from the center, and the Stefan
inequality is strict on the sphere.

\emph{Step 3. Comparison and convergence of $H_y(t)-m(t)$.}
Keep $y$ and $\varepsilon$ fixed. For each sufficiently large $T$,
choose $S$ by
\[
 h(S)=H_y(T)+(B+1)\varepsilon.
\]
Then $\bar h(T)=H_y(T)+\varepsilon$ by \eqref{phase:ball-super}.
Also $S=T+O_y(1)$, since $H_y(T)-h(T)=O_y(1)$ and $h'\to c_*>0$.
For $x\in\overline{\Omega(T)}$ put $d=H_y(T)-|x-y|\ge0$.
Since $h(S)-(|x-y|+B\varepsilon)=d+\varepsilon$, the radial profile
limit gives, uniformly in $x$ as $T\to\infty$,
\[
 \bar v(T,|x-y|)=(1+\varepsilon)q_*(d+\varepsilon)+o(1).
\]
The continuous function $(1+\varepsilon)q_*(d+\varepsilon)-q_*(d)$ is
positive for $d\ge0$ and tends to $\varepsilon$ as $d\to\infty$.
Its infimum is therefore positive. 
Hence, by \eqref{phase:ball-temperature} and
$\bar h(T)=H_y(T)+\varepsilon$, for all sufficiently
large $T$ we have
\[
\overline{\Omega(T)}\subset B_{\bar h(T)}(y),
\qquad
u(T,x)<\bar v(T,|x-y|)
\quad\text{for all }x\in\overline{\Omega(T)}.
\]

We next prove that $H_y(t)<\bar h(t)$ for all $t\ge T$.
Suppose otherwise. By continuity, there exists a first
time $t_0>T$ such that $H_y(t_0)=\bar h(t_0)$.
For $T\le t<t_0$, we have $H_y(t)<\bar h(t)$, so
$w(t,x)=\bar v(t,|x-y|)-u(t,x)$ is positive on $\Gamma(t)$.
We claim that
\[
w(t,x)>0 \qquad
(T\le t<t_0,\ x\in\overline{\Omega(t)}).
\]
Suppose otherwise. By \eqref{eq:radial-domain} and
the continuity of $R$ and $w$, the function
\(t\mapsto\min_{x\in\overline{\Omega(t)}}w(t,x)\)
is continuous. Since $w$ is strictly positive at $t=T$
and on $\Gamma(t)$ for $T\le t<t_0$, there exist a first
time $t_1\in(T,t_0)$ and a point $x_1\in\Omega(t_1)$
such that
\[
w(t_1,x_1)=0,\qquad
w(t_1,x)\ge0\quad\text{for all }x\in\overline{\Omega(t_1)}.
\]
If $x_1\ne y$, then at $(t_1,x_1)$ we have
\(w_t\le0\) and \(\Delta w\ge0\).
On the other hand, since $\bar v=u$ at this point,
\eqref{phase:ball-residual} gives \(w_t-\Delta w>f(\bar v)-f(u)=0\),
a contradiction.
If $x_1=y$, then
\(\bar v_r(t_1,0+)
=(1+b(t_1))v_r(S+t_1-T,Bb(t_1))<0\).
Since $w(t_1,\cdot)$ attains its minimum at $y$,
taking the one-sided directional derivatives along
$e$ and $-e$ for any unit vector $e$ gives
\(\bar v_r(t_1,0+)-\nabla u(t_1,y)\cdot e\ge0\) and \(\bar v_r(t_1,0+)+\nabla u(t_1,y)\cdot e\ge0\).
Adding these inequalities yields
$\bar v_r(t_1,0+)\ge0$, again a contradiction.
This proves the claim. By continuity,
$w(t_0,x)\ge0$ for all $x\in\overline{\Omega(t_0)}$.

Since $H_y(t_0)=\bar h(t_0)$, choose $\omega_0\in\Sph$
such that \(x_0=R(t_0,\omega_0)\omega_0\) and \(|x_0-y|=H_y(t_0)=\bar h(t_0)\).
Since $\Omega(t_0)\subset B_{\bar h(t_0)}(y)$,
the two boundaries are tangent at $x_0$ with the same
outward unit normal \(\nu=(x_0-y)/|x_0-y|\).
As $w(t_0,\cdot)\ge0$ in $\overline{\Omega(t_0)}$
and $w(t_0,x_0)=0$, we have \(\partial_\nu w(t_0,x_0)
=\bar v_r(t_0,\bar h(t_0))-\partial_\nu u(t_0,x_0)
\le0\).
Hence, by the Stefan law and \eqref{phase:ball-stefan},
\[
V_n(t_0,x_0)
=-\mu\partial_\nu u(t_0,x_0)
\le-\mu\bar v_r(t_0,\bar h(t_0))
<\bar h'(t_0).
\]
On the other hand, keeping $\omega_0$ fixed, we have \(\bar h(t)-|R(t,\omega_0)\omega_0-y|>0\) for \(T\le t<t_0\)
with equality at $t=t_0$. Taking the left derivative
at $t=t_0$ gives
\[
\bar h'(t_0)
\le\left.\frac{d}{dt}
|R(t,\omega_0)\omega_0-y|\right|_{t=t_0}
=R_t(t_0,\omega_0)\,\omega_0\cdot\nu
=V_n(t_0,x_0),
\]
a contradiction.
Thus
\[
H_y(t)<\bar h(t)<h(S+t-T)
\qquad\text{for all }t\ge T.
\]

Since $S-T$ is bounded and $h'\to c_*$, the mean value theorem gives
\[
 h(S+t-T)-h(t)=c_*(S-T)+o(1)=h(S)-h(T)+o(1)
\]
uniformly for $t\ge T$ as $T\to\infty$. Consequently,
\begin{equation}\label{phase:ball-future}
 \sup_{t\ge T}\bigl(H_y(t)-h(t)\bigr)
 \le H_y(T)-h(T)+(B+1)\varepsilon+o(1).
\end{equation}
Taking the lower limit as $T\to\infty$ in
\eqref{phase:ball-future}, we obtain
\[
\limsup_{t\to\infty}\bigl(H_y(t)-h(t)\bigr)
\le
\liminf_{t\to\infty}\bigl(H_y(t)-h(t)\bigr)
+(B+1)\varepsilon.
\]
Since $B$ is independent of $\varepsilon$,
letting $\varepsilon\downarrow0$ proves that
$H_y(t)-h(t)$ converges as $t\to\infty$.
Since $h(t)-m(t)\to H_*$, we conclude that \(\lim_{t\to\infty}\bigl(H_y(t)-m(t)\bigr)\) exists for every \(y\in\R^N\).

\emph{Step 4. Recovery of the directional phase.}
Fix $\omega_0\in\Sph$ and take $y=-M\omega_0$ with $M>0$ fixed.
Writing $\theta=\operatorname{dist}_{\Sph}(\omega,\omega_0)$, we have
by \eqref{phase:ball-expansion}

\[
	H_{-M\omega_0}(t)-m(t)
	=\max_{\omega\in\Sph}
	\bigl(s(t,\omega)+M\cos\theta\bigr)
	+O_M(t^{-1}).
\]
By \eqref{phase:bounded-lip}, we have
\[
 s(t,\omega)-M(1-\cos\theta)
 \le s(t,\omega_0)+L_0\theta-\frac{2M}{\pi^2}\theta^2
 \le s(t,\omega_0)+\frac{\pi^2 L_0^2}{8M}.
\]
Using \eqref{phase:ball-expansion} for the upper bound and evaluating
the distance at $R(t,\omega_0)\omega_0$ for the lower bound gives
\[
 0\le H_{-M\omega_0}(t)-m(t)-M-s(t,\omega_0)
 \le \frac{\pi^2 L_0^2}{8M}+O_M(t^{-1}).
\]
For fixed $M$, $H_{-M\omega_0}(t)-m(t)$ converges by Step~3.
Thus the upper and lower limits of $s(t,\omega_0)$ as $t\to\infty$
differ by at most $\pi^2L_0^2/(8M)$. Now let $M\to\infty$.
By \eqref{phase:bounded-lip} and compactness of the sphere,
the convergence is uniform and $\operatorname{Lip}_{\Sph}s_\infty\le L_0$.
\end{proof}

\subsection[Physical derivative convergence]{Physical derivative convergence}
\label{sec:physical-derivatives}

We now use the convergence in \eqref{eq:unique-boundary-limit}
to recover spatial derivatives in the physical coordinates of
Section~\ref{sec:uniform-regularity}.
\begin{proposition}\label{prop:physical-c2}
Let $X(t,\omega,z)=(R(t,\omega)-z)\omega$. For every fixed $L>0$,
\begin{equation}\label{eq:physical-c2-convergence}
 \sup_{\omega\in\Sph,\,0\le z\le L}
 \left(|u(t,X)-q_*(z)|+|\nabla_xu(t,X)+q_*'(z)\omega|
 +\|D_x^2u(t,X)-q_*''(z)\omega\otimes\omega\|\right)
 \longrightarrow0.
\end{equation}
At $z=0$ the derivatives are inner traces.
The same convergence holds at $x-z\nu(t,x)$ with
$\omega$ replaced by $\nu(t,x)$, uniformly for $x\in\Gamma(t)$ and
$0\le z\le L$.
\end{proposition}
\begin{proof}
Take any sequence of centers and radial frames as in the proof of
Proposition~\ref{prop:boundary-profile} in Section~\ref{sec:semiwave}.
By \eqref{eq:unique-boundary-limit}, $F_n\to c_*\tau$ and
$W_n\to q_*(-z_N)$ in $\mathcal H^{2+\vartheta}$ for every
$0<\vartheta<\alpha_0$ on each fixed window, up to $z_N=0$.
In particular, $D'F_n,D'^2F_n\to0$ uniformly there.

To recover physical derivatives one must include the graph Hessian.
For $i,j<N$ the exact formulas are
\begin{align*}
 (U_n)_{ij}&=(W_n)_{ij}-(F_n)_j(W_n)_{iN}-(F_n)_i(W_n)_{jN}
 +(F_n)_i(F_n)_j(W_n)_{NN}-(F_n)_{ij}(W_n)_N,\\
 (U_n)_{iN}&=(W_n)_{iN}-(F_n)_i(W_n)_{NN},\qquad
 (U_n)_{NN}=(W_n)_{NN},\\
 (U_n)_\tau&=(W_n)_\tau-(F_n)_\tau(W_n)_N.
\end{align*}
Combining these identities with \eqref{eq:extract-physical-gradient}
and \eqref{eq:unique-boundary-limit} at $y_N=F_n(\tau,y')+z_N$ gives
\[
 \nabla_y U_n\longrightarrow-q_*'(-z_N)\mathbf e_N,\qquad
 D_y^2 U_n\longrightarrow q_*''(-z_N)\mathbf e_N\otimes\mathbf e_N
\]
uniformly on smaller closed windows.
Recall that \(U_n(\tau,y)=u(t_n+\tau,x_n+Q_ny)\).
Since $\nabla_xu=Q_n\nabla_yU_n$ and
$D_x^2u=Q_nD_y^2U_nQ_n^{\mathsf T}$,
using $Q_n\mathbf e_N=\omega_n$ and $F_n(0,0)=0$,
evaluation at $\tau=0$, $y=-z\mathbf e_N$ gives
\eqref{eq:physical-c2-convergence}.

It remains to prove the same convergence along the inward normal
segments. For $0\le z\le L$, consider the point
$x=x_n-z\nu(t_n,x_n)$. Since $x=x_n+Q_ny$ and $Q_n$ is
orthogonal, its local coordinates are
$y=-zQ_n^{\mathsf T}\nu(t_n,x_n)$.
By \eqref{eq:geometry}, $|y'|=O(z/R_n)$ and
$y_N=-z+O(z/R_n^2)$. As $F_n(0,0)=0$, the slope estimate
\eqref{eq:planarizing-graphs} gives, uniformly for $0\le z\le L$,
\[
y_N-F_n(0,y')=-z+O_L(z/R_n^2).
\]
For large $n$ this is negative for every $z>0$ in the segment.
The whole segment therefore lies in the closed strip of depth $L+1$.
The same derivative limits there, together with
$|\nu(t_n,x_n)-\omega_n|\to0$, give the assertion along the normal,
including the trace at $z=0$.
\end{proof}

Propositions~\ref{prop:whole-profile}, \ref{prop:phase} and
\ref{prop:physical-c2}, together with the slope and velocity limits in
Proposition~\ref{prop:boundary-profile}, complete the proof of
Theorem~\ref{thm:asymptotics}.

\section{Rotational rigidity and convexity of level sets}\label{sec:rotational-rigidity}

\subsection[Rotational variations and the limiting system]{Rotational variations and the limiting system}\label{sec:rotations}

We now interpret the quantities estimated in \eqref{eq:rot-w-holder}
as variations under rotations. For $A^{\mathsf T}=-A$ with
$\|A\|_{\mathrm{op}}\le1$, let
\[
Q_\varepsilon=e^{\varepsilon A},\qquad
\Phi_\varepsilon(x)=Q_\varepsilon x,\qquad
X_A=Ax\cdot\nabla_x.
\]
Rotating both $u$ and its domain gives the family
\begin{equation}\label{eq:rot-family}
	u_\varepsilon(t,x)=u(t,\Phi_\varepsilon(x)),\qquad
	\Omega_\varepsilon(t)=\Phi_{-\varepsilon}(\Omega(t)).
\end{equation}
The Stefan problem is invariant under rotations.
Indeed, writing $y=Q_\varepsilon x$, we have
$\nabla_xu_\varepsilon=Q_\varepsilon^{\mathsf T}\nabla_yu$,
$\Delta_xu_\varepsilon=\Delta_yu$ and
$(u_\varepsilon)_t=u_t(t,y)$ by orthogonality.
Thus $(u_\varepsilon)_t-\Delta u_\varepsilon=f(u_\varepsilon)$
in $\Omega_\varepsilon(t)$.
For $x\in\partial\Omega_\varepsilon(t)$, we have $y\in\Gamma(t)$
and hence $u_\varepsilon(t,x)=u(t,y)=0$.
Moreover, $\nu_\varepsilon=Q_\varepsilon^{\mathsf T}\nu$, so
$\partial_{\nu_\varepsilon}u_\varepsilon
=(Q_\varepsilon^{\mathsf T}\nabla u)
\cdot(Q_\varepsilon^{\mathsf T}\nu)=u_\nu$.
For any smooth boundary trajectory $y(t)\in\Gamma(t)$,
the corresponding trajectory
$x(t)=Q_\varepsilon^{\mathsf T}y(t)$ satisfies
$V_{n,\varepsilon}=x'(t)\cdot\nu_\varepsilon
=y'(t)\cdot\nu=V_n$.
Consequently, $V_{n,\varepsilon}
=-\mu\partial_{\nu_\varepsilon}u_\varepsilon$,
and every member of \eqref{eq:rot-family} solves the Stefan problem
	with the correspondingly rotated initial data.

At a fixed interior point $x\in\Omega(t)$ the variation of $u$ is
\[
w_A(t,x)=\left.\partial_\varepsilon u_\varepsilon(t,x)\right|_0
=X_Au(t,x).
\]
For $x\in\Gamma(t)$ the corresponding point on the rotated
boundary is $\Phi_{-\varepsilon}(x)$. Its variation vector
$Z_A=\left.\partial_\varepsilon\Phi_{-\varepsilon}(x)\right|_0=-Ax$
has the decomposition
\begin{equation}\label{eq:rot-normal-displacement}
	Z_A=b_A\nu+T_A,\qquad b_A=-Ax\cdot\nu,\qquad T_A\in T_x\Gamma(t).
\end{equation}
Thus $b_A$ is the normal variation of the free boundary
under rotations.

	\emph{The linearized system on the moving domain.}
	Let $D_t^{\mathrm{nor}}$ denote differentiation along the space-time
	vector $(1,V_n\nu)$, which is tangent to the space-time free boundary
	$\{(t,x):x\in\Gamma(t)\}$.
	For all sufficiently large times the pair $(w_A,b_A)$ satisfies
	\begin{numcases}{}
		(\partial_t-\Delta)w_A=f'(u)w_A
		& in $\Omega(t)$, \label{eq:rot-bulk}\\
		w_A+u_\nu b_A=0
		& on $\Gamma(t)$, \label{eq:rot-dirichlet-variation}\\
		D_t^{\mathrm{nor}}b_A
		=-\mu\bigl(\partial_\nu w_A+u_{\nu\nu}b_A\bigr)
		& on $\Gamma(t)$. \label{eq:rot-dynamic-normal}
	\end{numcases}
	The interior equation holds in distributions, and all traces of
	$u$ and its derivatives are taken from the inner side.
	
	Indeed, since $A$ is fixed and skew-symmetric, $[\Delta,X_A]=0$.
	Applying $X_A$ to the equation for $u$ gives \eqref{eq:rot-bulk}.
	On $\Gamma(t)$ we have $\nabla_xu=u_\nu\nu$, so
	\eqref{eq:rot-normal-displacement} gives
	$w_A=-Z_A\cdot\nabla_xu=-u_\nu b_A$.
	To derive \eqref{eq:rot-dynamic-normal}, we work in a physical
	boundary chart of Proposition~\ref{prop:boundary-charts}.
	With $t=t_*+\tau$, write
	\[
	X(\tau,y')=x_*+Q\bigl(y',F(\tau,y')\bigr),\qquad
	\nu=\frac{Q(-D'F,1)}{\sqrt{1+|D'F|^2}},\qquad
	V_n=\frac{F_\tau}{\sqrt{1+|D'F|^2}}.
	\]
	We identify boundary functions with their pullbacks under this
	parametrization. In these coordinates,
	\[
	D_t^{\mathrm{nor}}=\partial_\tau-a\cdot D',
	\qquad
	a=\frac{F_\tau D'F}{1+|D'F|^2},
	\]
	since
	\[
	D_t^{\mathrm{nor}}X
	=X_\tau-\sum_{j=1}^{N-1}a_jX_j
	=\frac{F_\tau}{1+|D'F|^2}Q(-D'F,1)
	=V_n\nu=-\mu\nabla_xu,
	\]
	where $X_j=\partial_{y_j}X$ and the last equality follows from
	the Stefan condition.
	By the chain rule, this expression agrees with
	$D_t^{\mathrm{nor}}g=\bar g_t+V_n\partial_\nu \bar g$
	in physical coordinates for any $C^1$ extension $\bar g$ of $g$, where \(g\)
	is a function defined on the space-time free boundary
	$\{(t,x):x\in\Gamma(t)\}$.
	
	By \eqref{eq:pre-graph-bounds}, $D'^2F$ and $D'F_\tau$ are
	continuous, so $\nu$ and $b_A$ are $C^1$ in $(\tau,y')$ and
	$D'a$ is continuous. For $1\le i\le N-1$, we have \(D_t^{\mathrm{nor}}X_i
	=\partial_{y_i}(D_t^{\mathrm{nor}}X)
	+\sum_{j=1}^{N-1}(\partial_{y_i}a_j)X_j.\)
	The last sum is tangent to $\Gamma(t)$. Differentiating
	$\nu\cdot X_i=0$ along the normal motion therefore gives
	\[
	\begin{aligned}
		D_t^{\mathrm{nor}}\nu\cdot X_i
		&=-\nu\cdot D_t^{\mathrm{nor}}X_i\\
		&=-\nu\cdot\partial_{y_i}(D_t^{\mathrm{nor}}X)
		=\mu D_x^2u[\nu,X_i].
	\end{aligned}
	\]
	Here the inner Hessian trace exists by
	\eqref{eq:pre-graph-bounds} and the inverse change of variables.
	Since $|\nu|=1$ and the vectors $X_i$ span the tangent space,
	we obtain
	\[
	D_t^{\mathrm{nor}}\nu
	=\mu\bigl(D_x^2u\,\nu-u_{\nu\nu}\nu\bigr).
	\]
	At $x=X(\tau,y')$, skew-symmetry and $\nabla_xu=u_\nu\nu$ give
	\[
	\partial_\nu w_A
	=A\nu\cdot\nabla_xu+D_x^2u[AX,\nu]
	=D_x^2u[AX,\nu].
	\]
	Differentiating $b_A=-AX\cdot\nu$ and using $A\nu\cdot\nu=0$,
	we conclude that
	\[
	\begin{aligned}
		D_t^{\mathrm{nor}}b_A
		&=-V_n A\nu\cdot\nu-AX\cdot D_t^{\mathrm{nor}}\nu\\
		&=-\mu\bigl(D_x^2u[AX,\nu]-u_{\nu\nu}AX\cdot\nu\bigr)\\
		&=-\mu\bigl(\partial_\nu w_A+u_{\nu\nu}b_A\bigr),
	\end{aligned}
	\]
	which proves \eqref{eq:rot-dynamic-normal}.
	
	\emph{Boundary-centered coordinates.}
	We now study the limit of
	\eqref{eq:rot-bulk}--\eqref{eq:rot-dynamic-normal}
	near the free boundary as $t\to\infty$. Let $t_n\to\infty$,
	$x_n=R_n\omega_n\in\Gamma(t_n)$ with $R_n=R(t_n,\omega_n)$,
	and choose a unit vector $e_n\perp\omega_n$. Set
	\[
	A_n=e_n\otimes\omega_n-\omega_n\otimes e_n,\qquad
	w_n=X_{A_n}u,\qquad b_n=-A_nx\cdot\nu.
	\]
	Then $A_n\omega_n=e_n$ and $\|A_n\|_{\mathrm{op}}=1$.
	As in \eqref{eq:rot-family}, the rotations are about the spatial
	origin, so $A_nx_n=R_ne_n$.
	
	Choose $Q_n\in O(N)$ with $Q_n\mathbf e_N=\omega_n$ and
	$Q_n\mathbf e_1=e_n$. In the coordinates of
	\eqref{eq:extract-defining-function}--\eqref{eq:extract-root-signs},
	use the inward depth $z=F_n(\tau,y')-y_N$. Writing
	\[
	t=t_n+\tau,\qquad x=x_n+Q_n\bigl(y',F_n(\tau,y')-z\bigr),
	\]
	we set $\widetilde w_n(\tau,y',z)=w_n(t,x)$ for $z\ge0$ in the chart and
	$\widetilde b_n(\tau,y')=b_n(t,x)$ at $z=0$.

\begin{proposition}[Rotational compactness]\label{prop:rotation-compactness}
	Along a subsequence we have
	\begin{equation}\label{eq:rot-compactness-convergence}
		\begin{aligned}
			\widetilde w_n&\longrightarrow w,&
			\nabla_{y',z}\widetilde w_n&\longrightarrow\nabla_{y',z}w,\\
			\widetilde b_n&\longrightarrow b,&
			\nabla'\widetilde b_n&\longrightarrow\nabla'b,
		\end{aligned}
	\end{equation}
	locally uniformly up to $z=0$, including the inner traces.
		The limit satisfies
	\begin{equation}\label{eq:rot-limit-system}
		\begin{cases}
			w_\tau=\Delta_{y'}w+w_{zz}-c_*w_z+f'(q_*(z))w,&z>0,\\
			w(\tau,y',0)=q_*'(0)b(\tau,y'),\\
			b_\tau=\mu\bigl(w_z(\tau,y',0)-q_*''(0)b(\tau,y')\bigr),
		\end{cases}
	\end{equation}
	for $(\tau,y')\in\R\times\R^{N-1}$. The interior equation holds
		in distributions and the boundary equations hold pointwise with
		$b_\tau$ continuous. Moreover, for all $z\ge0$,
	\begin{equation}\label{eq:rot-limit-weighted-bound}
		|b(\tau,y')|\le2D_0,\qquad |w(\tau,y',z)|\le2D_0\,q_*'(z).
	\end{equation}
\end{proposition}

\begin{proof}
		\emph{Step 1. Compactness and the interior equation.}
		Since $\|A_n\|_{\mathrm{op}}=1$ and $z=-z_N$ in the notation of
		Proposition~\ref{prop:boundary-charts}, \eqref{eq:rot-w-holder} gives
		\begin{equation}\label{eq:rot-compactness-bounds}
			\|\widetilde w_n\|_{\mathcal H^{1+\alpha_0}}
			+\|\widetilde b_n\|_{\mathcal H^{1+\alpha_0}}\le C_{T,M,L}
		\end{equation}
		on each fixed window $|\tau|\le T$, $|y'|\le M$, $0\le z\le L$
		for all large $n$, with the second norm taken on $z=0$.
		Compact embedding on smaller windows and diagonal extraction give
		\eqref{eq:rot-compactness-convergence} for all real times.
		
		We use the physical coordinates of
		\eqref{eq:extract-defining-function} to pass to the limit in the
		interior equation. Set
		\[
		\overline u_n(\tau,y)=u(t_n+\tau,x_n+Q_ny),\qquad
		\overline w_n(\tau,y)=w_n(t_n+\tau,x_n+Q_ny).
		\]
		On any compact subset of $\{y_N<c_*\tau\}$ the depth
		$F_n(\tau,y')-y_N$ converges uniformly to $c_*\tau-y_N$ and stays
		bounded away from zero by \eqref{eq:unique-boundary-limit}.
		Thus \eqref{eq:extract-root-signs} places this set inside the positive
		phase for all large $n$. There, by \eqref{eq:rot-compactness-convergence}
		and \eqref{eq:unique-boundary-limit},
		\[
		\overline w_n=\widetilde w_n(\tau,y',F_n-y_N)
		\longrightarrow w(\tau,y',c_*\tau-y_N),\qquad
		\overline u_n\longrightarrow q_*(c_*\tau-y_N)
		\]
		uniformly. By \eqref{eq:rot-bulk} and orthogonality,
		$(\partial_\tau-\Delta_y)\overline w_n
		=f'(\overline u_n)\overline w_n$.
		Since $f'$ is continuous, we may pass to the limit against any test
		function compactly supported in $\{y_N<c_*\tau\}$. The change of variables
		$z=c_*\tau-y_N$ then gives the first line of \eqref{eq:rot-limit-system}.

		\emph{Step 2. Passage to the limit in the boundary conditions.}
		On each fixed window, $x=x_n+O(1)$ by \eqref{eq:pre-graph-bounds}
		and hence $x/|x|=\omega_n+O(R_n^{-1})$.
		Thus \eqref{eq:normal-angle} gives $|\nu-\omega_n|\le C/R_n$
		on the free boundary.
		Propositions~\ref{prop:boundary-profile}
		and~\ref{prop:physical-c2} give $-u_\nu\to q_*'(0)$ and
		$u_{\nu\nu}\to q_*''(0)$ uniformly there. Thus
		\eqref{eq:rot-dirichlet-variation} and
		\eqref{eq:rot-compactness-convergence} give
		$w|_{z=0}=q_*'(0)b$.
		
		Using the above expression for $D_t^{\mathrm{nor}}$ in graph
		coordinates with $F=F_n$, we rewrite
		\eqref{eq:rot-dynamic-normal} as
		\begin{equation}\label{eq:rot-fixed-boundary}
			\partial_\tau\widetilde b_n
			=\frac{(F_n)_\tau D'F_n}{1+|D'F_n|^2}
			\cdot D'\widetilde b_n
			-\mu\bigl(\partial_\nu w_n+u_{\nu\nu}\widetilde b_n\bigr),
		\end{equation}
		where the physical derivatives are evaluated at the corresponding
		boundary point. By \eqref{eq:pre-graph-bounds} and
		\eqref{eq:rot-compactness-bounds}, the transport term is
		$O(R_n^{-1})$ on each fixed window. The same estimates and the
		inverse change of variables give $|\nabla_xw_n|\le C$.
		Since $(\widetilde w_n)_z=-\omega_n\cdot\nabla_xw_n$, we have
		\[
		\partial_\nu w_n+(\widetilde w_n)_z
		=(\nu-\omega_n)\cdot\nabla_xw_n\longrightarrow0
		\qquad(z=0).
		\]
		By \eqref{eq:rot-compactness-convergence}, the right-hand side of
		\eqref{eq:rot-fixed-boundary} converges locally uniformly to
		$\mu(w_z|_{z=0}-q_*''(0)b)$. Integrating at fixed $y'$ between any
		two times and passing to the limit gives the continuous derivative
		$b_\tau$ and the last line of \eqref{eq:rot-limit-system}.
		
		\emph{Step 3. A bound independent of depth.}
		By \eqref{eq:pre-graph-bounds} and the inverse change of
		variables, $\nabla_xu$ is uniformly bounded on each fixed window.
		Using the estimate for $x/|x|$ in Step~2 and
		\eqref{eq:unique-boundary-limit}, we obtain, up to the inner trace,
		\[
		\begin{aligned}
			-u_r
			&=-\omega_n\cdot\nabla_xu+o(1)\\
			&=-\partial_{y_N}\overline u_n
			\bigl(\tau,y',F_n(\tau,y')-z\bigr)+o(1)
			\longrightarrow q_*'(z).
		\end{aligned}
		\]
		Thus \eqref{eq:rot-reflection-bound} gives
		$|w|\le2D_0\,q_*'(z)$.
		Since $q_*'(0)>0$, the second line of
		\eqref{eq:rot-limit-system} yields $|b|\le2D_0$,
		proving \eqref{eq:rot-limit-weighted-bound}.
\end{proof}

\subsection{Eternal linearized rigidity}\label{sec:liouville}

For a limit $(w,b)$ in Proposition~\ref{prop:rotation-compactness}, set
\begin{equation}\label{eq:liouville-normalization}
	p=q_*',\qquad a=\frac{w}{p},\qquad
	\beta(z)=\frac{2p'(z)}{p(z)}-c_*.
\end{equation}
	By \eqref{eq:semiwave}, $p$ is positive, belongs to $C^2([0,\infty))$
	and satisfies $p''-c_*p'+f'(q_*)p=0$. Since $p$ is bounded away
	from zero on every finite depth interval, we may use $\varphi/p$
	as a test function in the interior equation of \eqref{eq:rot-limit-system}
	by smooth approximation, for any smooth interior test function $\varphi$
	of compact support. Substituting $w=pa$ and using the equation for $p$
	cancels the zero-order term. At $z=0$ we have $a=b$ and
	$w_z=q_*''(0)b+p(0)a_z$. Since $\mu p(0)=c_*$, we obtain the scalar
	problem
\begin{equation}\label{eq:rot-normalized-system}
	\begin{cases}
		a_\tau=\Delta_{y'}a+a_{zz}+\beta(z)a_z,&z>0,\\
		a_\tau=c_*a_z,&z=0.
	\end{cases}
\end{equation}
Here $(\tau,y')\in\R\times\R^{N-1}$, and $a_\tau$ on $z=0$ denotes
the time derivative of the boundary trace. By
\eqref{eq:rot-limit-weighted-bound}, $|a|\le 2D_0$ at every depth.

By a classical solution of \eqref{eq:rot-normalized-system} we mean
a function that is continuous up to $z=0$, satisfies the interior
equation classically for $z>0$ and has continuous first spatial
derivatives up to $z=0$. Its boundary trace has a continuous time
derivative satisfying the boundary equation.

The quotient in \eqref{eq:liouville-normalization} is a classical
solution in this sense. Indeed, by
\eqref{eq:rot-compactness-convergence} and
\eqref{eq:rot-compactness-bounds}, $w$ and $a=w/p$ belong locally
to $\mathcal H^{1+\vartheta}$ up to $z=0$ for $0<\vartheta<\alpha_0$.
Since $\beta\in C^1_{\mathrm{loc}}$, the source $\beta a_z$
is locally $\mathcal H^\vartheta$.
Applying the interior Schauder estimate
\cite[Theorem~4.9]{Lieberman1996}
to local mollifications of the distributional equation
$a_\tau-\Delta_{y',z}a=\beta a_z$ and passing to the limit,
we obtain $a\in\mathcal H^{2+\vartheta}_{\mathrm{loc}}$ for $z>0$.
The time regularity of the trace and the boundary equation follow
from \eqref{eq:rot-limit-system}.

\begin{proposition}[Eternal linearized rigidity]\label{thm:liouville}
	Every bounded real-valued eternal classical solution $a$ of
	\eqref{eq:rot-normalized-system} is constant. Consequently, each limit
	in Proposition~\ref{prop:rotation-compactness} has the form
	\begin{equation}\label{eq:liouville-rotation-conclusion}
		w(\tau,y',z)=a_0q_*'(z),\qquad b(\tau,y')=a_0,
		\qquad \nabla_{y'}b=0
	\end{equation}
	for some $a_0\in\R$.
\end{proposition}
	
	\begin{proof}
		\emph{Step 1. Reduction of the supremum to an interior slice.}
		Write
		\[
		\mathcal P=\partial_\tau-\Delta_{y'}-\partial_{zz}-\beta(z)\partial_z,
		\qquad \mathcal B=\partial_\tau-c_*\partial_z.
		\]
		To write the operator in the $z$-direction in divergence form, set
		\begin{equation}\label{eq:liouville-weight}
			\rho(z)=p(z)^2e^{-c_*z},\qquad
			H(z)=\int_0^z\frac{dr}{\rho(r)}.
		\end{equation}
		Since $\rho'/\rho=\beta$, we have
		\[
		\mathcal P=\partial_\tau-\Delta_{y'}
		-\frac{1}{\rho}\partial_z(\rho\,\partial_z).
		\]
		Thus $H$ is a strictly increasing solution of $\mathcal PH=0$,
		which we shall use to construct a barrier.
		By the definition of $I_*$ in \eqref{eq:log-coefficient}
		and the Cauchy--Schwarz inequality,
		\[
		R^2\le
		\left(\int_0^R\rho(z)\,dz\right)
		\left(\int_0^R\frac{dz}{\rho(z)}\right)
		\le I_*H(R).
		\]
		Hence $H(R)\to\infty$ as $R\to\infty$.
		
		We claim that every bounded eternal classical solution $v$ of
		\eqref{eq:rot-normalized-system} satisfies
		\begin{equation}\label{eq:liouville-slice}
			\sup_{(\tau,y',z)\in\R\times\R^{N-1}\times[0,\infty)}
			v(\tau,y',z)=\sup_{(\tau,y')\in\R\times\R^{N-1}}v(\tau,y',1).
		\end{equation}
		To prove this, consider the function
		\[
		\Psi(z)=\log\bigl(1+|H(z)-H(1)|\bigr),
		\]
		which vanishes at $z=1$ and tends to infinity as $z\to\infty$.
		On either side of $z=1$ the equation for $H$ gives
		\begin{equation}\label{eq:liouville-barrier}
			\mathcal P\Psi
			=\frac{H'(z)^2}{(1+|H(z)-H(1)|)^2}>0
			\quad(z>0,\ z\ne1),\qquad
			\mathcal B\Psi(0)=\frac{c_*H'(0)}{1+H(1)}>0.
		\end{equation}
		
		Fix $\varepsilon>0$. For $\delta>0$ put
		\[
		\chi(\tau,y')=\sqrt{1+\tau^2}-1+|y'|^2,\qquad
		V=v-\varepsilon\Psi-\delta\chi.
		\]
		Since $v$ is bounded, $V$ attains a global maximum. Comparison with
		$V(0,0,1)=v(0,0,1)$ shows that at any maximum point
		$\varepsilon\Psi(z)\le 2\|v\|_\infty$. Thus $z\le L_\varepsilon$
		for some $L_\varepsilon>1$ independent of $\delta$.
		The expression for $\mathcal P\Psi$ in \eqref{eq:liouville-barrier}
		extends to a strictly positive continuous function on
		$[0,L_\varepsilon]$. Since $\mathcal P\chi$ and
		$\mathcal B\chi$ are bounded, for all sufficiently small $\delta$ we have
		\begin{equation}\label{eq:liouville-strict}
			\mathcal PV<0\quad(0<z\le L_\varepsilon,\ z\ne1),\qquad
			\mathcal BV<0\quad(z=0).
		\end{equation}
		At an interior maximum with $z\ne1$ we would have $\mathcal PV\ge0$.
		At a maximum on $z=0$ we would have $V_\tau=0$ and $V_z\le0$,
		hence $\mathcal BV\ge0$. Both contradict \eqref{eq:liouville-strict}.
		Consequently the maximum lies on $z=1$, where no differentiation
		of $\Psi$ is needed. Thus $V\le\sup_{\tau,y'}v(\tau,y',1)$.
		Letting first $\delta\downarrow0$ and then $\varepsilon\downarrow0$
		at each fixed point proves \eqref{eq:liouville-slice}.
		
		\emph{Step 2. Rigidity by the interior Harnack inequality.}
		Fix $s>0$ and $h\in\R^{N-1}$. The difference
		\begin{equation}\label{eq:liouville-difference}
			d(\tau,y',z)=a(\tau,y',z)-a(\tau-s,y'-h,z)
		\end{equation}
		satisfies \eqref{eq:rot-normalized-system} by translation invariance
		in $(\tau,y')$. Let $M=\sup d$. By \eqref{eq:liouville-slice} there
		are $(\tau_j,y'_j)$ such that $d(\tau_j,y'_j,1)\to M$.
		
		The function $g=M-d$ is nonnegative and satisfies $\mathcal Pg=0$.
		Since $\beta$ is bounded on $1/2\le z\le3/2$, the interior parabolic
		Harnack inequality \cite[Theorems~7.36--7.37]{Lieberman1996} gives
		\begin{equation}\label{eq:liouville-harnack}
			g(\tau-s,y'-h,1)\le C_{s,h}\,g(\tau,y',1).
		\end{equation}
		Indeed, divide the segment joining these two points into $m$ equal
		steps. The time increment is $s/m$ and the spatial increment is
		$|h|/m=o(\sqrt{s/m})$ as $m\to\infty$. Thus for large $m$ the endpoints
		of each step lie in the earlier and later subcylinders of a Harnack
		cylinder contained in $1/2<z<3/2$. The resulting finite
		chain is independent of $(\tau,y')$ up to translation. One may apply
		the inequality to $g+\eta$ and let $\eta\downarrow0$.
		
		For each fixed integer $k\ge0$, iteration of
		\eqref{eq:liouville-harnack} gives
		\[
		0\le g(\tau_j-ks,y'_j-kh,1)
		\le C_{s,h}^k g(\tau_j,y'_j,1)\longrightarrow0.
		\]
		Hence for each fixed integer $K\ge1$, summing
		\eqref{eq:liouville-difference} yields
		\[
		a(\tau_j,y'_j,1)-a(\tau_j-Ks,y'_j-Kh,1)
		=\sum_{k=0}^{K-1}d(\tau_j-ks,y'_j-kh,1)
		\longrightarrow KM.
		\]
		Thus $K|M|\le2\|a\|_\infty$ for every $K$, so $M=0$.
		Applying the same argument to $-a$ gives $\sup(-d)=0$, whence
		$d\equiv0$. Taking $h=0$ first and then allowing arbitrary $h$ shows
		that $a$ depends only on $z$. By \eqref{eq:rot-normalized-system}
		and \eqref{eq:liouville-weight}, $(\rho a_z)_z=0$ and $a_z(0)=0$.
		Since $\rho>0$, $a$ is constant. Returning to $w=pa$ and
		$b=a|_{z=0}$ proves \eqref{eq:liouville-rotation-conclusion}.
	\end{proof}

\subsection{Convexity of the free boundary and positive level sets}
\label{sec:boundary-convexity}

We first give a geometric criterion that applies to all the surfaces
in Theorem~\ref{thm:boundary}. On a positive $C^2$ radial graph
$x=R(t,\omega)\omega$ with outward unit normal $\nu$, set
$b_A(t,x)=-Ax\cdot\nu(t,x)$. For $e\perp\omega$ set
$A_{\omega,e}=e\otimes\omega-\omega\otimes e$, so that
$A_{\omega,e}\omega=e$. For $|e|=1$, let $T_e$ be the unit tangent obtained by
normalizing the image of $e$ under the differential of the
radial parametrization, namely
\[
 T_e=\frac{Re+dR[e]\omega}{\sqrt{R^2+(dR[e])^2}},
 \qquad dR[e]=\nablaS R\cdot e.
\]
We keep $t$ and $A$ fixed when differentiating $b_A$ along the graph.

\begin{lemma}[Curvature of radial graphs]\label{lem:radial-rigidity}
Suppose that a family of such graphs satisfies $R/(c_*t)\to1$ uniformly,
$|\nablaS R|\le C$ and
\begin{equation}\label{eq:boundary-displacement-decay}
 \delta(t):=\sup_{\substack{\omega\in\Sph\\e\perp\omega,\ |e|=1}}
 |D_{T_e}b_{A_{\omega,e}}(t,R(t,\omega)\omega)|\longrightarrow0.
\end{equation}
Then the principal curvatures and the spherical Hessian satisfy
\begin{align}
 \sup_{\omega\in\Sph}\max_{1\le j\le N-1}
 |c_*t\,\varkappa_j(t,\omega)-1|&\longrightarrow0,
 \label{eq:boundary-curvature-conclusion}\\
 \|\HessS R(t,\cdot)\|_{L^\infty,\mathrm{op},g_S}&=o(t).
 \label{eq:boundary-hessian-conclusion}
\end{align}
For all large $t$ the graphs have positive definite second fundamental
form and enclose strictly convex bodies. 
\end{lemma}

\begin{proof}
Since $R>0$, the radial parametrization $X(\omega)=R(t,\omega)\omega$
is a $C^2$ embedding with inverse $x\mapsto x/|x|$.
The normal formula in \eqref{eq:spherical-first-bound} gives
$|\nu-\omega|=O(R^{-1})$.
At $x=R\omega$ let $T$ be a unit principal direction with
$D_T\nu=\varkappa T$. Since $dX_\omega$ is a linear isomorphism
between the corresponding tangent spaces, there exists a unit
$e\perp\omega$ such that $T=T_e=dX_\omega(e)/|dX_\omega(e)|$. Moreover,
\[
e\cdot T
=\frac{R}{\sqrt{R^2+(dR[e])^2}}
\ge\frac{R}{\sqrt{R^2+|\nablaS R|^2}}
=\nu\cdot\omega>0.
\]
With $A=A_{\omega,e}$, skew-symmetry and $A\omega=e$ give
\[
D_Tb_A=-AT\cdot\nu-R\varkappa\,e\cdot T
=(1-R\varkappa)e\cdot T-AT\cdot(\nu-\omega).
\]
Since $\|A\|_{\mathrm{op}}=1$, we obtain
$|R\varkappa-1|\le(\delta(t)+|\nu-\omega|)/(\nu\cdot\omega)=o(1)$
uniformly. This proves \eqref{eq:boundary-curvature-conclusion}
and eventual positivity of the second fundamental form.

In the radial parametrization the fundamental forms satisfy
\begin{equation}\label{eq:radial-graph-forms}
 \frac{\mathrm I}{R^2}=g_S+\frac{dR\otimes dR}{R^2},\qquad
 \frac{\mathrm{II}}{R}=(\nu\cdot\omega)
 \left(g_S+2\frac{dR\otimes dR}{R^2}-\frac{\HessS R}{R}\right).
\end{equation}
For $\varepsilon(t)=\sup_{\omega,j}|R\varkappa_j-1|=o(1)$ we have
as quadratic forms
\[
 (1-\varepsilon(t))\frac{\mathrm I}{R^2}
 \le\frac{\mathrm{II}}{R}
 \le(1+\varepsilon(t))\frac{\mathrm I}{R^2}.
\]
Since $|\nablaS R|\le C$, the first identity in
\eqref{eq:radial-graph-forms} gives
$\mathrm I/R^2=g_S+O(R^{-2})$ in spherical operator norm.
It follows that $\mathrm{II}/R=g_S+o(1)$ in the same norm.
Since $\nu\cdot\omega\to1$ uniformly, the second identity in
\eqref{eq:radial-graph-forms} yields $(\HessS R)/R=o(1)$
in spherical operator norm. Together with the uniform convergence
$R/(c_*t)\to1$, this proves \eqref{eq:boundary-hessian-conclusion}.

It follows that $R/(c_*t)\to1$ in $C^2(\Sph)$. Set
$G_t(r\omega)=r^2(c_*t/R(t,\omega))^2$ for $r>0$ and $G_t(0)=0$.
Then $G_t\to |x|^2$ in $C^2$ on $1/2\le |x|\le2$. By homogeneity,
$D^2G_t\ge\mathrm{Id}$ throughout $\R^N\setminus\{0\}$ for large $t$.
Also $G_t=O(|x|^2)$ and $\nabla G_t=O(|x|)$ near zero, so $G_t$ is
$C^1$ there. Its restriction to every line has strictly increasing
derivative, including across the origin by continuity. Hence the
enclosed body $\{G_t\le(c_*t)^2\}$ is strictly convex.
\end{proof}

\begin{proof}[Proof of Theorem~\ref{thm:boundary}]
Fix $\lambda_+\in(0,1)$. All estimates and time thresholds below
are uniform for $0\le\lambda\le\lambda_+$ and $\omega\in\Sph$.
At $\lambda=0$ we work on $\Gamma(t)$ and take all derivatives
of $u$ from the interior.

\emph{Step 1. Radial graphs and level set location.}
Choose $L>0$ with $q_*(L)>\lambda_+$ and set
$m_L=\min_{[0,L]}q_*'$. By \eqref{eq:semiwave}, $q_*'(0)=c_*/\mu>0$
and $q_*'>0$ on $(0,L]$, so $m_L>0$.
By Proposition~\ref{prop:whole-profile}, for
all sufficiently large $t$,
\begin{equation}\label{eq:level-deep-exclusion}
 0\le r\le R(t,\omega)-L\quad\Longrightarrow\quad
 u(t,r\omega)\ge q_*(L)-E(t)>\lambda_+.
\end{equation}
By Proposition~\ref{prop:boundary-profile}, on the remaining strip
\begin{equation}\label{eq:level-radial-nondegeneracy}
 -u_r(t,(R(t,\omega)-z)\omega)\ge m_L/2
 \qquad(0\le z\le L),
\end{equation}
including the inner trace at $z=0$. Thus on each ray $u$
increases strictly with $z$ from zero to a value above $\lambda_+$.
Each $\lambda\in[0,\lambda_+]$ occurs at a unique depth
$d_\lambda(t,\omega)\in[0,L)$, with $d_0=0$.
For $\lambda>0$, \eqref{eq:level-radial-nondegeneracy} and the implicit
function theorem give $R_\lambda=R-d_\lambda\in C^2(\Sph)$.
For $\lambda=0$, the regularity of $R_0=R$ follows directly from
Section~\ref{sec:radial-geometry}. By \eqref{eq:radial-domain}
and \eqref{eq:level-deep-exclusion},
\begin{equation}\label{eq:complete-level-regions}
 \begin{aligned}
 \Gamma_\lambda(t)=\partial\{u^0(t,\cdot)>\lambda\}
 &=\{R_\lambda(t,\omega)\omega:\omega\in\Sph\},\\
 \{u^0(t,\cdot)>\lambda\}
 &=\{0\}\cup\{r\omega:\omega\in\Sph,\ 0<r<R_\lambda(t,\omega)\}.
 \end{aligned}
\end{equation}
Here $\Gamma_0(t)=\partial\{u^0(t,\cdot)>0\}=\partial\Omega(t)$,
whereas $\{u^0(t,\cdot)=0\}=\R^N\setminus\Omega(t)$.
By \eqref{phase:whole-E}, $|q_*(d_\lambda)-\lambda|\le E(t)$.
Since $d_\lambda,q_*^{-1}(\lambda)\in[0,L)$, we obtain
\begin{equation}\label{eq:level-depth-convergence}
 |d_\lambda-q_*^{-1}(\lambda)|\le E(t)/m_L\longrightarrow0.
\end{equation}
This proves the radius expansion stated before Theorem~\ref{thm:boundary}.
In particular, $R_\lambda/(c_*t)\to1$ uniformly by \eqref{eq:geometry}.

\emph{Step 2. Normal variation under rotations.}
Use the notation of Lemma~\ref{lem:radial-rigidity} with $R_\lambda$
in place of $R$, writing $\nu_\lambda$ for the outward normal and
$T_e^\lambda$ for the unit tangent. For a unit $e\perp\omega$ take
$A=A_{\omega,e}$. Differentiating $u(t,R_\lambda(t,\omega)\omega)=\lambda$
in the spherical direction $e=A\omega$ gives
\begin{equation}\label{eq:level-rotation-identity}
 w_A+u_r\,dR_\lambda[e]=0
 \qquad\text{at }x=R_\lambda(t,\omega)\omega.
\end{equation}
At $\lambda=0$ this is the tangential derivative of the Dirichlet
trace, by \eqref{eq:pre-graph-bounds}. For all large $t$ we have
$R_\lambda\ge2D_0$. Hence \eqref{eq:rot-reflection-bound} gives
$|w_A|\le2D_0(-u_r)$ on $\Gamma_\lambda(t)$, including
the inner trace at $\lambda=0$ by continuity. Together with
\eqref{eq:level-radial-nondegeneracy} and \eqref{eq:level-rotation-identity}
this yields
\begin{equation}\label{eq:level-spherical-gradient}
 |\nablaS R_\lambda|\le2D_0.
\end{equation}
Put $g=|\nabla_xu|$. On the radial strip, $g\ge -u_r\ge m_L/2$.
The outward normal is $\nu_\lambda=-\nabla_xu/g$, also at $\lambda=0$
since $\nabla_xu=u_\nu\nu$ and $u_\nu<0$ by
Proposition~\ref{prop:boundary-profile}. Thus for any fixed
skew-symmetric $A$,
\begin{equation}\label{eq:level-displacement-quotient}
 b_A^\lambda:=-Ax\cdot\nu_\lambda=w_A/g
 \qquad\text{on }\Gamma_\lambda(t).
\end{equation}
In particular $b_A^0=b_A$ by \eqref{eq:rot-dirichlet-variation}.

\emph{Step 3. Rigidity on the closed strip.}
For every fixed $L>0$ we claim that
\begin{equation}\label{eq:level-displacement-uniform-decay}
	\sup_{\substack{\omega\in\Sph,\ e\perp\omega,\ |e|=1\\0\le z\le L}}
	\left|\nabla_x\!\left(\frac{w_{A_{\omega,e}}}{g}\right)
	(t,(R(t,\omega)-z)\omega)\right|\longrightarrow0.
\end{equation}
We hold $A_{\omega,e}$ fixed in the spatial derivative.
At $z=0$ all derivatives are inner traces, which exist by
\eqref{eq:rot-w-holder} and Proposition~\ref{prop:physical-c2}.

Take any sequence of centers and directions as in
Proposition~\ref{prop:rotation-compactness}.
In what follows, all physical quantities are evaluated at
$(t_n,x_n-z\omega_n)$, and all estimates are uniform for
$0\le z\le L$.
By Proposition~\ref{prop:physical-c2},
\[
\nabla_xu=-q_*'(z)\omega_n+o(1),\qquad
D_x^2u=q_*''(z)\omega_n\otimes\omega_n+o(1).
\]
Consequently,
\[
g=q_*'(z)+o(1),\qquad
\nabla_xg=\frac{D_x^2u\,\nabla_xu}{g}
=-q_*''(z)\omega_n+o(1).
\]

Recall the pullback $\widetilde w_n$ introduced before
Proposition~\ref{prop:rotation-compactness}.
By \eqref{eq:rot-compactness-convergence} and the rigidity
conclusion \eqref{eq:liouville-rotation-conclusion} of
Proposition~\ref{thm:liouville}, along a subsequence
$\widetilde w_n\to a_0q_*'(z)$ in spatial $C^1$ on every fixed
closed window. By the chain rule,
\[
Q_n^{\mathsf T}\nabla_xw_{A_n}
=\bigl(D'\widetilde w_n+(\widetilde w_n)_zD'F_n,
-(\widetilde w_n)_z\bigr).
\]
Since $F_n(0,0)=0$, the point $(\tau,y',z)=(0,0,z)$
corresponds to $(t_n,x_n-z\omega_n)$.
Evaluating the preceding identity there and using
\eqref{eq:pre-graph-bounds} and $Q_n\mathbf e_N=\omega_n$,
we obtain
\[
w_{A_n}=a_0q_*'(z)+o(1),\qquad
\nabla_xw_{A_n}=-a_0q_*''(z)\omega_n+o(1).
\]
Thus
\[
w_{A_n}-a_0g=o(1),\qquad
\nabla_x(w_{A_n}-a_0g)=o(1).
\]
Since $g\ge m_L/2$ for all large $n$ and $\nabla_xg$ is bounded,
it follows that
\[
\nabla_x\left(\frac{w_{A_n}}{g}\right)
=\nabla_x\left(\frac{w_{A_n}-a_0g}{g}\right)
=o(1).
\]
This excludes any sequence violating
\eqref{eq:level-displacement-uniform-decay}, even if the constants
$a_0$ depend on the subsequence.

\emph{Step 4. Curvature and strict convexity.}
For any unit tangent $T$ to $\Gamma_\lambda(t)$, differentiation
of \eqref{eq:level-displacement-quotient} with $A$ fixed gives
\[
 D_T b_A^\lambda=T\cdot\nabla_x(w_A/g).
\]
At $\lambda=0$, the pullback of $w_A/g$ is spatially $C^1$ up to
$z=0$ by \eqref{eq:pre-graph-bounds}--\eqref{eq:rot-w-holder} and
the lower bound on $g$. Differentiating its restriction to $z=0$
in the chart gives the same formula with the inner gradient trace.
Taking $T=T_e^\lambda$ and $A=A_{\omega,e}$ at depth $d_\lambda$,
we obtain from \eqref{eq:level-displacement-uniform-decay} that
\[
 \sup_{0\le\lambda\le\lambda_+}
 \sup_{\substack{\omega\in\Sph,\ e\perp\omega\\ |e|=1}}
 \big|D_{T_e^\lambda}b_{A_{\omega,e}}^\lambda
       (t,R_\lambda(t,\omega)\omega)\big|\longrightarrow0 .
\]
This verifies \eqref{eq:boundary-displacement-decay} uniformly for
the family $R_\lambda$. The gradient bound in
\eqref{eq:level-hessian-conclusion} holds with $C=2D_0$ by
\eqref{eq:level-spherical-gradient}. Since $R_\lambda/(c_*t)\to1$
uniformly, all hypotheses of Lemma~\ref{lem:radial-rigidity}
hold uniformly for $0\le\lambda\le\lambda_+$. The proof of the lemma
therefore gives the Hessian estimate in \eqref{eq:level-hessian-conclusion}
and the curvature asymptotics \eqref{eq:level-curvature-main}
uniformly over this interval.
For all $t\ge T_{\lambda_+}$ with $T_{\lambda_+}$ sufficiently large,
each graph has positive definite second fundamental form and encloses
a strictly convex body whose interior is exactly
$\{u^0(t,\cdot)>\lambda\}$ by \eqref{eq:complete-level-regions}.
\end{proof}

\section{Eventual quasiconcavity and log-concavity}
\label{sec:final-geometry}

\subsection{Eventual quasiconcavity}\label{sec:quasiconcavity}

We use the same comparison argument twice, first to put $u$ below
one and then to propagate strict concavity from a fixed level into
the region it encloses.

\begin{lemma}[Comparison on a moving domain]\label{lem:high-comparison}
Let $T\ge1$ and let $\mathcal D=\{(t,x):t>T,\ x\in D(t)\}$ be open,
with $D(t)\subset B_{Ct}(0)$ for some $C>0$.
Suppose that $h\in C(\overline{\mathcal D})$
satisfies, in distributions in $\mathcal D$,
\[
 \mathcal Lh:=(\partial_t-\Delta+b)h\le0,\qquad
 0<\gamma\le b(t,x)\le\Lambda,
\]
where $b$ is measurable. Assume that $h\le-a_0/t$ on
$\partial\mathcal D\cap\{t>T\}$ for some $a_0>0$. If $\ell>0$ satisfies
\begin{equation}\label{high:beta-choice}
 \beta=C\ell<\gamma,\qquad \ell^2+\beta\ge\Lambda,
\end{equation}
then there exists $T_1\ge T$, depending only on
$T,C,\gamma,\Lambda,\ell,a_0$ and an upper bound for $h$ at $t=T$,
such that
\[
h(t,x)\le-\frac{a_0}{2t}e^{-\beta t}
\qquad(t\ge T_1,\ x\in\overline{D(t)}).
\]
\end{lemma}

\begin{proof}
Set $p(t)=Me^{-\gamma(t-T)}$ and
$w(t,x)=a_0t^{-1}e^{-\beta t}\cosh(\ell x_1)$. By \eqref{high:beta-choice},
\[
 \mathcal Lp=(b-\gamma)p\ge0,\qquad
 \mathcal Lw=(b-\beta-\ell^2-t^{-1})w\le-w/t .
\]
Since $|x|\le Ct$, we have $a_0t^{-1}e^{-\beta t}\le w\le a_0/t$.
Thus $h\le p-w$ on the lateral boundary. Choosing $M>0$ such that \(M\ge\sup_{\{x:(T,x)\in\overline{\mathcal D}\}}h(T,x)
+a_0/T\),
we also have $h\le p-w$ at $t=T$.

For completeness, put $v=h-p+w$ and fix $S>T$. Suppose that
$v$ attains a positive maximum $m=v(t_0,x_0)$ on the compact set
$\overline{\mathcal D}\cap\{t\le S\}$. Since $v\le0$ on the lateral
boundary and at $t=T$, the set
\[
K:=\{(t,x)\in\overline{\mathcal D}:t\le S,\ v(t,x)\ge m/2\}
\]
is compactly contained in $\mathcal D$. By continuity, there exists
an open neighborhood $U$ of $K$ such that
$K\Subset U\Subset\mathcal D$ and $v>m/4$ in $U$. Hence
$(\partial_t-\Delta)v\le-bv\le-\gamma m/4$ in distributions in $U$.
Convolving with nonnegative space-time mollifiers gives
$(\partial_t-\Delta)v_\varepsilon\le-\gamma m/4$ on $K$ for all
sufficiently small $\varepsilon$.

Let $(t_\varepsilon,x_\varepsilon)$ be a maximum point of
$v_\varepsilon$ on $K$. Since $v_\varepsilon\to v$ uniformly on $K$,
we have
\[
v(t_\varepsilon,x_\varepsilon)
\ge v_\varepsilon(t_0,x_0)-o(1)=m-o(1)>m/2
\]
for all sufficiently small $\varepsilon$. At this point
$\partial_t v_\varepsilon\ge0$ (from the left if $t_\varepsilon=S$)
and $\Delta v_\varepsilon\le0$, a contradiction.
Since $S>T$ is arbitrary, we conclude that $h\le p-w$ for all $t>T$.
Finally, $p/w\le(M/a_0)t e^{\gamma T-(\gamma-\beta)t}\to0$
uniformly. Thus we may choose $T_1\ge T$ such that
$p\le w/2$ for all $t\ge T_1$, which gives the conclusion.
\end{proof}

We first show that, under the hypotheses of
Theorem~\ref{thm:asymptotics}, $u$ is strictly below one
throughout $\Omega(t)$ for all sufficiently large $t$.
Fix $C>c_*$ and set
\[
\ell=\sqrt{C^2-2f'(1)}-C>0,\qquad \beta=C\ell.
\]
Since $-f'(1)=\beta+\ell^2/2$, we may choose $\gamma$ and
$\Lambda$ such that
$\beta<\gamma<-f'(1)<\Lambda<\beta+\ell^2$.
By \eqref{eq:common-reaction} and the continuity of $f'$, there
exists $\rho\in(0,1)$ such that
\begin{equation}\label{high:coefficient-bounds}
	\gamma\le-f'(s)\le\Lambda\qquad(1-\rho\le s\le1+\rho).
\end{equation}
For all sufficiently large $t$, \eqref{eq:geometry} and
Proposition~\ref{prop:whole-profile} give
$\Omega(t)\subset B_{Ct}(0)$ and $u\le1+\rho$.

For $\lambda\in\R$ write $S_\lambda(t)=\{x\in\R^N:u^0(t,x)>\lambda\}$.
Fix $\lambda\in(1-\rho,1)$ and apply Lemma~\ref{lem:high-comparison}
on the moving domain $S_\lambda(t)$ starting at such a time $T\ge1$. There $h=u-1$ satisfies $\mathcal Lh=0$ with
\(b=-\int_0^1 f'(1+s(u-1))\,ds\).
Since $1-\rho<\lambda<u\le1+\rho$ in $S_\lambda(t)$,
\eqref{high:coefficient-bounds} gives $\gamma\le b\le\Lambda$.
By continuity, $h=-(1-\lambda)\le-(1-\lambda)/t$ on the lateral
boundary, and \eqref{eq:global-bound} controls the initial values.
Lemma~\ref{lem:high-comparison} therefore gives
$u(t,x)-1\le-\frac{1-\lambda}{2t}e^{-\beta t}<0$
in $S_\lambda(t)$ for all sufficiently large $t$. Since $u^0\le\lambda<1$ outside
$S_\lambda(t)$, interior positivity yields
\begin{equation}\label{high:below-one}
	0<u(t,x)<1\qquad(t\ge T_{<1},\ x\in\Omega(t))
\end{equation}
for some finite $T_{<1}$.

\begin{proposition}[Strict concavity in a fixed high-state region]
	\label{prop:high-concavity}
	Assume in addition \eqref{eq:local-c2}. With $\beta$ as above,
	there exist $\lambda_0\in(1-\delta_f,1)$ and
	$a_h,T_{\mathrm{high}}>0$ such that
	\begin{equation}\label{high:matrix-final}
		D^2u(t,x)\le-\frac{a_h}{t}e^{-\beta t}\,\mathrm{Id}
		\qquad(t\ge T_{\mathrm{high}},\ u(t,x)\ge\lambda_0).
	\end{equation}
\end{proposition}

\begin{proof}
\emph{Step 1. The modified Hessian and the choice of the level.}
Take $0<\delta\le\min\{\rho,\delta_f\}$ and work in the region
where $1-\delta<u<1$. Set $b=-f'(u)$ and fix any unit vector
$e\in\R^N$. Differentiating the equation twice in space gives
\[
(\partial_t-\Delta+b)u_{ee}=f''(u)u_e^2
\]
in distributions. Since $f''$ has no prescribed sign, we use
the negativity of $f'$ near one to absorb this term. Indeed,
\[
(\partial_t-\Delta+b)u_e^2
=f'(u)u_e^2-2|\nabla u_e|^2
\]
in distributions. To justify the latter identity, mollify
$(\partial_t-\Delta)u_e=f'(u)u_e$ locally in space and time
and apply the product rule to the square of the mollification.
The identity passes to the limit in distributions by local
uniform convergence of the mollifications of $u_e$, $\nabla u_e$
and $f'(u)u_e$.

Choose $k>0$ such that $k\gamma\ge\max_{[1-\delta,1]}(f'')^+$
and set $\mathcal Q=D^2u+k\nabla u\otimes\nabla u$.
Then $D^2u\le\mathcal Q$ and, for
$Q_e=\mathcal Q[e,e]=u_{ee}+ku_e^2$,
\begin{equation}\label{high:subsolution}
	(\partial_t-\Delta+b)Q_e
	=(f''(u)+kf'(u))u_e^2-2k|\nabla u_e|^2\le0
\end{equation}
by \eqref{high:coefficient-bounds}.

On a regular level set with unit normal $\nu$, the correction
$k\nabla u\otimes\nabla u$ affects only the normal-normal
component, which becomes
$\mathcal Q[\nu,\nu]=u_{\nu\nu}+k|\nabla u|^2$.
We therefore seek a depth $z_0>0$ at which
$q_*''(z_0)+kq_*'(z_0)^2<0$.
To this end, observe that $e^{kq_*}q_*'>0$ and
$\int_0^\infty e^{kq_*}q_*'\,dz=\int_0^1e^{ks}\,ds<\infty$
by \eqref{eq:semiwave}. Hence, for every $L>0$, there exists
$z>L$ such that $(e^{kq_*}q_*')'(z)<0$.
Since $(e^{kq_*}q_*')'=e^{kq_*}(q_*''+k(q_*')^2)$ and
$q_*(z)\to1$ as $z\to\infty$, we can choose a fixed $z_0>0$
such that
\begin{equation}\label{high:level-choice}
	\lambda_0=q_*(z_0)>1-\delta,\qquad
	q_*''(z_0)+kq_*'(z_0)^2<0.
\end{equation}
Set $D(t)=S_{\lambda_0}(t)$ and
$\Sigma(t)=\Gamma_{\lambda_0}(t)$.
By Theorem~\ref{thm:boundary} with $\lambda_+=\lambda_0$
and \eqref{eq:complete-level-regions}, for all sufficiently large
$t$, $D(t)$ is a nonempty strictly convex domain with $C^2$
boundary $\Sigma(t)$ and
$\overline{D(t)}=\{u^0(t,\cdot)\ge\lambda_0\}$.

\emph{Step 2. The Hessian on a fixed strip.}
Fix $L>0$ and put $m_L=\min_{[0,L]}q_*'>0$.
For $x=r\omega$ with $0\le z=R(t,\omega)-r\le L$, write
$g=|\nabla u|$, $\nu=-\nabla u/g$ and $H=D^2u$.
By \eqref{eq:geometry} and \eqref{eq:physical-c2-convergence},
we have $r\sim c_*t$, $g=q_*'(z)+o(1)\ge m_L/2$ and
$\nu=\omega+o(1)$ uniformly.
We claim that
\begin{equation}\label{high:strip-hessian}
	H=-\frac gr P_{\nu^\perp}+u_{\nu\nu}\nu\otimes\nu+o(t^{-1}),
	\qquad P_{\nu^\perp}=\mathrm{Id}-\nu\otimes\nu,
\end{equation}
in operator norm uniformly on the strip, including inner traces at
$z=0$. Here $u_{\nu\nu}=H[\nu,\nu]$.

For a fixed skew-symmetric $A$, differentiating $w_A/g$ and using
$\nabla g=-H\nu$ gives
\[
 \nabla(w_A/g)=A\nu+g^{-1}H\, P_{\nu^\perp}Ax .
\]
At each point of the strip, let $T\perp\nu$ be a unit vector and take
$e=(\nu\cdot\omega)T-(T\cdot\omega)\nu$ and $A=A_{\omega,e}$ as in
Section~\ref{sec:boundary-convexity}, keeping $A$ fixed in this identity.
Then $e\perp\omega$, $|e|^2=(\nu\cdot\omega)^2+(T\cdot\omega)^2\le1$
and $P_{\nu^\perp}Ax=rP_{\nu^\perp}e=(x\cdot\nu)T$.
By linearity in $e$, \eqref{eq:level-displacement-uniform-decay}
applies also to these vectors, with the traces supplied by
\eqref{eq:pre-graph-bounds}--\eqref{eq:rot-w-holder}.
Since $A\nu=e+o(1)=T+o(1)$, we obtain uniformly in $T$
\[
 HT=\frac{g}{x\cdot\nu}\bigl(\nabla(w_A/g)-A\nu\bigr)
    =-\frac grT+o(t^{-1}).
\]
By symmetry this also controls the tangential component of $H\nu$,
proving \eqref{high:strip-hessian}.

On $\Sigma(t)$, \eqref{eq:level-depth-convergence} gives
$z\to z_0$ uniformly. Fix $L>z_0$, so that $\Sigma(t)$ lies
in the strip $0\le z\le L$ for all sufficiently large $t$.
By Proposition~\ref{prop:physical-c2} and \eqref{high:level-choice},
\[
u_{\nu\nu}+kg^2\longrightarrow q_*''(z_0)+kq_*'(z_0)^2<0,\qquad
tg/r\longrightarrow q_*'(z_0)/c_*>0.
\]
Adding $kg^2\nu\otimes\nu$ to \eqref{high:strip-hessian}
and absorbing the $o(t^{-1})$ remainder gives some $c_k>0$ such that
\begin{equation}\label{high:modified-side}
	\mathcal Q\le-\frac{c_k}{t}\,\mathrm{Id}\qquad\text{on }\Sigma(t)
\end{equation}
for all sufficiently large $t$.

\emph{Step 3. Propagation of strict concavity.}
By \eqref{high:below-one} and \eqref{high:level-choice},
$1-\delta<\lambda_0\le u<1$ on $\overline{D(t)}$ for all
sufficiently large $t$. Thus \eqref{high:subsolution} holds
in the moving domain, with $\gamma\le b\le\Lambda$ by
\eqref{high:coefficient-bounds}.
Moreover, \eqref{high:modified-side} gives $Q_e\le-c_k/t$
on the lateral boundary. Interior regularity gives continuity
of $Q_e$ up to this level and a common upper bound at a fixed
late initial time, since $\overline{D(t)}\Subset\Omega(t)$.
Lemma~\ref{lem:high-comparison} therefore yields
$u_{ee}\le Q_e\le-\frac{c_k}{2t}e^{-\beta t}$
for all sufficiently large $t$, uniformly in $e$.
This proves \eqref{high:matrix-final} with $a_h=c_k/2$.
\end{proof}

\begin{proof}[Proof of the first part of Theorem~\ref{thm:quasiconcavity}]
	Fix $\lambda_0$ from Proposition~\ref{prop:high-concavity}
	and set $D(t)=S_{\lambda_0}(t)$.
	Choose $L>0$ such that $q_*(L)>\lambda_0$ and put
	$m_L=\min_{[0,L]}q_*'>0$.
	Take $T\ge T_{\lambda_0}$ sufficiently large that
	Proposition~\ref{prop:high-concavity}, \eqref{high:below-one} and
	\eqref{eq:level-deep-exclusion}--\eqref{eq:level-radial-nondegeneracy}
	with $\lambda_+=\lambda_0$ hold for $t\ge T$.
	For $0\le\lambda\le\lambda_0$, Theorem~\ref{thm:boundary} and
	\eqref{eq:complete-level-regions} give strict convexity of
	$S_\lambda(t)$, including $S_0(t)=\Omega(t)$, and the principal
	curvatures of $\Gamma_\lambda(t)$ are positive by
	\eqref{eq:level-curvature-main}.
	For $0<\lambda\le\lambda_0$, the entire level set lies in the strip
	$0<R(t,\omega)-r<L$, where $|\nabla u|\ge-u_r\ge m_L/2>0$.
	Thus every such $\lambda$ is a regular value.

Since $D(t)$ is nonempty and $u<1$ by \eqref{high:below-one},
the maximum $M(t)$ lies in $(\lambda_0,1)$ and is attained in $D(t)$.
By \eqref{high:matrix-final}, $u(t,\cdot)$ is strictly concave
on this convex domain. Hence the maximizer is unique and
nondegenerate, and is the only critical point in $\Omega(t)$.
For $\lambda_0<\lambda<M(t)$, the closed superlevel
$\{u^0\ge\lambda\}$ is thus a strictly convex body contained in $D(t)$.
Since $u$ has no critical point on $\Gamma_\lambda(t)$, $\lambda$
is a regular value and $\Gamma_\lambda(t)$ is the common $C^2$
boundary of this body and its interior $S_\lambda(t)$.
With respect to the outward unit normal
$\nu_\lambda=-\nabla u/|\nabla u|$, the second fundamental form
of $\Gamma_\lambda(t)$ satisfies
\begin{equation}\label{high:tangent-hessian}
	\mathrm{II}_\lambda(\xi,\xi)
	=-\frac{D^2u[\xi,\xi]}{|\nabla u|}>0
	\qquad\text{for every }0\ne\xi\in T_x\Gamma_\lambda(t).
\end{equation}
Hence all principal curvatures of $\Gamma_\lambda(t)$ are
strictly positive.

Finally, $S_\lambda(t)=\R^N$ for $\lambda<0$ and
$S_\lambda(t)=\varnothing$ for $\lambda\ge M(t)$.
Thus all strict superlevel sets are convex for every $t\ge T$.
Since \(\{u^0(t,\cdot)\ge\lambda\}
=\bigcap_{s<\lambda}S_s(t)\),
all closed superlevel sets are convex as well.
Taking $\lambda=\min\{u^0(t,x),u^0(t,y)\}$ gives the desired
quasiconcavity inequality.
\end{proof}

\subsection{Eventual log-concavity}\label{sec:sharpness}

\begin{proposition}[Log-concavity and the semi-wave]\label{prop:log-concavity}
Assume the hypotheses of Theorem~\ref{thm:asymptotics} and
\eqref{eq:local-c2}. If \eqref{eq:semiwave-log-concavity} holds, then
\eqref{eq:quantitative-log-concavity} holds for some $a,\beta,T>0$
and $u^0(t,\cdot)$ is log-concave for all $t\ge T$.
If $(\log q_*)''(z_0)>0$ at some $z_0>0$, then $u^0(t,\cdot)$ fails
to be log-concave for every sufficiently large $t$.
\end{proposition}

\begin{proof}
Assume first that $(\log q_*)''<0$ on $(0,\infty)$.
Take $\lambda_0$ from Proposition~\ref{prop:high-concavity}.
For all sufficiently large $t$ we have $0<u<1$ in $\Omega(t)$ by
\eqref{high:below-one}. Where $u\ge\lambda_0$, \eqref{high:matrix-final}
gives $D^2\log u\le D^2u/u\le-(a_h/t)e^{-\beta t}\,\mathrm{Id}$.

For $0<u\le\lambda_0$, choose $L>0$ such that
$q_*(L)>\lambda_0$ and put $m_L=\min_{[0,L]}q_*'>0$.
By \eqref{eq:level-deep-exclusion}--\eqref{eq:level-radial-nondegeneracy},
we have $0<z=R(t,\omega)-r<L$ and $g=|\nabla u|\ge m_L/2$.
With $\nu=-\nabla u/g$, \eqref{high:strip-hessian} yields,
uniformly for $0<u\le\lambda_0$,
\[
B:=u^2D^2\log u=uD^2u-\nabla u\otimes\nabla u
=-\frac{ug}{r}P_{\nu^\perp}
+(uu_{\nu\nu}-g^2)\nu\otimes\nu+o(u/t).
\]

By Proposition~\ref{prop:physical-c2}, we have
$uu_{\nu\nu}-g^2=q_*(z)q_*''(z)-q_*'(z)^2+o(1)$ uniformly.
For $z>0$, the limiting expression equals
$q_*(z)^2(\log q_*)''(z)<0$ by \eqref{eq:semiwave-log-concavity},
while at $z=0$ it equals $-q_*'(0)^2<0$.
By continuity and compactness of $[0,L]$, there exists $a_0>0$
such that $uu_{\nu\nu}-g^2\le-a_0$ for all sufficiently large $t$.
Moreover, since $g\ge m_L/2$ and $r\sim c_*t$, we have
$ug/r\ge b_0u/t$ for some $b_0>0$.
Using $u/t\le1$ and $P_{\nu^\perp}+\nu\otimes\nu=\mathrm{Id}$,
we obtain
$B\le-(\min\{a_0,b_0\}+o(1))(u/t)\mathrm{Id}$.
Thus, with $c_0=\frac12\min\{a_0,b_0\}$, we have
$B\le-(c_0u/t)\mathrm{Id}$ for all sufficiently large $t$.
Dividing by $u^2$ gives
$D^2\log u\le-(c_0/(tu))\mathrm{Id}\le-(c_0/t)\mathrm{Id}$.

Combining the two regions with $a=\min\{a_h,c_0\}$ proves
\eqref{eq:quantitative-log-concavity}.
By Theorem~\ref{thm:boundary} at $\lambda=0$, $\Omega(t)$ is
convex at these times. Hence $\log u(t,\cdot)$ is concave on
$\Omega(t)$, and the log-concavity inequality extends to $u^0$
since it holds automatically whenever either endpoint lies
outside $\Omega(t)$.

Finally, fix $z_0>0$ and set $X=(R(t,\omega)-z_0)\omega$.
By \eqref{eq:physical-c2-convergence}, $u(t,X)\to q_*(z_0)>0$
and
\[
D_x^2\log u(t,X)[\omega,\omega]
=\frac{D_x^2u(t,X)[\omega,\omega]}{u(t,X)}
-\frac{(\omega\cdot\nabla u(t,X))^2}{u(t,X)^2}
\longrightarrow(\log q_*)''(z_0)
\]
uniformly in $\omega$.
If $(\log q_*)''(z_0)>0$, this contradicts log-concavity
for every sufficiently large $t$.
\end{proof}

Together with Section~\ref{sec:quasiconcavity}, Proposition~\ref{prop:log-concavity}
completes the proof of Theorem~\ref{thm:quasiconcavity}.

\begin{example}[A polynomial monostable reaction]\label{prop:nonlogconcavity}
Take $\mu=100$, $p=1/100$ and set
\[
 P(s)=(1-s)\bigl[p(1+s)+s(1-2s)^2\bigr],\qquad
 f(s)=P(s)(1-P'(s)).
\]
Since $1-P'(s)=s\bigl((4s-3)^2+1+2p\bigr)$, the polynomial $f$ is
positive on $(0,1)$ and negative on $(1,\infty)$, with simple zeros
at $0$ and $1$. It satisfies the monostable hypotheses and
\eqref{eq:local-c2}.

Let $q_*'=P(q_*)$ with $q_*(0)=0$. Since $P>0$ on $[0,1)$ and $P$ has
a simple zero at $1$, $q_*$ increases to $1$ as $z\to\infty$.
We have $q_*''-q_*'+f(q_*)=0$ and $\mu q_*'(0)=1$, so $(1,q_*)$ is the
semi-wave in \eqref{eq:semiwave}. At $s=q_*(z_0)=2/3$,
\[
 sP'(s)-P(s)=\frac4{27}-\frac{13p}{9}=\frac{361}{2700}>0,\qquad
 (\log q_*)''(z_0)=\frac{P(s)}{s^2}\bigl(sP'(s)-P(s)\bigr)>0 .
\]
Thus every spreading solution for this reaction is eventually
quasiconcave by Theorem~\ref{thm:quasiconcavity}, but fails to be
log-concave at every sufficiently large time by
Proposition~\ref{prop:log-concavity}.
\end{example}

\appendix
\section{Possibly disconnected initial sets}\label{app:initial-sets}
Fix $T>0$, take a sufficiently large ball $G$ centered at the origin
and write $G_T=(0,T)\times G$.

\emph{Weak solutions.}
Since $(u_0-\varepsilon)_+$ has compact support in $\Omega_0$
and converges to $u_0$ in $H^1(\Omega_0)$, the zero extension
$\widetilde u_0$ belongs to $C(\overline G)\cap H_0^1(G)$.
The interior ball condition implies $|\partial\Omega_0|=0$
by the Lebesgue density theorem.
We use the weak formulation of \cite[Definition 2.1]{DG2012}
with zero lateral trace and initial enthalpy
$\mathfrak h_0=\widetilde u_0-\mu^{-1}\mathbf1_{G\setminus\Omega_0}$.
Since the approximation \cite[(3.2)]{DG2012} is carried out
on the fixed ball $G$, the proofs of existence, uniqueness
and comparison in \cite[Theorems 3.1, 3.5 and 4.3]{DG2012}
apply without change, as does the support bound in
\cite[Section 4]{DG2012}.

\emph{Time integration.}
For the smooth approximation from above following
\cite[(2.4)]{DMW2014}, we choose an upper semicontinuous
representative of the initial enthalpy $\mathfrak h_0$ by
setting it equal to zero on $\partial\Omega_0$, a set of
measure zero.
The construction in \cite[Section 2, through Proposition 2.7]{DMW2014}
applies with the comparison in Proposition~2.4 carried out
on balls compactly contained in $\Omega_0$.
It gives $B\in W_p^{2,1}(G_T)$ for every $1<p<\infty$,
with zero parabolic data and increasing positive sets.
Take $U=B_t$ in $\{B>0\}$, where it is continuous and positive,
and $U=0$ elsewhere.

For $t>0$, put $\mathfrak h=U-\mu^{-1}\mathbf1_{\{B=0\}}$.
To identify $U$ with the preceding weak solution, test
\cite[(2.11)]{DMW2014} with $-\phi_t$ for smooth $\phi$
vanishing on the lateral boundary and at $T$.
Since $B$ and $\phi_t$ have zero lateral trace,
$B(0)=0$ and $\Delta\phi(T)=0$, we have
\[
\int_{G_T}(\Delta B)\phi_t
=\int_{G_T}B\Delta\phi_t
=-\int_{G_T}U\Delta\phi.
\]
Hence \cite[(2.14)]{DMW2014} holds for the adjoint tests in
\cite[(3.9)--(3.10)]{DG2012}, as does the corresponding
identity for the weak solution by its zero lateral trace.
In the two formulations, $U$ and $u^0$ are the positive
parts of their respective bounded enthalpies. 
Thus the duality argument there applies without requiring
any derivatives of $U$ and identifies the two enthalpies,
giving $U=u^0$ a.e.\ as in \cite[Theorem 2.9]{DMW2014}.

Taking $U$ as the representative of $u^0$, we have
$\Omega(t)=\{U(t,\cdot)>0\}=\{B(t,\cdot)>0\}$.
By interior continuity and monotone expansion, both $U$ and
$\mathfrak h$ are left-continuous in time at each spatial point.
Hence \cite[(2.11)]{DMW2014} holds in spatial distributions
at every positive time by dominated convergence.

\emph{Reflection and local regularity.}
The reflection argument in \cite[Lemmas 4.1--4.3]{DMW2014}
applies without change, since the separating planes place the
entire convex hull $K$ on one side, leaving zero initial data
on the opposite cap in the approximating problems
\cite[(3.2)]{DG2012}.
The cone and graph arguments of
\cite[Theorem 3.6 and Section 4]{DMW2014} are local outside $K$,
where the initial enthalpy is constant.
The history estimates use local regularity along vertical
time segments and monotone expansion of the positive sets.
Thus the local regularity arguments of
\cite[Lemma 3.7 and proof of Theorem 3.15]{DMW2014}
apply equally to the present initial sets.

\section[Proof of the uniform boundary estimates]{Proof of the uniform boundary estimates}
\label{app:uniform-regularity}

\begin{proof}[Proof of Proposition~\ref{prop:boundary-charts}]
We use the notation of Section~\ref{sec:uniform-regularity}.
For fixed $S,L>0$, we seek estimates uniform in the late
boundary center $(t_*,x_*)$, the choice of $Q$ and the
skew-symmetric matrix $A$ with $\|A\|_{\mathrm{op}}\le1$.
We work on slightly enlarged windows throughout.
Outside $K$, the free boundary is locally a graph
	of parabolic class $\mathcal H^{2+\alpha_0}$,
	$u^0$ is locally H\"older continuous, and $\nabla_xu$
	has a continuous inner trace
	\cite[Lemma 3.7 and proof of Theorem 3.15]{DMW2014}.
	The Stefan condition $V_n=-\mu u_\nu$ then follows
	by local integration by parts in the weak formulation,
	as in \cite[proof of Theorem 2.3]{DG2012}.

\emph{Step 1. Time integration.}
Write $k_*=x_*/R_*$ and $\partial_i=Q\mathbf e_i\cdot\nabla_x$.
We keep these directions fixed throughout the time integration.
Fix $T>0$ sufficiently large so that $\Gamma(t)\cap K=\varnothing$
and \eqref{eq:spherical-first-bound} holds for all $t\ge T$.
For any fixed $L>0$, by \eqref{eq:min-radius-diverges},
\[
\inf_{x\in B_L(x_*)}|x|
=R_*-L\ge r_*(t_*)-L\longrightarrow\infty.
\]
Since $\Omega(T)$ is bounded and the domains expand
\cite[Theorem 1.2]{DMW2014}, for all sufficiently large $t_*$ we have
\[
B_L(x_*)\cap\overline{\Omega(s)}=\varnothing
\qquad(0\le s\le T).
\]
Thus $u^0(s,x)=0$ for $0\le s\le T$ and $x\in B_L(x_*)$,
and all time integrals below may be taken from $T$ onwards.

Put
\begin{equation}\label{eq:post-time-integrals}
 B(t,x)=\int_0^t u^0(s,x)\,ds,\qquad
 J(t,x)=\int_0^t f(u^0(s,x))\,ds,\qquad v=-B_N .
\end{equation}
With $M_0$ from \eqref{eq:global-bound} and $M=\max_{[0,M_0]}|f'|$,
the integrated identity
\cite[Propositions 2.7 and 3.1]{DMW2014} gives in this box
\begin{equation}\label{eq:post-integrated-equation}
 \Delta B=u^0+\mu^{-1}{\bf1}_{\Omega(t)}-J,\qquad
 |J|\le MB,\qquad B=\nabla B=0\quad\text{on }\Gamma(t).
\end{equation}
Indeed, by \cite[Proposition 2.8]{DMW2014}, we have
\((\partial_t-\Delta)u^0=f(u^0)-\mu^{-1}\partial_t\mathbf1_{\Omega(t)}\)
in distributions.
Integrating from $T$ to $t$ gives the first identity in
\eqref{eq:post-integrated-equation}, since
$B_L(x_*)\cap\overline{\Omega(T)}=\varnothing$.
On each finite time interval,
\cite[Theorem~2.9]{DMW2014} and parabolic Sobolev
embedding give $B\in\mathcal H^{1+\gamma}_{\mathrm{loc}}$
for every $\gamma\in(0,1)$.
Since $B\ge0$ and $B=0$ on $\Gamma(t)$ by monotone expansion,
we also have $\nabla B=0$ there.

For $Z=\partial_i$ ($1\le i\le N$) or $X_A$, let $h=Zu$ in
the positive phase and extend $h$ by zero. We claim that
\begin{equation}\label{eq:post-history-derivatives}
	ZB=\int_0^t h\,ds,\qquad
	ZJ=\int_0^t f'(u^0)h\,ds,\qquad
	\int_0^t |h(s,x)|\,ds\le C v(t,x).
\end{equation}
For each fixed $t$, the first two identities hold in the
sense of spatial distributions, by integration by parts
at each time $s$ and Fubini's theorem, since both $u$
and $f(u)$ have zero boundary trace.
Integrating \eqref{eq:chart-cone} in time gives the last
inequality for almost every $x$.
For each fixed $s$, the zero extension of $|Zu(s,\cdot)|$
is lower semicontinuous. Hence, by Fatou's lemma,
$x\mapsto\int_0^t|h(s,x)|\,ds$ is lower semicontinuous.
Since $v(t,\cdot)$ is continuous, the inequality holds
for every $x$.

\emph{Step 2. Speed and common graphs.}
We first establish a uniform version of the quadratic growth
estimate in \cite[Lemma 3.2]{DMW2014}.
For $t\ge T$ and $p\in\R^N$ with $B(t,p)=0$ and
$B_8(p)\cap\overline{\Omega(T)}=\varnothing$,
we have, uniformly for $0<r\le1$,
\begin{equation}\label{eq:chart-growth}
	\sup_{B_r(p)}(B+r|\nabla B|)\le Cr^2 .
\end{equation}
Indeed, by \eqref{eq:post-integrated-equation},
\[
\Delta B+\frac JB B
=u^0+\mu^{-1}{\bf1}_{\Omega(t)}
\qquad\text{in }B_{8r}(p),
\]
where $J/B$ is set to zero on $\{B=0\}$.
Since $|J/B|\le M$ and $0\le u^0\le M_0$, the elliptic
Harnack inequality with bounded source
\cite[Theorems 8.17 and 8.18]{GT2001} gives, after scaling,
\(\sup_{B_{2r}(p)}B
\le C\left(\inf_{B_{2r}(p)}B
+r^2(M_0+\mu^{-1})\right)
\le Cr^2,\)
since $B\ge0$ and $B(t,p)=0$.
Consequently, $\|\Delta B\|_{L^\infty(B_{2r}(p))}\le C$.
The interior gradient estimate
\cite[Theorem 3.9]{GT2001}, applied by standard mollification,
then yields \(\sup_{B_r(p)}|\nabla B|
\le C\left(
r^{-1}\sup_{B_{2r}(p)}B
+r\|\Delta B\|_{L^\infty(B_{2r}(p))}
\right)
\le Cr,\)
which proves \eqref{eq:chart-growth}.

We adapt the barrier of \cite[Lemmas 3.11--3.12]{DMW2014}.
Fix $p\in\Gamma(s)$ at a late time and put $Y=x-p+p/|p|$,
$H=-Y\cdot\nabla B$. In $B_\rho(p)\times[s-\rho^2,s]$ with $\rho$
uniformly small, $Y\cdot(x-k)>0$ for all $k\in K$.
Thus $H\ge0$ and $Y\cdot\nabla(J+MB)\le0$ by reflection and \eqref{eq:post-history-derivatives}, since
$f'+M\ge0$. Since $B(t,p)=0$ for $t\le s$, \eqref{eq:chart-growth} gives
$|J|\le C\rho^2$ throughout the cylinder. Choose $\rho$ so that
$2|J|\le\mu^{-1}$. In the positive phase
\[
 (\partial_t-\Delta+M)H
 =2\Delta B-Y\cdot\nabla(J+MB)\ge\mu^{-1}.
\]
This identity holds locally in the strong parabolic sense.
Indeed, $\nabla J$ is locally bounded by \eqref{eq:post-history-derivatives} and \eqref{eq:chart-growth},
and the differentiated heat equation for $B$ gives local
$W_p^{2,1}$ regularity of its spatial derivatives for finite $p>1$.
We construct a supersolution of the form
\[
\overline u(t,x)=C_1\bigl(|x-p|^2+s-t\bigr)+C_2H(t,x)
\]
in the positive phase of $B_\rho(p)\times[s-\rho^2,s]$.
Since $H\ge0$, choosing $C_1\rho^2\ge M_0$ ensures that
$\overline u\ge u$ on the lateral and bottom boundaries,
while $\overline u\ge0=u$ on the free boundary.
Moreover,
\[
(\partial_t-\Delta+M)\overline u
\ge -(2N+1)C_1+C_2/\mu
\ge 2MM_0
\ge f(u)+Mu,
\]
provided that $C_2/\mu\ge(2N+1)C_1+2MM_0$.
The comparison principle therefore gives $u\le\overline u$
throughout the positive phase of the cylinder.

For $x\in\Omega(s)$ sufficiently close to the boundary,
choose $p\in\Gamma(s)$ such that
$|x-p|=d_s(x):=\dist(x,\Omega(s)^c)$.
Applying \eqref{eq:chart-growth} at radius $2|x-p|$ gives
$H(s,x)\le C|x-p|$, whence
\[
0\le u(s,x)\le C_1|x-p|^2+C_2H(s,x)\le C d_s(x).
\]
Since $s$ is arbitrary and $u\le M_0$, increasing $C$ away
from the boundary yields, for all sufficiently large $t$,
\begin{equation}\label{eq:boundary-linear-growth}
	0\le u(t,x)\le C d_t(x),\qquad x\in\Omega(t).
\end{equation}
Taking the inner normal trace gives $0\le-u_\nu\le C$ on
$\Gamma(t)$. The Stefan condition $V_n=-\mu u_\nu$,
together with $R_t(\nu\cdot\omega)=V_n$ and
\eqref{eq:normal-angle}, thus yields
$0\le V_n\le C$ and $0\le R_t\le C_R$,
proving the speed bounds in \eqref{eq:upper-speed}.

We now construct the graph on a common window. Recall that
$g(\tau,y)=|x|-R(t_*+\tau,x/|x|)$ for $x=x_*+Qy$.
By \eqref{eq:pre-defining-gradient}, $\partial_{y_N}g\ge1/2$
on each fixed box for all sufficiently large $t_*$.
Integrating \eqref{eq:pre-defining-gradient} along the segment
from $0$ to $y$ gives
\[
g(\tau,y)=g(\tau,0)+y_N+O_{S,L}(R_*^{-1}).
\]
Since $|g(\tau,0)|\le C_R|\tau|$, taking the vertical half-height
larger than $C_R(S+1)+L+3$ gives opposite endpoint signs with fixed
margins on $|\tau|\le S+1$, $|y'|\le L+1$ for late centers.
Consequently, for each $(\tau,y')$, there is a unique root
$y_N=F(\tau,y')$ of $g=0$, and the positive domain in the box
is precisely $y_N<F(\tau,y')$.
At $y'=0$ we have $F(\tau,0)=R(t_*+\tau,k_*)-R_*$.
By implicit differentiation and \eqref{eq:pre-defining-gradient},
\begin{equation}\label{eq:pre-small-slope}
	\|F\|_\infty+R_*\|D'F\|_\infty\le C_{S,L},\qquad
	0\le F_\tau=R_t/\partial_{y_N}g\le2C_R .
\end{equation}

Since $|F(\tau,y')|\le C_R(S+1)+1$ for all
	sufficiently large $t_*$, our choice of the vertical
	half-height ensures that the entire strip
	$-L\le y_N-F(\tau,y')\le0$ lies in the box with a fixed
	margin.

\emph{Step 3. A nondegenerate denominator.}
In a thin inner strip $d=d_t(x)$ is comparable to $F-y_N$.
By \eqref{eq:chart-cone}, \eqref{eq:post-history-derivatives}
and \eqref{eq:chart-growth},
\[
 0\le v\le Cd,\qquad |D'B|+|D'J|\le Cd/R_*,
 \qquad |X_AB|+|X_AJ|+|J_N|\le Cd .
\]
For each fixed $t$, the above bounds on the weak spatial
derivatives of $J$ hold for almost every $x$.
Write $Q_r^-(t,x)=(t-r^2,t]\times B_r(x)$. By the radial representation and the bound on $R_t$,
$0\le d_t(x)-d_s(x)\le C_R(t-s)$ for late $s\le t$.
Thus $Q^-_{d/2}(t,x)$ stays inside for small $d$, and the depth
there is at most $2d$. 
By \eqref{eq:boundary-linear-growth}, we have $u=O(d)$
throughout this cylinder.
The interior heat gradient estimate applied to $u$
and to $(\partial_t-\Delta)B_i=J_i$ for $i<N$ gives
\[
|\nabla u|\le C,\qquad |\nabla B_i|\le C/R_*\quad(i<N).
\]
Hence \eqref{eq:post-integrated-equation}, together with
\eqref{eq:boundary-linear-growth} and \eqref{eq:chart-growth},
gives
$B_{NN}=\mu^{-1}+u-J-\sum_{i<N}B_{ii}=\mu^{-1}+O(d+R_*^{-1})$.
Shrinking the strip and integrating
vertically from the graph yields, with uniform positive constants,
\begin{equation}\label{eq:post-positive-integrated-hessian}
 m_B\le B_{NN}\le M_B,\qquad C^{-1}d\le v\le Cd .
\end{equation}
Also $v_t=-u_N$, so $v$ is uniformly Lipschitz in space and time
in the strip, including its extension by zero across the graph.

\emph{Step 4. Boundary quotients.}
We first identify the boundary traces of the quotients and
establish preliminary H\"older estimates. We then improve
the regularity of the traces by an affine approximation argument.

\emph{(i) Boundary traces and preliminary H\"older estimates.}
The functions $v,B_i$ ($i<N$), $u$ and $X_AB$ vanish on the graph.
By \eqref{eq:post-integrated-equation},
$(\partial_t-\Delta)B=J-\mu^{-1}$ in the positive phase.
Since $A$ is skew-symmetric, $X_A$ commutes with the heat
operator, as do the fixed spatial derivatives. Thus the heat
sources of $v,B_i,u$ and $X_AB$ in the sense of distributions
are $-J_N,J_i,f(u)$ and $X_AJ$, respectively.
By Steps~2--3, the functions and their sources are $O(d)$,
with the source bounds understood almost everywhere.
On interior cylinders we mollify the equations in space and time,
apply the interior $W_p^{2,1}$ estimate
\cite[Corollary~7.21 and Theorem~7.22]{Lieberman1996} on smaller
cylinders and pass to the limit by weak compactness. Thus
$v,B_i,u$ and $X_AB$ belong locally to $W_p^{2,1}$ for every
finite $p>N+2$.
They are strong solutions in the sense of
\cite[Definition~2.1]{TorresLatorre2024}, with continuous spatial
gradients in the interior by parabolic Sobolev embedding.

For each fixed $t$, the spatial identities in
\eqref{eq:post-history-derivatives} and $|f'|\le M$ give
$|\nabla_x J(t,\cdot)|\le Cv(t,\cdot)$ almost everywhere in the
box for the weak gradient. Hence $J(t,\cdot)$ is locally Lipschitz
across the graph.
By Step~3, $|\nabla_x u|\le C$, so $u(t,\cdot)$ is locally
Lipschitz up to the graph. Since the graph at that time is
locally $C^{2,\alpha_0}$ in space and $B=0$ there, elliptic boundary Schauder
regularity \cite[Lemma 6.18]{GT2001} applied to
\eqref{eq:post-integrated-equation} in the positive phase
gives the inner Hessian trace of $B$. 
Since $\nabla B=0$ on the graph, $D^2B\,\eta=0$ for every
tangential vector $\eta$. Together with $\Delta B=\mu^{-1}$
on the inner side, this gives
$D^2B=\mu^{-1}\nu\otimes\nu$.
Writing $\nu_i=\nu\cdot Q\mathbf e_i$, we have
$v_N=-B_{NN}=-\mu^{-1}\nu_N^2<0$ and
$B_{iN}=\mu^{-1}\nu_i\nu_N$.
Moreover, $u_N=u_\nu\nu_N$ and \(\partial_N(X_AB)
=(Ak_*)\cdot\nabla B+Ax\cdot D^2B\,k_*
=-\mu^{-1}\nu_N b_A\)
on the graph. 
Applying l'Hôpital's rule in the $y_N$-direction at fixed
$(\tau,y')$ and using $\nu_i=-F_i\nu_N$ for $i<N$ and
$F_\tau\nu_N=-\mu u_\nu$, we obtain the vertical inner limits
\begin{equation}\label{eq:post-graph-traces}
	\left.\frac{B_i}{v}\right|_\Gamma=F_i,\qquad
	\left.\frac{u}{v}\right|_\Gamma=F_\tau,\qquad
	\left.\frac{X_AB}{v}\right|_\Gamma=\frac{b_A}{\nu_N}.
\end{equation}

Fix $\alpha_0<\gamma<1$. To obtain a uniform
$\mathcal H^{1+\gamma}$ bound for the graph, we first apply
Torres-Latorre~\cite[Theorem 1.2]{TorresLatorre2024}
to the three quotients in \eqref{eq:post-graph-traces}.
Since the universal regularity exponent there is $1$ for the
Laplacian, we take $p_0>(N+2)/(1-\gamma)$.
Let $c_0>0$ be the smallness constant in that theorem.
Let $U$ be any of the numerators $B_i$ ($i<N$), $u$ or $X_AB$.
We write $U$ and $v=-B_N$ in the fixed coordinates $(\tau,y)$,
retaining the original directions of differentiation.
At a graph point $P=(s,p)$ with $p_N=F(s,p')$, set
\[
 (\tau,y',y_N)=(s+r^2\sigma,p'+r\xi',p_N-r\xi_N).
\]
Write $\mathcal C_a^-=(-a^2,0)\times B'_a\times(-a,a)$.
In $\mathcal C_1^-$ the rescaled positive
phase is $\xi_N>\widetilde F_r(\sigma,\xi')$, where
$\widetilde F_r(\sigma,\xi')=r^{-1}\bigl(p_N-F(s+r^2\sigma,p'+r\xi')\bigr)$.
By \eqref{eq:pre-small-slope},
$\|D'\widetilde F_r\|_\infty\le C/R_*$ and
$\|\partial_\sigma \widetilde F_r\|_\infty\le Cr$.
Since $\widetilde F_r(0,0)=0$, its parabolic Lipschitz norm is
$O(R_*^{-1}+r)$, hence at most $\min\{c_0,1/8\}$
for small $r$ and late centers.

At corresponding points set
$\widetilde U(\sigma,\xi)=U(\tau,y)/(\bar Cr)$ and
$\widetilde v(\sigma,\xi)=v(\tau,y)/M_r$, where $M_r$ is the
supremum of $v$ on the positive phase in the box corresponding
to $\mathcal C_1^-$.
There $d\le Cr$, while $d\ge r/4$ at the point corresponding
to $(\sigma,\xi)=(-3/4,\mathbf e_N/2)$, since
$B_{1/4}(\mathbf e_N/2)$ lies in the rescaled positive phase
at $\sigma=-3/4$.
Thus \eqref{eq:post-positive-integrated-hessian} gives
$M_r\asymp r$, $\widetilde v>0$ in the positive phase,
$\|\widetilde v\|_\infty=1$ and
$\widetilde v(-3/4,\mathbf e_N/2)\ge m$
for some uniform $m>0$.
Since $|U|\le Cd$, a fixed large $\bar C$ gives
$\|\widetilde U\|_\infty\le1$.
The original sources are $O(r)$ and acquire factors
$r^2/(\bar C r)$ and $r^2/M_r$, respectively.
Thus the rescaled sources are $O(r^2)$, with $L^{p_0}$ norms
at most $1$ and $c_0m$, respectively, for sufficiently small $r$.

The theorem now gives
$\|\widetilde U/\widetilde v\|_{\mathcal H^\gamma}\le C$
up to the graph in $\mathcal C_{1/2}^-$.
Since $\widetilde U/\widetilde v=(M_r/(\bar C r))(U/v)$
with $M_r/(\bar C r)\asymp1$ and $r$ fixed, scaling back
gives uniform $\mathcal H^\gamma$ bounds for all three
quotients in a fixed thin inner strip on smaller windows.
Indeed, sufficiently close points in this strip lie in a common
such cylinder by taking its top time just after the later time
and using the enlarged window. For more distant points,
the estimate follows from $|U|\le Cd$ and $v\ge cd$.
By \eqref{eq:post-graph-traces} and the time Lipschitz bound
on $F$ in \eqref{eq:pre-small-slope}, the graph is uniformly
$\mathcal H^{1+\gamma}$.

\emph{(ii) First-order approximation of the denominator.}
To improve the regularity of the boundary traces in
\eqref{eq:post-graph-traces} to $\mathcal H^{1+\alpha_0}$, we adapt
the affine approximation argument of Banerjee and Garofalo
\cite[proofs of Lemmas~2.6 and~4.4]{BG2016}.
Write $\alpha=\alpha_0$, $\mathcal P=\partial_\tau-\Delta_y$ and
$q_i=B_i/v$ for $i<N$, with $\mathbf q=(q_1,\ldots,q_{N-1})$.
We use the backward cylinders $Q_r^-$ of Step~3.

We first derive a uniform first-order approximation of $v$.
At an interior point $X$ of small depth $h=d(X)$, freeze $q_i$
and set $Z_i=B_i-q_i(X)v$. By Step~3, $Q_{h/2}^-(X)$ lies in
the positive phase and the depth there is at most $2h$.
The $\mathcal H^\gamma$ bound for $q_i$ gives
$|Z_i|=v|q_i-q_i(X)|\le Ch^{1+\gamma}$ in this cylinder, while
$|\mathcal P Z_i|=|J_i+q_i(X)J_N|\le Ch$ almost everywhere.
For $p>N+2$, the rescaled interior $W_p^{2,1}$ estimate and
parabolic Sobolev embedding give, with norms on $Q_{h/2}^-(X)$,
\[
 |\nabla_y Z_i(X)|
 \le C\bigl(h^{-1}\|Z_i\|_\infty+h\|\mathcal P Z_i\|_\infty\bigr)
 \le C(h^\gamma+h^2).
\]
Thus at $X$,
\[
B_{ij}=q_i v_j+O(h^\gamma)\quad(j\le N),\qquad
v_i=-B_{iN}=-q_i v_N+O(h^\gamma).
\]
Since $B_{NN}=-v_N$ and $\Delta B=\mu^{-1}+O(h)$ by
\eqref{eq:post-integrated-equation} and Steps~2--3, summing
$B_{ii}=-q_i^2v_N+O(h^\gamma)$ over $i<N$ yields
\[
-(1+|\mathbf q|^2)v_N=\mu^{-1}+O(h^\gamma),\qquad
\nabla_y v=\frac{(\mathbf q,-1)}{\mu(1+|\mathbf q|^2)}+O(h^\gamma).
\]

Fix a graph point $P=(s,p)$ and let $n_P$ be the inward unit normal
in the $y$-frame. Put $\kappa_P=(\mu\sqrt{1+|\mathbf q(P)|^2})^{-1}
\asymp1$. For every sufficiently small $r>0$, since
$\mathbf q(P)=D'F(s,p')$ by \eqref{eq:post-graph-traces}
and $d\le Cr$ in the positive phase in $Q_r^-(P)$,
we have $\nabla_y v=\kappa_P n_P+O(r^\gamma)$ there.
The spatial $C^{1,\gamma}$ and time Lipschitz bounds on $F$ place
the graph in $|n_P\cdot(y-p)|\le Cr^{1+\gamma}$ in this cylinder.
For an interior point $(\tau,y)\in Q_r^-(P)$, put
$\tilde{y}=(y',F(\tau,y'))$. Since $|y-\tilde{y}|\le Cr$,
the vertical segment joining $y$ to $\tilde{y}$ lies in
$Q_{Cr}^-(P)$ at time $\tau$.
Integrating the gradient estimate along this segment and using
$v(\tau,\tilde{y})=0$, we obtain
\[
v(\tau,y)
=\kappa_P n_P\cdot(y-\tilde{y})+O(r^{1+\gamma})
=\kappa_P n_P\cdot(y-p)+O(r^{1+\gamma}),
\]
where the last equality follows from the tangent-plane estimate
at $(\tau,\tilde{y})$.

Use coordinates $\widehat\tau=\tau-s$ and
$\widehat y=O_P(y-p)$, where $O_P$ is orthogonal and
$O_P n_P=\mathbf e_N$. We transform $U$ and $v$ as scalar
functions, keeping $O_P$ fixed in time, and write
\[
(\widehat U,\widehat v)(\widehat\tau,\widehat y)
=(U,v)(s+\widehat\tau,p+O_P^{\mathsf T}\widehat y).
\]
Write $\widehat{\mathcal P}
=\partial_{\widehat\tau}-\Delta_{\widehat y}$.
In the positive phase in $Q_r^-$, the preceding estimates become
\[
 \widehat v=\kappa_P\widehat y_N+O(r^{1+\gamma}),\qquad
 \nabla_{\widehat y}\widehat v
 =\kappa_P\mathbf e_N+O(r^\gamma).
\]
Below, norms on cylinders are restricted to the positive phase.

\emph{(iii) Improvement of the affine approximation.}
Let $\widehat Z=\widehat U/\Lambda$ with $\Lambda\ge1$ to be fixed.
Suppose $\widehat L(\widehat y)=a+b\cdot\widehat y$,
$b_N=0$, $|a|+|b|\le1$ and
$\|\widehat Z-\widehat v\widehat L\|_{L^\infty(Q_r^-)}
\le r^{2+\alpha}$. Set
\[
E_r(\sigma,\xi)
=r^{-2-\alpha}(\widehat Z-\widehat v\widehat L)
(r^2\sigma,r\xi),\qquad
V_r(\sigma,\xi)=r^{-1}\widehat v(r^2\sigma,r\xi).
\]
In the rescaled positive phase in $Q_1^-$, $|E_r|\le1$,
$E_r$ vanishes on the graph and
$V_r=\kappa_P\xi_N+O(r^\gamma)$.
Write $\mathcal P_{\rm sc}=\partial_\sigma-\Delta_\xi$.
Since both heat sources are $O(d)$ and
$b\cdot\nabla_{\widehat y}\widehat v
=b\cdot(\nabla_{\widehat y}\widehat v-\kappa_P\mathbf e_N)$,
\[
\mathcal P_{\rm sc}E_r
=r^{-\alpha}
\bigl(\widehat{\mathcal P}\widehat Z
-\widehat L\widehat{\mathcal P}\widehat v
+2b\cdot\nabla_{\widehat y}\widehat v\bigr)
(r^2\sigma,r\xi),
\qquad
\|\mathcal P_{\rm sc}E_r\|_\infty
\le C(r^{1-\alpha}+r^{\gamma-\alpha}).
\]

We claim that for some fixed $\theta\in(0,1/4)$ and all sufficiently
small $r$ there is an affine function $H(\xi')$ with uniformly bounded
coefficients such that
\[
\|E_r-V_r H\|_{L^\infty(Q_\theta^-)}\le\theta^{2+\alpha}.
\]
To prove this, consider any sequence $r_k\downarrow0$,
allowing all the data above to vary with $k$.
Since $\kappa_{P_k}\asymp1$, we may pass to a subsequence
such that $\kappa_{P_k}\to\kappa>0$.
For simplicity, we suppress the index $k$ and write
$r$ for $r_k$.
Writing $\mathcal D_r$ for the rescaled positive phase, we have,
with $\varepsilon_r=Cr^\gamma$,
\[
Q_1^-\cap\{\xi_N>\varepsilon_r\}
\subset (\mathcal D_r\cap Q_1^-)
\subset Q_1^-\cap\{\xi_N>-\varepsilon_r\}.
\]
Indeed, put $G(\tau,y)=F(\tau,y')-y_N$, so that the positive
phase is given by $G>0$.
Since $\partial_{n_P}G(P)=\sqrt{1+|D'F(s,p')|^2}\ge1$,
the uniform $\mathcal H^\gamma$ bound on $D'F$ gives
$\partial_{n_P}G\ge1/2$ on a common neighborhood of $P$.
On the tangent plane $y_N=p_N+D'F(s,p')\cdot(y'-p')$,
the spatial $C^{1,\gamma}$ and time Lipschitz bounds on $F$ yield
$|G(\tau,y)|\le C(|y'-p'|^{1+\gamma}+|\tau-s|)
\le Cr^{1+\gamma}$ in $Q_r^-(P)$.
Integrating along $n_P$ and using
$n_P\cdot(y-p)=r\xi_N$ gives the asserted inclusions.
Since $\alpha<\gamma<1$, we have
$\|\mathcal P_{\rm sc}E_r\|_\infty\to0$.
For every fixed $\delta\in(0,1/4)$, the set
$Q_{3/4}^-\cap\{\xi_N>\delta/2\}$ lies in $\mathcal D_r$
for all sufficiently small $r$.
Interior parabolic $W^{2,1}_{p_0}$ estimates,
followed by parabolic Sobolev embedding, give uniform
H\"older bounds on
$\overline{Q_{1/2}^-}\cap\{\xi_N\ge\delta\}$,
with constants depending on $\delta$.
A diagonal argument yields a further subsequence along which
$E_r$ converges uniformly on each of these sets to a bounded
function $E$ that is caloric above the plane, since the
rescaled sources tend to zero.

To control the boundary, put $\zeta=\xi_N+\varepsilon_r$ and fix
$\ell=1/8$. For $|\xi'_0|\le1/2$ and $-1/4\le\sigma_0\le0$, use
\[
\psi=\ell^{-2}\bigl((N+1)\zeta(2\ell-\zeta)
+|\xi'-\xi'_0|^2+\sigma_0-\sigma\bigr)
\]
in $\mathcal D_r$ where $|\xi'-\xi'_0|<\ell$,
$0<\zeta<\ell$ and $\sigma_0-\ell^2<\sigma\le\sigma_0$.
For small $r$ this region lies in $Q_1^-$, and
$\mathcal P_{\rm sc}\psi
=3\ell^{-2}\ge\|\mathcal P_{\rm sc}E_r\|_\infty$.
Moreover, $\psi\ge0$ on the graph and $\psi\ge1$ on
$|\xi'-\xi'_0|=\ell$, $\zeta=\ell$ or
$\sigma=\sigma_0-\ell^2$.
Since $\mathcal D_r\cap Q_1^-\subset\{\zeta>0\}$,
there is no additional artificial boundary at $\zeta=0$.
The functions $\pm E_r-\psi$ are continuous up to the
parabolic boundary and satisfy
$\mathcal P_{\rm sc}(\pm E_r-\psi)\le0$ in distributions.
The parabolic maximum principle therefore gives
\[
|E_r(\sigma_0,\xi'_0,\xi_N)|
\le\psi(\sigma_0,\xi'_0,\xi_N)
=\ell^{-2}(N+1)\zeta(2\ell-\zeta)
\le C\zeta
\]
in the positive phase for $0<\zeta<\ell$, where \(C=16(N+1)\).

Consequently, after zero extension, $E_r$ converges uniformly
on $Q_{1/2}^-$ along the same subsequence to the zero extension
of $E$. Indeed, passing to the limit in the barrier estimate
gives $|E|\le C\xi_N$ for $0<\xi_N<\ell/2$, so that $E$ has
zero trace on the plane. For any fixed $\delta\in(0,\ell/2)$
and all sufficiently small $r$, both zero extensions vanish
for $\xi_N\le-\delta$, while on $|\xi_N|<\delta$ the barrier
estimate gives $|E_r|+|E|\le C(\delta+\varepsilon_r)$.
Combining this with uniform convergence on $\xi_N\ge\delta$
in $\overline{Q_{1/2}^-}$ and letting $\delta\downarrow0$
gives the asserted uniform convergence.
Similarly, after zero extension,
$V_r\to\kappa(\xi_N)_+$ uniformly, by the expansion of $V_r$
and the inclusions for $\mathcal D_r$.

Let $\widetilde E$ denote the odd reflection of $E$ across
$\{\xi_N=0\}$. We show that $\widetilde E$ is caloric.
Indeed, for a smooth test function $\varphi$ compactly supported
in $(-1/4,0)\times B_{1/2}$, put
$\Psi(\sigma,\xi)=\varphi(\sigma,\xi',\xi_N)
-\varphi(\sigma,\xi',-\xi_N)$.
Take a smooth cutoff $\chi_\eta(\xi_N)$ which vanishes for
$\xi_N\le\eta$ and equals one for $\xi_N\ge2\eta$, with
$|\chi_\eta'|\le C/\eta$ and $|\chi_\eta''|\le C/\eta^2$.
Testing the equation for $E$ against $\chi_\eta\Psi$
in the upper half-cylinder gives
\[
\int_{\xi_N>0} E\chi_\eta
(-\partial_\sigma\Psi-\Delta_\xi\Psi)
=
\int_{\xi_N>0} E
\bigl(2\chi_\eta'\partial_{\xi_N}\Psi+\chi_\eta''\Psi\bigr).
\]
In the cutoff layer $\eta<\xi_N<2\eta$, both $E$ and $\Psi$
are $O(\eta)$, while $\partial_{\xi_N}\Psi=O(1)$.
The integrand on the right is therefore $O(1)$ on a set of
measure $O(\eta)$, so the right-hand side is $O(\eta)$.
Letting $\eta\downarrow0$ and changing variables by reflection
in the term involving $\varphi(\sigma,\xi',-\xi_N)$ gives
$\mathcal P_{\rm sc}\widetilde E=0$ in distributions.

By oddness, the second-order parabolic Taylor polynomial of
$\widetilde E$ at zero has the form $\xi_N H_0(\xi')$,
with $H_0$ affine and coefficients uniformly bounded by
interior estimates. The same estimates give \(\|\widetilde E-\xi_NH_0(\xi')\|_{L^\infty(Q_\theta^-)}
\le C\theta^3\) for $\theta\in(0,1/4)$.
Fix $\theta$ so that $C\theta^3\le\theta^{2+\alpha}/2$.
For the zero extension of $E$, the corresponding approximation
is $(\xi_N)_+H_0(\xi')$.
Taking $H=H_0/\kappa$, whose coefficients are uniformly bounded
since $\kappa$ is bounded away from zero, we obtain
\[
\|E-\kappa(\xi_N)_+H\|_{L^\infty(Q_\theta^-)}
\le \tfrac12\theta^{2+\alpha}.
\]
By the uniform convergence of the zero extensions of $E_r$
and $V_r$, it follows that
$\|E_r-V_rH\|_{L^\infty(Q_\theta^-)}
\le\tfrac12\theta^{2+\alpha}+o(1)\le\theta^{2+\alpha}$
along the subsequence for all sufficiently small $r$.
Since $\theta$ and the coefficient bound for $H$ are
independent of the sequence, any sequence along which the
claim fails would yield a contradiction. This proves the claim
uniformly for small $r$.

\emph{(iv) Iteration.}
Scaling back, we obtain
$\|\widehat Z-\widehat v\widehat L_{\rm new}\|_{L^\infty(Q_{\theta r}^-)}
\le(\theta r)^{2+\alpha}$, where
$\widehat L_{\rm new}(\widehat y)
=\widehat L(\widehat y)+r^{1+\alpha}H(\widehat y'/r)$.
Writing $H(\xi')=c+\beta\cdot\xi'$, the correction is
$r^{1+\alpha}c+r^\alpha\beta\cdot\widehat y'$.
Thus $b_N=0$ is preserved, and the increments of $a$ and $b$
are bounded by $C_1r^{1+\alpha}$ and $C_1r^\alpha$, respectively.
Choose a common starting radius $r_0\le1$ small enough for the
claim and for $2C_1r_0^\alpha/(1-\theta^\alpha)\le1$.
The choice of $r_0$ is uniform for $\Lambda\ge1$.
Since $|\widehat U|\le Cd$, we have
$\|\widehat U\|_{L^\infty(Q_{r_0}^-)}\le Cr_0$ with a uniform $C$.
We now fix $\Lambda=\max\{1,Cr_0^{-1-\alpha}\}$, so that
$\|\widehat Z\|_{L^\infty(Q_{r_0}^-)}
\le Cr_0/\Lambda\le r_0^{2+\alpha}$.
Set $r_j=\theta^jr_0$ and start with $\widehat L_0=0$.
Since the total coefficient increments are bounded by
$2C_1\sum_{j=0}^\infty r_j^\alpha
=2C_1r_0^\alpha/(1-\theta^\alpha)\le1$,
the coefficient bound persists throughout the iteration, giving
$\|\widehat Z-\widehat v\widehat L_j\|_{L^\infty(Q_{r_j}^-)}
\le r_j^{2+\alpha}$ for every $j\ge0$.
The affine functions $\widehat L_j$ converge to
$\widehat L_\infty$. Summing the increments from scale $r_j$
onwards gives
\(|\widehat L_\infty(0)-\widehat L_j(0)|
+r_j|\nabla_{\widehat y}\widehat L_\infty
-\nabla_{\widehat y}\widehat L_j|
\le Cr_j^{1+\alpha}\).
Thus $\|\widehat L_\infty-\widehat L_j\|_{L^\infty(B_{r_j})}
\le Cr_j^{1+\alpha}$.
Since $\widehat v=O(r_j)$ in $Q_{r_j}^-$, we obtain
$\|\widehat Z-\widehat v\widehat L_\infty\|_{L^\infty(Q_{r_j}^-)}
\le Cr_j^{2+\alpha}$.
For $r_{j+1}<r\le r_j$, the same estimate with $r$ in place
of $r_j$ follows from $Q_r^-\subset Q_{r_j}^-$ and
$r_j<r/\theta$.
Returning to $U$ and the fixed $(\tau,y)$ coordinates, set
$L_P(y)=\Lambda\widehat L_\infty(O_P(y-p))$.
Then $|L_P(p)|+|\nabla_yL_P|\le C$ and
\begin{equation}\label{eq:affine-approximation}
	\|U-vL_P\|_{L^\infty(Q_r^-(P))}\le Cr^{2+\alpha_0}
	\qquad(0<r\le r_0).
\end{equation}

\emph{(v) Regularity of the boundary traces.}
Setting $\tau=s$, $y=p-h\mathbf e_N$ and $r=2h$, we have
$v(s,y)\ge ch$ by \eqref{eq:post-positive-integrated-hessian}.
Dividing by $v$ gives
$|(U/v)(s,y)-L_P(y)|\le Ch^{1+\alpha_0}$.
Letting $h\downarrow0$, we obtain $L_P(p)=(U/v)|_P$.
For two graph points $P=(s,p)$ and $\bar P=(\bar s,q)$ at small
parabolic distance $\rho=|p-q|+|\bar s-s|^{1/2}$, assume
$s\le\bar s$ by symmetry. At $\tau=s$ the ball
$B_{\rho/2}(p-3\rho\mathbf e_N)$ lies in \(Q_{5\rho}^-(P)\cap Q_{5\rho}^-(\bar P)\). 
By \eqref{eq:pre-small-slope} and
\eqref{eq:post-positive-integrated-hessian}, this ball lies in
the positive phase and $v\ge c\rho$ there. Using \eqref{eq:affine-approximation} and subtracting the
two approximations on this ball gives
\[
|L_P(y)-L_{\bar P}(y)|v(s,y)\le C\rho^{2+\alpha_0},\qquad
|L_P(y)-L_{\bar P}(y)|\le C\rho^{1+\alpha_0}.
\]
Since $L_P-L_{\bar P}$ is affine and the ball has radius $\rho/2$,
it follows that $|\nabla_y L_P-\nabla_y L_{\bar P}|
\le C\rho^{\alpha_0}$. As both $p$ and $q$ are within $O(\rho)$
of the ball center, the same $O(\rho^{1+\alpha_0})$ bound for
$L_P-L_{\bar P}$ holds at both points. In particular,
\[
\left.\frac{U}{v}\right|_{\bar P}-\left.\frac{U}{v}\right|_P
=\nabla_y L_P\cdot(q-p)+O(\rho^{1+\alpha_0}).
\]
Write $\mathcal T(\tau,y')$ for the trace of $U/v$ at
$(\tau,y',F(\tau,y'))$.
By \eqref{eq:pre-small-slope}, we have
$\rho\asymp|p'-q'|+|\bar s-s|^{1/2}$ for nearby graph points.
Taking $\bar s=s$ and restricting the above expansion to the
graph gives
\[
\partial_{y_i}\mathcal T(s,p')
=\nabla_y L_P\cdot
\bigl(\mathbf e_i+F_i(s,p')\mathbf e_N\bigr),
\qquad i<N.
\]
Since $|\nabla_y L_P-\nabla_y L_{\bar P}|
\le C\rho^{\alpha_0}$ and $D'F$ is uniformly
$\mathcal H^\gamma$ with $\gamma>\alpha_0$, these derivatives
are uniformly $\mathcal H^{\alpha_0}$.
At fixed $p'=q'=y'$, \eqref{eq:pre-small-slope} gives
$|p-q|\le C|\bar s-s|$ and $\rho\asymp|\bar s-s|^{1/2}$.
The same expansion therefore yields
$|\mathcal T(\bar s,y')-\mathcal T(s,y')|
\le C(|\bar s-s|+|\bar s-s|^{(1+\alpha_0)/2})
\le C|\bar s-s|^{(1+\alpha_0)/2}$.
Thus $\mathcal T$ is uniformly $\mathcal H^{1+\alpha_0}$.

Consequently, \eqref{eq:post-graph-traces} and the identity
$\nu_N=(1+|D'F|^2)^{-1/2}$ give, by the H\"older product
and composition estimates,
\begin{equation}\label{eq:rot-b-holder}
	\|D'F\|_{\mathcal H^{1+\alpha_0}}+\|F_\tau\|_{\mathcal H^{1+\alpha_0}}
	+\|b_A\|_{\mathcal H^{1+\alpha_0}}\le C_{S,L}.
\end{equation}
Together with \eqref{eq:pre-small-slope}, this gives
$\|F\|_{\mathcal H^{2+\alpha_0}}\le C_{S,L}$.
Taking $S=L=1$ and evaluating the graph formula for the
second fundamental form at the center gives the curvature
bound in \eqref{eq:upper-speed}.

\emph{Step 5. Regularity of $u$ and its rotational derivatives.}
We apply the change of variables in Section~\ref{sec:uniform-regularity}
to the graph constructed in Step~2. By \eqref{eq:rot-b-holder},
the operator in \eqref{eq:flattened-base} is uniformly parabolic.
The principal form is $|\zeta'-D'F\,\zeta_N|^2+\zeta_N^2$ and all
coefficients have uniform $\mathcal H^{\alpha_0}$ bounds.
Let $\Phi(\tau,z)=(t_*+\tau,x_*+Q(z',F(\tau,z')+z_N))$.
By Step~4(i), $u/v$ is uniformly $\mathcal H^\gamma$
in a fixed thin inner strip up to the graph. Since $v$ is uniformly
Lipschitz by Step~3, the identity $u=v(u/v)$ gives a uniform
$\mathcal H^\gamma$ bound for $u$ there. By \eqref{eq:pre-small-slope},
$\Phi$ is uniformly Lipschitz in the parabolic metric. Hence
$W=u\circ\Phi$ is uniformly $\mathcal H^\gamma$, and $f(W)$ is
uniformly $\mathcal H^{\alpha_0}$ since $\gamma>\alpha_0$ and
$f$ is Lipschitz on $[0,M_0]$.

On each half-cylinder in this strip centered on $z_N=0$,
$W$ is continuous up to the parabolic boundary, vanishes on the
flat face and satisfies $0\le W\le M_0$.
Local Dirichlet Schauder
estimates on nested half-cylinders
\cite[Chapters IV--V, in particular Theorem 5.13]{Lieberman1996}
give the
$\mathcal H^{2+\alpha_0}$ bound for $W$ in the collar.
By \eqref{eq:boundary-linear-growth}, $0\le W\le C|z_N|$,
so we may shrink the collar uniformly to ensure $W\le\delta$
as in \eqref{eq:near-zero}.

By \eqref{eq:chart-cone}, $X_Au$ is uniformly bounded in the collar.
Since $A$ is skew-symmetric, $X_A$ commutes with the heat
operator, and hence
\[
(\partial_t-\Delta-f'(u))X_Au=0
\]
in the sense of distributions in the positive phase.
On the free boundary,
\[
X_Au=-u_\nu b_A=\mu^{-1}F_\tau\nu_N b_A .
\]
By \eqref{eq:rot-b-holder} the boundary data are uniformly
$\mathcal H^{1+\alpha_0}$. In this
collar $f'(u)$ is a uniformly $\mathcal H^{\alpha_0}$ coefficient
by \eqref{eq:near-zero} and the estimate for $W$.

Set $w=(X_Au)\circ\Phi$ and $w_N=\partial_{z_N}w$.
Since $|\det D_zx|=1$, a change of variables
	in the weak formulation gives
\[
w_\tau-\operatorname{div}_z(a\nabla_z w)
=F_\tau w_N+f'(W)w,\qquad
a=\begin{pmatrix}
	I_{N-1}&-D'F\\
	-(D'F)^{\mathsf T}&1+|D'F|^2
\end{pmatrix}.
\]
By \eqref{eq:rot-b-holder}, $a$ is uniformly elliptic
and both $a$ and $F_\tau$ have uniformly bounded
	$\mathcal H^{1+\alpha_0}$ norms.

Choose a fixed smooth subdomain with a flat boundary patch and
cut off the boundary data away from the smaller window, taking
zero data elsewhere and initially.
Extending the cut-off data constantly in the vertical
	direction and multiplying by a fixed smooth cutoff in $z_N$
	gives an extension with uniformly bounded
	$\mathcal H^{1+\alpha_0}$ norm.
	By \cite[Theorem 6.48]{Lieberman1996}, the Dirichlet problem
	with these data for
	\[
	H_\tau-\operatorname{div}_z
	\bigl(a\nabla_z H+F_\tau H\mathbf e_N\bigr)=0
	\]
	admits a weak solution $H$ with uniformly bounded
	$\mathcal H^{1+\alpha_0}$ norm.

Under the inverse change of variables,
	$H\circ\Phi^{-1}$ is caloric in the sense of distributions,
	as follows by changing variables in the weak formulation
	using $|\det D_zx|=1$ and $\partial_{z_N}F_\tau=0$.
	Thus $H$ is classical in the interior.
	For each fixed chart, the estimate for $W$ gives
	$X_Au\in\mathcal H^{1+\alpha_0}_{\mathrm{loc}}$.
	Hence $f'(u)X_Au$ is locally $\mathcal H^{\alpha_0}$ in the collar,
	and interior Schauder regularity in physical coordinates
	gives the same interior classical regularity for $w$.

Writing $\mathcal L_F$ for the operator on the left
	of \eqref{eq:flattened-base}, we therefore have, for $D=w-H$,
	\[
	\mathcal L_F D-f'(W)D=f'(W)H,\qquad
	D|_{z_N=0}=0
	\]
	on the smaller patch.
	The right-hand side is uniformly $\mathcal H^{\alpha_0}$
	and $\|D\|_\infty\le C$.
	Replacing $D$ by $e^{-M(\tau-\tau_0)}D$, where $\tau_0$
	is the initial time of the local cylinder, makes the
	zeroth-order coefficient nonpositive in Lieberman's convention.
	The local Dirichlet Schauder estimate
	\cite[Theorem 5.13]{Lieberman1996} on nested half-cylinders
	gives a uniform $\mathcal H^{2+\alpha_0}$ bound for $D$
	on a still smaller patch.
	Adding back $H$ gives the required
	$\mathcal H^{1+\alpha_0}$ bound for $w$.
This proves \eqref{eq:rot-w-holder} in the collar.

Away from the collar we work in the physical coordinates $(t,x)$,
where the uniform graph and speed bounds provide interior
cylinders of fixed radius.
Interior estimates for $u$ first bound $\nabla u$
and the parabolic Lipschitz norm of $u$, then give the second-order
estimate since $f$ is Lipschitz on $[0,M_0]$.
By \eqref{eq:chart-cone} both $X_Au$ and $f'(u)X_Au$ are bounded.
As in Step~4(i), we mollify the distributional equation
	$(\partial_t-\Delta)X_Au=f'(u)X_Au$ in space and time,
	apply the interior $W_p^{2,1}$ estimates
	\cite[Corollary 7.21 and Theorem 7.22]{Lieberman1996}
	on smaller cylinders and pass to the limit by weak compactness.
	Taking $p>(N+2)/(1-\alpha_0)$, parabolic Sobolev embedding
	gives the required first-order bound.
The graph estimates of Step~4
transfer these interior H\"older bounds to $W$ and $w$ by composition
with $\Phi$.
Together with the slope estimate
in \eqref{eq:pre-small-slope}, these bounds and those of Step~4 give,
by a finite covering,
\eqref{eq:pre-graph-bounds} and \eqref{eq:rot-w-holder}
on the prescribed windows.
\end{proof}

\section*{Declaration}

The authors initiated and led the research program, formulated
the mathematical problem, conjectured the main results, and
designed the initial framework of the proofs. Under the authors'
guidance, ChatGPT assisted in identifying relevant references,
summarizing selected works, developing and checking parts of
the mathematical arguments, and improving the organization
and exposition of the manuscript. The authors independently
checked the mathematical arguments and references used in the
manuscript and take full responsibility for its content.


\begin{thebibliography}{99}

\bibitem{AW1978}
D.~G.~Aronson and H.~F.~Weinberger,
\emph{Multidimensional nonlinear diffusion arising in population genetics},
Adv. Math. \textbf{30} (1978), no.~1, 33--76.
DOI:~\href{https://doi.org/10.1016/0001-8708(78)90130-5}{10.1016/\allowbreak 0001-8708(78)90130-5}.

\bibitem{BG2016}
A.~Banerjee and N.~Garofalo,
\emph{A parabolic analogue of the higher-order comparison theorem of De Silva and Savin},
J. Differential Equations \textbf{260} (2016), no.~2, 1801--1829.
DOI:~\href{https://doi.org/10.1016/j.jde.2015.09.044}{10.1016/\allowbreak j.jde.2015.09.044}.

\bibitem{Bramson1983}
M.~Bramson,
\emph{Convergence of solutions of the Kolmogorov equation to travelling waves},
Mem. Amer. Math. Soc. \textbf{44} (1983), no.~285, iv+190~pp.
DOI:~\href{https://doi.org/10.1090/memo/0285}{10.1090/\allowbreak memo/0285}.

\bibitem{CW2021}
A.~Chau and B.~Weinkove,
\emph{The Stefan problem and concavity},
Calc. Var. Partial Differential Equations \textbf{60} (2021), no.~5, Paper No.~176.
DOI:~\href{https://doi.org/10.1007/s00526-021-02061-y}{10.1007/\allowbreak s00526-021-02061-y}.

\bibitem{Du2022}
Y.~Du,
\emph{Propagation and reaction--diffusion models with free boundaries},
Bull. Math. Sci. \textbf{12} (2022), no.~1, Paper No.~2230001, 56~pp.
DOI:~\href{https://doi.org/10.1142/S1664360722300018}{10.1142/\allowbreak S1664360722300018}.

\bibitem{DG2011}
Y.~Du and Z.~Guo,
\emph{Spreading--vanishing dichotomy in a diffusive logistic model with a free boundary, II},
J. Differential Equations \textbf{250} (2011), no.~12, 4336--4366.
DOI:~\href{https://doi.org/10.1016/j.jde.2011.02.011}{10.1016/\allowbreak j.jde.2011.02.011}.

\bibitem{DG2012}
Y.~Du and Z.~Guo,
\emph{The Stefan problem for the Fisher--KPP equation},
J. Differential Equations \textbf{253} (2012), no.~3, 996--1035.
DOI:~\href{https://doi.org/10.1016/j.jde.2012.04.014}{10.1016/\allowbreak j.jde.2012.04.014}.

\bibitem{DL2010}
Y.~Du and Z.~G.~Lin,
\emph{Spreading-vanishing dichotomy in the diffusive logistic model with a free boundary},
SIAM J. Math. Anal. \textbf{42} (2010), no.~1, 377--405.
DOI:~\href{https://doi.org/10.1137/090771089}{10.1137/\allowbreak 090771089}.

\bibitem{DuLouPreprint}
Y.~Du and B.~Lou,
\emph{Spreading and vanishing in nonlinear diffusion problems with free boundaries},
J. Eur. Math. Soc. \textbf{17} (2015), no.~10, 2673--2724.
DOI:~\href{https://doi.org/10.4171/JEMS/568}{10.4171/\allowbreak JEMS/568}.

\bibitem{DLZ2016}
Y.~Du, B.~Lou, and M.~Zhou,
\emph{Spreading and vanishing for nonlinear Stefan problems in high space dimensions},
J. Elliptic Parabol. Equ. \textbf{2} (2016), 297--321.
DOI:~\href{https://doi.org/10.1007/bf03377406}{10.1007/\allowbreak bf03377406}.

\bibitem{DMW2014}
Y.~Du, H.~Matano, and K.~Wang,
\emph{Regularity and asymptotic behavior of nonlinear Stefan problems},
Arch. Ration. Mech. Anal. \textbf{212} (2014), no.~3, 957--1010.
DOI:~\href{https://doi.org/10.1007/s00205-013-0710-0}{10.1007/\allowbreak s00205-013-0710-0}.

\bibitem{DMZ2014}
Y.~Du, H.~Matsuzawa, and M.~Zhou,
\emph{Sharp estimate of the spreading speed determined by nonlinear free boundary problems},
SIAM J. Math. Anal. \textbf{46} (2014), no.~1, 375--396.
DOI:~\href{https://doi.org/10.1137/130908063}{10.1137/\allowbreak 130908063}.

\bibitem{DMZ2015}
Y.~Du, H.~Matsuzawa, and M.~Zhou,
\emph{Spreading speed and profile for nonlinear Stefan problems in high space dimensions},
J. Math. Pures Appl. \textbf{103} (2015), no.~3, 741--787.
DOI:~\href{https://doi.org/10.1016/j.matpur.2014.07.008}{10.1016/\allowbreak j.matpur.2014.07.008}.

\bibitem{Ducrot2015}
A.~Ducrot,
\emph{On the large time behaviour of the multi-dimensional
	Fisher--KPP equation with compactly supported initial data},
Nonlinearity \textbf{28} (2015), no.~4, 1043--1076.
DOI:~\href{https://doi.org/10.1088/0951-7715/28/4/1043}
{10.1088/\allowbreak 0951-7715/28/4/1043}.

\bibitem{Gartner1982}
J.~G\"artner,
\emph{Location of wave fronts for the multi-dimensional K-P-P equation and Brownian first exit densities},
Math. Nachr. \textbf{105} (1982), no.~1, 317--351.
DOI:~\href{https://doi.org/10.1002/mana.19821050117}{10.1002/\allowbreak mana.19821050117}.

\bibitem{GT2001}
D.~Gilbarg and N.~S.~Trudinger,
\emph{Elliptic Partial Differential Equations of Second Order},
Classics in Mathematics, Springer-Verlag, Berlin, 2001.
DOI:~\href{https://doi.org/10.1007/978-3-642-61798-0}
{10.1007/\allowbreak 978-3-642-61798-0}.

\bibitem{LZ2026}
X.~Liang and Z.~Zhen,
\emph{Whole-space eventual log-concavity and level-set geometry for the multidimensional Fisher--KPP equation},
preprint (2026), \href{https://arxiv.org/abs/2610.30702}{arXiv:2610.30702}.

\bibitem{LiangZhou2019}
X.~Liang and T.~Zhou,
\emph{Transition semi-wave solutions of reaction diffusion equations with free boundaries},
J. Differential Equations \textbf{267} (2019), no.~10, 5601--5630.
DOI:~\href{https://doi.org/10.1016/j.jde.2019.06.001}{10.1016/\allowbreak j.jde.2019.06.001}.


\bibitem{Lieberman1996}
G.~M.~Lieberman,
\emph{Second Order Parabolic Differential Equations},
World Scientific, Singapore, 1996.
DOI:~\href{https://doi.org/10.1142/3302}{10.1142/\allowbreak 3302}.

\bibitem{Matano1983}
H.~Matano,
\emph{Asymptotic behavior of the free boundaries arising in one phase Stefan problems in multi-dimensional spaces},
in \emph{Nonlinear Partial Differential Equations in Applied Science:
Proceedings of the U.S.--Japan Seminar, Tokyo, 1982},
H.~Fujita, P.~D.~Lax, and G.~Strang (eds.),
North-Holland Mathematics Studies \textbf{81},
North-Holland, Amsterdam, and Kinokuniya, Tokyo, 1983, pp.~133--151.
DOI:~\href{https://doi.org/10.1016/S0304-0208(08)72089-9}{10.1016/\allowbreak S0304-0208(08)72089-9}.

\bibitem{RRM2019}
J.-M.~Roquejoffre, L.~Rossi, and V.~Roussier-Michon,
\emph{Sharp large time behaviour in $N$-dimensional Fisher--KPP equations},
Discrete Contin. Dyn. Syst. \textbf{39} (2019), no.~12, 7265--7290.
DOI:~\href{https://doi.org/10.3934/dcds.2019303}{10.3934/\allowbreak dcds.2019303}.

\bibitem{RM2022}
J.-M.~Roquejoffre and V.~Roussier-Michon,
\emph{Sharp large time behaviour in $N$-dimensional reaction-diffusion equations of bistable type},
J. Differential Equations \textbf{339} (2022), 134--151.
DOI:~\href{https://doi.org/10.1016/j.jde.2022.07.043}{10.1016/\allowbreak j.jde.2022.07.043}.

\bibitem{TorresLatorre2024}
C.~Torres-Latorre,
\emph{Parabolic boundary Harnack inequalities with right-hand side},
Arch. Ration. Mech. Anal. \textbf{248} (2024), no.~5, Paper No.~73.
DOI:~\href{https://doi.org/10.1007/s00205-024-02017-4}{10.1007/\allowbreak s00205-024-02017-4}.

\end{thebibliography}
\end{document}